\documentclass[reqno,11pt]{amsart}
\usepackage[T1]{fontenc}
\usepackage{amsmath,amssymb,amsthm,mathrsfs,tikz}
\usepackage{multicol}
\usepackage[margin=1.05in]{geometry}
\usepackage[colorlinks=true,linkcolor=blue,citecolor=blue,urlcolor=blue]{hyperref}
\newtheorem{theorem}{Theorem}[section]
\newtheorem{proposition}[theorem]{Proposition}
\newtheorem{lemma}[theorem]{Lemma}
\newtheorem{corollary}[theorem]{Corollary}
\theoremstyle{definition}
\newtheorem{definition}[theorem]{Definition}
\newtheorem{example}[theorem]{Example}
\newtheorem{question}[theorem]{Question}
\newtheorem{remark}[theorem]{Remark}
\newcommand{\Int}{\operatorname{Int}}
\newcommand{\Bd}{\operatorname{Bd}}
\newcommand{\Cl}{\operatorname{Cl}}
\newcommand{\Hom}{\operatorname{Hom}}
\newcommand{\cl}{\operatorname{cl}}
\newcommand{\scl}{\operatorname{scl}}
\newcommand{\W}{\mathscr W}
\newcommand{\LEG}{\operatorname{LEG}}
\numberwithin{equation}{section}
\title[A hierarchy for closed cell complements, II]{A hierarchy for closed $n$-cell-complements, II}
\author[S. Gu]{Shijie Gu}
\address[S. Gu]{Department of Mathematics, Northeastern University, Shenyang, Liaoning, China, 110004}
\email{shijiegutop@gmail.com}
\thanks{The author was supported by NSFC Grant No.~12201102.}
\dedicatory{In memory of Bob Daverman}
\date{December 21, 2026}
\hypersetup{pdftitle={A hierarchy for closed n-cell-complements, II},
  pdfauthor={Shijie Gu}}
\begin{document}
\raggedbottom

\begin{abstract}
In an earlier paper Daverman and the author introduced a partial
ordering on the collection of crumpled $n$-cubes and asked if there
are any maximal elements. We answer this question in the negative
for $n\ge3$. In fact, given a crumpled $n$-cube $D$, we obtain a
strictly wilder one $C$ such that no member of a prescribed countable
family is at least as wild as $C$. The main ingredient is the
construction of a nontrivial grope group admitting only the trivial
homomorphism from a given countable perfect group.

We also show that a crumpled $n$-cube is determined up to
homeomorphism by the manifold obtained by deleting its wild set,
provided we specify which proper paths in the manifold converge
in the crumpled cube. In particular, two crumpled cubes with zero-dimensional
wild sets are homeomorphic if and only if the corresponding
manifolds are homeomorphic.
\end{abstract}
\maketitle

\vspace{-\baselineskip}
\begingroup
\footnotesize
\setlength{\baselineskip}{9.6pt}
\setlength{\multicolsep}{0pt}
\setlength{\postmulticols}{0pt}
\setlength{\columnsep}{1.8em}
\makeatletter
\def\@pnumwidth{1.5em}
\def\l@section{\@tocline{1}{1.2pt}{0pt}{}{\bfseries}}
\def\l@subsection{\@tocline{2}{0pt}{.8em}{2.9em}{}}
\makeatother
\addtocontents{toc}{\protect\begin{multicols}{2}}
\tableofcontents
\par\removelastskip
\endgroup
\AddToHook{env/thebibliography/after}{\addtocontents{toc}{\protect\end{multicols}}}
\clearpage

\section{Introduction}

This paper is a continuation of \cite{DG}, in which Daverman and
the author proposed a way of comparing the wildness of crumpled
$n$-cubes. Recall that a \emph{crumpled $n$-cube} $C$ is a space
homeomorphic to the union of an $(n-1)$-sphere in $S^n$ and one
of its complementary domains. The sphere and the domain are called
the boundary and the interior of $C$, denoted by $\Bd C$ and
$\Int C$, respectively. Given two crumpled $n$-cubes $C$ and $D$,
we say that $C$ is \emph{at least as wild as} $D$, written
$C\succeq D$, if there is a homeomorphism $h$ of $\Bd C$ onto
$\Bd D$ which extends to a map $f_h:C\to D$ such that
$f_h^{-1}(\Bd D)=\Bd C$. If $C\succeq D$ but $D\not\succeq C$,
we say that $C$ is \emph{strictly wilder than} $D$ and write
$C\succ D$.

An $n$-cell is the unique minimal element, up to homeomorphism,
in the partial ordering given by $\succ$ \cite[Theorem~5.13]{DG}.
At the other extreme, Daverman and the author asked if there
are any maximal elements \cite[Question~5.16]{DG}. If $\Bd D$ is
locally collared in $D$ at even one point, \cite[Theorem~5.7]{DG}
provides a crumpled $n$-cube $C$ strictly wilder than $D$ whose
boundary is wild at every point. Of course, this construction
cannot be repeated with $C$ in place of $D$.

In \cite{DG} we also used the fundamental group of the
interior. By \cite[Corollary~3.6]{DG}, $f_h|_{\Int C}$ induces an
epimorphism
\[
 \pi_1(\Int C)\longrightarrow\pi_1(\Int D)
\]
whenever $C\succeq D$. Thus $D$ cannot be maximal if
$\pi_1(\Int D)$ is finitely generated, simple or torsion
\cite[Corollaries~5.10--5.12]{DG}.

We answer Question~5.16 of \cite{DG} in the negative.
In fact, we can even prescribe any countable perfect group
as a quotient of $\pi_1(\Int C)$ (see Lemma~\ref{lem:perfect}).

\begin{theorem}\label{thm:main}
Let $D$ be a crumpled $n$-cube, $n\ge3$, and let
$\{D_i\}_{i\ge1}$ be a countable family of crumpled $n$-cubes.
For each countable perfect group $P$ there exists a crumpled
$n$-cube $C$ strictly wilder than $D$ such that no $D_i$ is at
least as wild as $C$ and $\pi_1(\Int C)$ maps onto $P$.
\end{theorem}

Recall that a collection of crumpled $n$-cubes is \emph{cofinal}
if, given any crumpled $n$-cube $C$, some member of the collection
is at least as wild as $C$.

\begin{corollary}\label{cor:hierarchy}
For $n\ge3$ there is no maximal element in the partial ordering
given by $\succ$. Moreover, there is no countable cofinal family
for $\succeq$.
\end{corollary}

For $n\ge6$ we can say more about the ordering.

\begin{theorem}\label{thm:powerset}
For each $n\ge6$ there exists a family of crumpled $n$-cubes
$\{C_A:A\subseteq\mathbb N\}$ such that
\[
 C_A\succeq C_B\quad\Longleftrightarrow\quad A\supseteq B.
\]
In particular, the hierarchy contains both a chain and an antichain
of cardinality $2^{\aleph_0}$.
\end{theorem}

\subsection{Homeomorphisms of crumpled cubes}
Quite a different question arises if we wish to distinguish
crumpled cubes up to homeomorphism. For example, it is possible
to have both $C\succeq D$ and $D\succeq C$ with $C$ and $D$ having
nonhomeomorphic wild sets \cite[Example~5.5]{DG}.

Let $W_C$ denote the \emph{wild set} of $C$, i.e., the set of
points of $\Bd C$ at which $\Bd C$ is not locally collared in
$C$. Associated with $C$ is the manifold $M_C=C\setminus W_C$
with boundary $\Bd C\setminus W_C$. We are interested in knowing
to what extent $M_C$ determines $C$.

Let $\mathcal L_C$ be the collection of proper paths
$r:[0,\infty)\to M_C$ converging in $C$.
Clearly, a homeomorphism of $C$ onto $D$ takes $M_C$
onto $M_D$ and $\mathcal L_C$ onto $\mathcal L_D$.
The converse also holds.

\begin{theorem}\label{thm:pathcriterion}
Let $C,D$ be crumpled $n$-cubes, $n\ge3$. A homeomorphism
$g:M_C\to M_D$ extends to a homeomorphism $C\to D$ if and only if
\[
 r\in\mathcal L_C\quad\Longleftrightarrow\quad
 g\circ r\in\mathcal L_D
 \qquad\text{for every proper path }r:[0,\infty)\to M_C .
\]
Such an extension is unique. In particular, the pair
$(M_C,\mathcal L_C)$ determines $C$ up to homeomorphism, where
a homeomorphism of pairs is understood to carry one collection
of paths onto the other.
\end{theorem}

Suppose two proper paths converge to the same point $p\in W_C$.
Why should their images under $g$ have the same limit?
Join points chosen alternately farther and farther out on the
two paths by successively smaller paths in $M_C$ to obtain a third proper
path converging to $p$. By the hypothesis of Theorem~\ref{thm:pathcriterion}
its image also converges, forcing the two limits to agree.
Much the same argument recovers the neighborhoods of $p$
(Section~\ref{sec:classification}).

In case $W_C$ is zero-dimensional, every proper path in $M_C$
converges in $C$ and $C$ is just the end compactification of
$M_C$. In general, the latter is obtained from $C$ by shrinking
each component of $W_C$ to a point (Theorem~\ref{thm:endquotient}).
For crumpled cubes with zero-dimensional wild sets we obtain a
countable invariant which determines the homeomorphism type of
$C$ for $n=3$ or $n\ge6$ (Theorem~\ref{thm:cubeposet}). The
elements of the partially ordered set are the compact rational
polyhedra in a PL triangulation of $M_C$. The restriction on $n$
comes from the passage to the PL category.

\subsection{Outline of the proof of the main theorem}
For the proof of Theorem~\ref{thm:main}, let $G$ be the free
product of $\pi_1(\Int D)$ and the groups
$\pi_1(\Int D_i)$. In view of \cite[Corollary~3.6]{DG}, to rule
out $D\succeq C$ and $D_i\succeq C$ for all $i$, it suffices to
find a nontrivial quotient $T$ of $\pi_1(\Int C)$ such that
\[
 \Hom(G,T)=\{1\}.
\]
Indeed, if we had one of these comparisons, the corresponding free factor of $G$
would admit an epimorphism onto $\pi_1(\Int C)$ and hence onto $T$.
Taking the trivial homomorphism on each remaining factor would give an
epimorphism of $G$ onto $T$. We first construct
such a group $T$ for an arbitrary countable perfect group $G$
(Section~\ref{sec:grope}).

Our choice of a grope group for $T$ was suggested by the work
of Cencelj, Eda and Vavpeti\v c~\cite{CEV} on maps from the
minimal grope. Recall that a grope group is an increasing
union of free groups $F_m$, where each
generator of $F_m$ is a product of commutators in a separate set
of generators of $F_{m+1}$. What is important here is the freedom
to vary the number of commutators, or equivalently, the attaching
genus of the corresponding surface.

To see how this comes about, express $G$ as an increasing union
of finitely generated groups $G_i$ with $G_i\subseteq G_{i+1}'$,
and let $\phi:G\to T$ be a homomorphism. Given $x\in G_i$, let
$m_0$ be such that $\phi(x)\in F_{m_0}$. We would like to show
that $\phi(x)$ belongs to every term of the derived series of
$F_{m_0}$. The difficulty, of course, is that the groups
$\phi(G_j)$ need not lie in $F_{m_0}$.

By choosing the attaching genera sufficiently large we can
arrange that $F_m\cap\phi(G_j)$ is a free factor of $\phi(G_j)$
for $j\le2m$. Retraction now allows us to replace $\phi(G_j)$
by $F_m\cap\phi(G_j)$ in the above commutator inclusions.
In particular, $\phi(x)$ lies at least $2m-i$ terms down the
derived series of $F_m$ for $m$ sufficiently large. In going
back to $F_{m_0}$ we lose only $m-m_0$ of these terms. Since
$m_0$ and $i$ are fixed, $\phi(x)=1$ by residual solvability.
In Section~\ref{sec:length} we show how to recover the attaching
genera from the stable commutator lengths of the distinguished
generators.

It remains to construct $C\succeq D$ so that $\pi_1(\Int C)$
maps onto both $P$ and $T$. To this end we start with a grope
whose fundamental group maps onto $P*T$. By doubling a thickening
of the grope and folding the double back onto one copy we obtain
a Cantor set $Z\subset S^n$ for which $\pi_1(S^n\setminus Z)$
maps onto the grope group. The idea is to put $Z$ on the boundary
of an $n$-cell and use the closed exterior of this cell to replace
a ball in $D$ meeting $\Bd D$ in a Cantor set. For $n=3$ the
portion of the attaching sphere in $\Int C$ is not simply
connected. Each loop in this portion does, however, contract
in $S^n\setminus Z$, which is all that is needed in
applying van Kampen's theorem (Section~\ref{sec:insert}).

\newpage
\subsection{Examples and applications}
For Theorem~\ref{thm:powerset} we use the fact that
$h^{-1}$ takes $W_D$ into $W_C$ whenever $C\succeq D$.
Section~\ref{sec:local} gives a condition on the
local fundamental groups under which it takes $W_D$ onto $W_C$.

Let $p_1,p_2,\ldots$ be the primes in order.
By smearing the wild set of a single crumpled $n$-cube, $n\ge6$,
as in Daverman's construction, we obtain cubes $K_j$ with
homeomorphic interiors and with wild sets homeomorphic to the $p_j$-adic solenoids.
For $A\subseteq\mathbb N$, let $C_A$ be the result of
pasting one copy of each $K_j$, $j\in A$, to an $n$-cell along disks
in a null sequence of disjoint neighborhoods.
If $C_A\succeq C_B$ and $j\in B$, the $p_j$-adic solenoid
in $W_{C_B}$ embeds in a component of $W_{C_A}$. Since this
component is neither a singleton nor a $p_k$-adic solenoid with
$k\ne j$, $j\in A$. See Sections~\ref{sec:pasting} and~\ref{sec:wild-types}.

In comparing the Alexander horned cube with an Antoine cube we
gain nothing by looking at the homeomorphism types of the wild
sets. Both are Cantor sets. In Section~\ref{sec:antoine-alexander}
we show how to obtain the Alexander construction by retaining
two of the four links at each stage of a particular Antoine
construction. The corresponding Antoine cube is strictly wilder
than the Alexander horned cube. On the other hand, changing the
number of links in the standard uniform Antoine construction
gives incomparable cubes (Section~\ref{sec:antoine-lengths}).

There is a similar pruning of the tree of tubes in Krushkal's
example which gives the spun Bing example for $n\ge4$
(Section~\ref{sec:krushkal-bing}). For this we need compatible
trees. To rule out a comparison in the opposite direction we need
only specify the two Cantor sets up to ambient homeomorphism.

Finally, the serial Fox--Artin examples in Section~\ref{sec:leg}
all have simply connected interiors and just one wild point
apiece. We distinguish them by
computing the local enveloping genus at that point.

\subsection{Organization of the paper}
In Section~\ref{sec:comparisons} we recall a few facts about
wildness comparisons. The reader interested only in the proof of
Theorem~\ref{thm:main} may then go directly to
Sections~\ref{sec:grope} and~\ref{sec:insert}.
The former is devoted to the construction of the grope group $T$.
In the latter we replace an $n$-cell in $D$ so as to obtain $C$
with $\pi_1(\Int C)$ mapping onto $P*T$.
In Section~\ref{sec:classification} we consider the problem of
extending a homeomorphism of $M_C$ onto $M_D$ and prove
Theorem~\ref{thm:pathcriterion}. In Section~\ref{sec:length} we
return to the grope groups of Section~\ref{sec:grope} and compute
the commutator lengths of their distinguished generators.

In Section~\ref{sec:local} we give conditions under which the
boundary homeomorphism $h$ takes $W_C$ onto $W_D$.
We prove Theorem~\ref{thm:powerset}
in Section~\ref{sec:pasting} by pasting along disks. For the
existence of the individual cubes $K_j$ used in the pasting
we appeal to Theorem~\ref{wt:realize} of Section~\ref{sec:wild-types}.
Sections~\ref{sec:antoine-alexander}--\ref{sec:krushkal-bing}
deal with comparisons in which both wild sets are Cantor sets.
Section~\ref{sec:leg} is devoted to local enveloping genus.
We conclude with a few questions in Section~\ref{sec:questions}.

\clearpage
\section{Wildness comparisons}\label{sec:comparisons}

We follow the notation of \cite{DG}. The closure, boundary and
interior of a set $A$ are denoted by $\Cl A$, $\Bd A$ and
$\Int A$, respectively. In the case of a crumpled cube these
last two terms have the meaning given in the introduction.
For the manifold boundary of $M$ we use $\partial M$.

\begin{definition}
A \emph{closed $n$-cell-complement} is a crumpled $n$-cube
$C\subset S^n$ such that $S^n\setminus\Int C$ is an $n$-cell.
Given crumpled $n$-cubes $C,D$ and a homeomorphism
$h:\Bd C\to\Bd D$, we write $(C,D,h)\in\W_n$ if $h$ admits
an extension $f_h:C\to D$ with $f_h^{-1}(\Bd D)=\Bd C$.
We call $f_h$ a map \emph{associated with} $(C,D,h)$.
\end{definition}

It is frequently convenient to regard a crumpled $n$-cube $C$
as a closed $n$-cell-complement. This can always be done
\cite[Section~2]{DG}. In such a representation the complementary
cell collars $\Bd C$ on one side, so the points of $W_C$
are precisely those at which $\Bd C$ fails to be locally flat
in $S^n$.
A Cantor set in $\Bd C$, however, may be tame there and wild in
$S^n$. We will have occasion to use both embeddings in
Section~\ref{sec:antoine-alexander}.

We will make frequent use of the following facts from \cite{DG}.
If $B$ is an $n$-cell, then $(C,B,h)\in\W_n$ for each
homeomorphism $h:\Bd C\to\Bd B$ \cite[Theorem~3.2]{DG}.
If $(C,D,h)\in\W_n$, then $W_D\subseteq h(W_C)$ and each map
associated with $(C,D,h)$ induces an epimorphism of
$\pi_1(\Int C)$ onto $\pi_1(\Int D)$
\cite[Corollaries~3.6 and~3.13]{DG}. To establish $C\succ D$
one must, in addition, rule out $(D,C,k)\in\W_n$ for \emph{every}
homeomorphism $k:\Bd D\to\Bd C$.

The mere existence of an embedding of $\Int C$ in $\Int D$
places no restriction on either of the crumpled cubes.

\begin{proposition}\label{prop:interior-copy}
For any two crumpled $n$-cubes $C,D$, the interior $\Int C$
embeds in a coordinate ball in $\Int D$.
\end{proposition}

\begin{proof}
Let $\sigma:\Int C\to\mathbb R^n$ be the restriction to $\Int C$
of stereographic projection from a point of $\Bd C$, where $C$
is viewed as a subset of $S^n$. If $\psi:B^n(0,1)\to V$ is a
parametrization of a coordinate ball in $\Int D$, then
\[
 x\longmapsto\psi\left(\frac{\sigma(x)}{\sqrt{1+\|\sigma(x)\|^2}}\right)
\]
is the desired embedding.
\end{proof}

\begin{remark}
If $\pi_1(\Int D)\ne1$, no choice of $h$ will allow us to
use this embedding as $f_h|_{\Int C}$. For the embedding induces
the trivial homomorphism on fundamental groups, its image lying
in a ball, whereas $(f_h|_{\Int C})_*$ must be onto.
\end{remark}

Recall that a group $G$ is \emph{perfect} if $G=[G,G]$.

\begin{lemma}\label{lem:perfect}
For every crumpled $n$-cube $C$, $n\ge3$, the group
$\pi_1(\Int C)$ is countable and perfect.
\end{lemma}

\begin{proof}
Countability follows from the fact that $\Int C$ is an open
manifold. Regard $C$ as a closed $n$-cell-complement and let
$E$ be the complementary $n$-cell. Since $n\ge3$, Alexander
duality gives
\[
 H_1(\Int C;\mathbb Z)\cong\check H^{n-2}(E;\mathbb Z)=0,
\]
i.e., $\pi_1(\Int C)$ is perfect.
\end{proof}

\begin{proposition}\label{prop:fg3}
If $\pi_1(\Int C)$ is finitely generated for a crumpled $3$-cube
$C$, then $\Int C$ is simply connected.
\end{proposition}

\begin{proof}
By Scott's compact core theorem \cite{Scott} choose a compact
connected PL $3$-submanifold $N$ of $\Int C$ such that the
inclusion induces an isomorphism of $\pi_1(N)$ onto $\pi_1(\Int C)$.
We claim that each component of $\partial N$ is a $2$-sphere.
Indeed, with rational coefficients, $H_1(N)=0$ by
Lemma~\ref{lem:perfect}. Since $N\subset S^3$ is orientable,
$H_2(N,\partial N)\cong H^1(N)=0$ by Poincar\'e--Lefschetz
duality. Now the exact sequence of $(N,\partial N)$ gives
$H_1(\partial N)=0$, proving the claim.

By the Schoenflies theorem, $N$ is obtained from $S^3$ by
removing the interiors of finitely many disjoint $3$-balls.
Hence $\pi_1(\Int C)\cong\pi_1(N)=1$.
\end{proof}

For the applications to linking we extend $f_h$ over the
complementary cell. Of particular interest is the restriction of
this extension to the complement in $S^n$ of a compact subset of
$\Bd C$.

\begin{proposition}\label{prop:deleted}
Suppose $C,D\subset S^n$ are closed $n$-cell-complements and
$(C,D,h)\in\W_n$. Let $f_h$ be an associated map. For each
compact subset $X$ of $\Bd C$ with $\dim X\le n-2$, there exists
a proper map of absolute degree one
\[
 F_X:S^n-X\longrightarrow S^n-h(X)
\]
extending $f_h|_{C-X}$. In particular, $(F_X)_*$ is an
epimorphism on fundamental groups.
\end{proposition}

\begin{proof}
Use the Alexander trick to extend $h$ to a homeomorphism of
the complementary $n$-cells and piece this homeomorphism together
with $f_h$ to obtain $F:S^n\to S^n$. Since $F^{-1}(h(X))=X$,
$F_X=F|_{S^n-X}$ is proper. Both complements are connected by
Alexander duality and our assumption on $\dim X$. For any $y$
in the interior of the cell complementary to $D$, $F_X^{-1}(y)$
consists of a single point $x$ at which $F_X$ is a local
homeomorphism, so $|\deg F_X|=1$.

To see that $(F_X)_*$ is onto, let $\widetilde F_X$ be a lift
of $F_X$ to the connected covering $p:\widetilde N\to S^n-h(X)$
corresponding to the image of $(F_X)_*$. The lift is proper since, for each compact
$K\subset\widetilde N$, $\widetilde F_X^{-1}(K)$ is closed in
the compact set $F_X^{-1}(p(K))$. Computing the degree of
$\widetilde F_X$ at $\widetilde F_X(x)$ we again get $\pm1$,
whereas at any other point of $p^{-1}(y)$ we would get zero.
Hence $p$ is one-sheeted.
\end{proof}

In applying Proposition~\ref{prop:deleted} we will often have
$X$ a Cantor set, in which case the restriction on $\dim X$ is
vacuous for $n\ge3$. Note that the map $F$ used in the proof has
$F^{-1}(h(x))=\{x\}$ at \emph{every} point $x$ of $\Bd C$.
If we start with a homeomorphism $f_h$ of $C$
onto $D$, we obtain a homeomorphism of $S^n$ taking one
complementary cell onto the other.

One can sometimes rule out both $C\succeq D$ and $D\succeq C$
just by looking at the two wild sets. For the second part of the
following proposition we also use homotopy taming sets. A subset
$T$ of $\Bd C$ is a \emph{homotopy taming set} for $C$ provided
each map of $I^2$ into $C$ can be approximated by maps into
$T\cup\Int C$ \cite[Definition~2.3]{DG}.

\begin{proposition}\label{prop:incomparable}
The crumpled $n$-cubes $C$ and $D$ are incomparable if either
of the following holds.
\begin{enumerate}
\item Neither of $W_C$ and $W_D$ embeds in the other.
\item $C$ has two disjoint homotopy taming sets, $D$ has no such
pair, and $\dim W_C>\dim W_D$.
\end{enumerate}
\end{proposition}

\begin{proof}
Suppose $(C,D,h)\in\W_n$. Restricting $h^{-1}$ to $W_D$ gives
an embedding of $W_D$ in $W_C$. This takes care of (1), the
hypothesis being symmetric in $C$ and $D$.

In (2) the same argument applied to a comparison of $D$ with
$C$ would give $\dim W_C\le\dim W_D$. To exclude the remaining
possibility, let $T_1,T_2$ be disjoint homotopy taming sets for
$C$. By \cite[Theorem~3.8]{DG}, $h(T_1)$ and $h(T_2)$ would
be disjoint homotopy taming sets for $D$.
\end{proof}

\section{Homeomorphisms of crumpled cubes}\label{sec:classification}
Let $C$ be a crumpled $n$-cube, $n\ge3$. To see that a
homeomorphism of $C$ onto $D$ necessarily takes $M_C$ onto $M_D$,
consider first a point $x\in C$ having an open $n$-ball
neighborhood in $C$. By invariance of domain this ball is open
in $S^n$, so $x\in\Int C$. Thus $\Int C$, and hence $\Bd C$, is
topologically distinguished in $C$. Of the remaining points,
precisely those at which $\Bd C$ is locally collared in $C$
have half-space charts with the point on the bounding hyperplane.
Adjoining these points to $\Int C$ gives $M_C$, with
$\partial M_C=\Bd C\setminus W_C$ and $\Int M_C=\Int C$.

We begin by considering what happens if, having deleted $W_C$,
we compactify $M_C$ by adding its ends.

\subsection{The end compactification}
Regard $C$ as a subset of $S^n$ and choose the point at infinity
in the complementary domain of $\Bd C$ other than $\Int C$.
By a theorem of Wilder \cite[Theorem~5A.2]{Survey}, $\Int C$ is
$0$-ULC. In particular, given a neighborhood $U$ of $p\in\Bd C$,
any two points of $\Int C$ sufficiently close to $p$ can be joined
in $U\cap\Int C$. By Bing's retraction theorem
\cite[Theorem~4]{BingRet}, $C$ is a compact absolute retract
and hence is locally connected.

\begin{lemma}\label{lem:nonseparating}
If $O$ is a nonempty connected relatively open subset of $C$, then
both $O\cap\Int C$ and $O\cap M_C$ are path connected.
\end{lemma}

\begin{proof}
For $x\in O$ let $V_x$ be an open neighborhood of $x$ in $O$
sufficiently small that $V_x\cap\Int C$ lies in a single component
of $O\cap\Int C$. This is clear for $x\in\Int C$ and follows from
the $0$-ULC property for $x\in\Bd C$. Since $\Int C$ is dense in
$C$, intersecting $V_x$'s give rise to the same component.
By connectedness of $O$ there is only one such component. Now
$O\cap M_C$ is also connected since it contains $O\cap\Int C$
as a dense subset, and both sets are locally path connected,
being open subsets of manifolds.
\end{proof}

Denote by $\widehat M$ the Freudenthal compactification of a
connected manifold $M$, where $\widehat M=M$ if $M$ is compact.

\begin{theorem}\label{thm:endquotient}
The identity on $M_C$ extends to a continuous surjection
$q_C:C\to\widehat M_C$ whose point inverses over the ends of
$M_C$ are precisely the components of $W_C$. In other words,
$\widehat M_C$ is the quotient of $C$ obtained by shrinking each
component of $W_C$ to a point.
\end{theorem}

\begin{proof}
Let $\{K_i\}$ be a compact exhaustion of $M_C$ with
$K_i\subseteq\Int_{M_C} K_{i+1}$. Since the components $O$ of
$C\setminus K_i$ are open in $C$, Lemma~\ref{lem:nonseparating}
assures us that the components of $M_C\setminus K_i$ are precisely
the sets $O\cap M_C$.

For each component $F$ of $W_C$ let $O_i(F)$ denote the component
of $C\setminus K_i$ containing $F$. Then $\{O_i(F)\cap M_C\}$
determines an end of $M_C$. Indeed, these sets are nested and
none has compact closure in $M_C$ since its closure in $C$
contains $F$.

Conversely, given an end represented by a nested sequence
$\{V_i\}$ of components of $M_C\setminus K_i$, let
$L=\bigcap_i\Cl_C V_i$. Then $L$ is a nonempty continuum in
$W_C$ since the interiors of the $K_i$ in $M_C$ cover $M_C$.
We claim that $L$ is a component of $W_C$. Let $F$ be the
component containing $L$. For each $i$ the component of
$C\setminus K_i$ containing $V_i$ is closed in $C\setminus K_i$,
hence contains $L$ and consequently all of $F$. In other words,
$V_i=O_i(F)\cap M_C$. As observed above, $F\subseteq\Cl_C V_i$
for each $i$, giving $L=F$ as claimed.

Let $q_C$ agree with the identity on $M_C$ and send each $F$ to
the corresponding end. The inverse image of a basic neighborhood
of this end, consisting of $V_i$ together with all ends eventually
in $V_i$, is just $O_i(F)$. Since $M_C$ is open in $C$, $q_C$ is
continuous and, by compactness, a quotient map.
\end{proof}

\subsection{Recovering the points over an end}
In passing from $C$ to $\widehat M_C$ we have lost the distinction
between points in the same component of $W_C$. To recover these
points we use the collection $\mathcal L_C$ of proper paths in
$M_C$ which converge in $C$. Here a path $r:[0,\infty)\to M_C$
is \emph{proper} if the inverse image of each compact set is
compact. No assumption is made as to the injectivity of $r$.
The limit of each $r\in\mathcal L_C$ lies in $W_C$.

\begin{lemma}\label{lem:thread}
Suppose a sequence $\{x_i\}$ in $M_C$ converges to $p\in W_C$.
There is a proper path converging to $p$ which passes through the
terms of a subsequence at times tending to infinity. Given two such
sequences converging to $p$, one can choose a single path passing
alternately through the terms of a subsequence of each.
\end{lemma}

\begin{proof}
It suffices to consider the case of two sequences, allowing the
two to be the same. Let $O_1\supset O_2\supset\cdots$ be a basis
of connected open neighborhoods of $p$ in $C$. Select $y_j\in O_j$
alternately from the first and second sequences, each time going
farther out in the sequence in question. By
Lemma~\ref{lem:nonseparating} we can join $y_j$ to $y_{j+1}$ in
$O_j\cap M_C$ by a path defined on $[j-1,j]$. The entire tail
beginning at $y_j$ lies in $O_j$, so the resulting path converges
to $p$. In particular, it eventually misses each compact subset
of $M_C$.
\end{proof}

\begin{proof}[Proof of Theorem~\ref{thm:pathcriterion}]
The necessity is clear. For the converse, suppose
$g:M_C\to M_D$ satisfies the condition of the theorem.
Given $p\in W_C$, let $r\in\mathcal L_C$ converge to $p$
(Lemma~\ref{lem:thread}) and set
$\bar g(p)=\lim_{t\to\infty}g(r(t))$. Since $g\circ r$ is
proper, $\bar g(p)\in W_D$.

Suppose $s\in\mathcal L_C$ also converges to $p$. Applying
Lemma~\ref{lem:thread} to $\{r(i)\}$ and $\{s(i)\}$, we obtain
$u\in\mathcal L_C$ and sequences $a_j,b_j\to\infty$,
$t_1<t_2<\cdots\to\infty$ such that
\[
 u(t_{2j-1})=r(a_j),\qquad u(t_{2j})=s(b_j)\quad(j\ge1).
\]
Conversely, the existence of such a $u$ implies that $r$ and
$s$ have the same limit. Since $g\circ u$ converges, $g\circ r$
and $g\circ s$ converge to the same point. Hence $\bar g$ is
well defined.
Doing the same thing with $g^{-1}$, we see that $\bar g$
takes $W_C$ one-to-one onto $W_D$. Set $\bar g|_{M_C}=g$.

For any subset $A$ of $M_C$ we have
$\bar g(\Cl_C A)=\Cl_D g(A)$. In fact, for
$p\in W_C\cap\Cl_C A$ we may choose the above $r$ to pass
through a sequence of points of $A$ at times tending to
infinity. Hence $\bar g(p)\in\Cl_D g(A)$. Apply the same
argument to $g^{-1}$ for the reverse inclusion.

It follows that $\bar g$ takes the collection
\[
 C\setminus\Cl_C(M_C\setminus U),\qquad U\text{ open in }M_C,
\]
onto the corresponding collection for $D$. These sets form a
basis for $C$. In fact, given a neighborhood $O$ of $p$ in $C$,
choose an open set $V$ with $p\in V\subset\Cl_C V\subset O$
and take $U=V\cap M_C$. The above set contains $p$ and misses
$C-\Cl_C V$ by density of $M_C$. Thus $\bar g$ is a homeomorphism.
The same density argument gives uniqueness.
\end{proof}

\begin{remark}\label{prop:borel}
One can say a little more about $\mathcal L_C$. Give
$C([0,\infty),M_C)$ the compact-open topology and let $d$ be
a metric for $C$. Using the above compact exhaustion $\{K_j\}$
of $M_C$, denote by $F_{j,N}$ the collection of paths $r$ such
that $r([N,\infty))$ misses $\Int_{M_C}K_j$ and has diameter
at most $2^{-j}$ in the metric $d$, where $j,N$ are positive integers.
Each $F_{j,N}$ is closed, as is seen by evaluating $r$ at
any two points of $[N,\infty)$. Now $r$ is proper if and only
if it eventually misses each $\Int_{M_C}K_j$, and $r$ converges
in $C$ if and only if the diameters of its tails tend to zero.
Hence $\mathcal L_C=\bigcap_j\bigcup_N F_{j,N}$ is a
$\Pi^0_3$ set.
\end{remark}

\begin{corollary}\label{cor:zeroends}
If $W_C,W_D$ are empty or zero-dimensional, every homeomorphism
$M_C\to M_D$ extends to a unique homeomorphism $C\to D$.
\end{corollary}

\begin{proof}
By Theorem~\ref{thm:endquotient} the point inverses of $q_C$
and $q_D$ are singletons. Hence $C$ and $D$ are just the end
compactifications of $M_C$ and $M_D$, respectively, and the
assertion follows from the extension of a homeomorphism over
the ends.

Alternatively, let $r:[0,\infty)\to M_C$ be a proper path.
Then $\bigcap_{j\ge1}\Cl_C r([j,\infty))$ is a nonempty
continuum contained in $W_C$, hence a single point. In other
words, every proper path in $M_C$ converges in $C$. This is
vacuously true if $W_C=\varnothing$. The same holds for $D$.
Apply Theorem~\ref{thm:pathcriterion}.
\end{proof}

Even a self-homeomorphism of $M_C$ fixed on $\partial M_C$ need
not extend if a component of $W_C$ contains more than one point.

\begin{proposition}\label{thm:sharp}
Let $p$ belong to a nondegenerate component of $W_C$. There is a
homeomorphism of $M_C$ onto itself which fixes $\partial M_C$
pointwise and admits no continuous extension to $p$.
\end{proposition}

\begin{proof}
Let $F$ denote the component of $W_C$ containing $p$ and
choose $q\in F-\{p\}$. Let $Z=\{z_j:j\ge1\}$ be
a sequence of distinct points of $\Int C$ converging to $p$.
We shall keep $Z\cup\partial M_C$ fixed and construct
a homeomorphism of $M_C$ onto itself taking the terms
of a second sequence $x_j\to p$ to the corresponding terms
of a sequence $y_j\to q$.

Suppose we have chosen pairwise disjoint compact $n$-balls
$B_1,\ldots,B_{j-1}$ in $\Int C-Z$. Delete these balls from
the open $1/j$-neighborhood of $F$ in $C$ and let $O$ denote
the component of the remainder containing $F$. Since $O$ is open
in $C$, $O\cap\Int C$ is path connected by
Lemma~\ref{lem:nonseparating}. This is still the case
upon deleting $Z$, since $Z$ is closed and discrete in $M_C$
and $n\ge3$. In this open subset of $S^n$ we can join
distinct points $x_j,y_j$ within $1/j$ of $p,q$, respectively,
by a polygonal arc. Let $B_j$ be a small regular
neighborhood of the arc in the same open set.

As each compact subset of $M_C$ has positive distance from $F$,
the $B_j$'s form a locally finite collection in $M_C$. By moving
$x_j$ to $y_j$ by a homeomorphism supported in $\Int B_j$ for
each $j$, we obtain a homeomorphism of $M_C$ fixed on
$Z\cup\partial M_C$. Clearly there can be no continuous extension
to $p$ since the images of the two sequences converge to $p$ and
$q$, respectively.
\end{proof}

Consequently every self-homeomorphism of $M_C$ extends to a
homeomorphism of $C$ if and only if $W_C$ is empty or
zero-dimensional. Here we use the fact that a compact metrizable
totally disconnected space is zero-dimensional.

With $F,p,q$ as above it is easy to see directly that a proper
path in $M_C$ need not converge in $C$. Let $O_j$ be nested
connected open neighborhoods of $F$ in $C$, where $O_j$ lies in
the $1/j$-neighborhood of $F$. For odd $j$ pick a point of
$O_j\cap\Int C$ within $1/j$ of $p$ and for even $j$ do the same
with $q$ in place of $p$. Joining the $j$th point to the next in
$O_j\cap\Int C$ as in Lemma~\ref{lem:nonseparating}, we obtain
a path which eventually misses each compact subset of $M_C$ and
has both $p$ and $q$ as limit points.

\subsection{A countable invariant for zero-dimensional wild sets}
By Corollary~\ref{cor:zeroends} it suffices in this case to
classify the manifolds $M_C$ up to homeomorphism. We shall use a
partially ordered set associated with a triangulation of $M_C$.

Let $T$ be a locally finite PL triangulation of a manifold with
boundary. Denote by $\mathcal P(T)$ the collection of compact
$\mathbb Q$-polyhedra in $T$, i.e., the underlying sets of finite
subcomplexes of rational subdivisions of $T$. Rationality is
understood with respect to the simplex coordinates of $T$
\cite[Definitions~2.47 and~2.58]{IW}. Since $T$ is countable and
each simplex contains only countably many rational points, there
are only countably many such finite subcomplexes. Following
\cite[Definition~2.66]{IW}, we order $\mathcal P(T)$ by
\[
 P\preceq Q\quad\Longleftrightarrow\quad
 P=Q\ \text{or}\ P\subseteq\Int_{|T|}Q.
\]
Here the interior is taken relative to the whole manifold $|T|$,
including its boundary.

\begin{theorem}\label{thm:cubeposet}
Let $n=3$ or $n\ge6$, and suppose the wild sets of the crumpled
$n$-cubes $C,D$ are empty or zero-dimensional. Then $M_C,M_D$
admit PL triangulations. For any such triangulations $T_C,T_D$,
\[
 C\cong D\quad\Longleftrightarrow\quad M_C\cong M_D
 \quad\Longleftrightarrow\quad
 (\mathcal P(T_C),\preceq)\cong(\mathcal P(T_D),\preceq).
\]
\end{theorem}

For PL homeomorphism of simplicial complexes a corresponding
result is stated by Iannella and Weinstein
\cite[Theorem~2.67]{IW}. Here we are given only a homeomorphism
of the underlying manifolds. For $n=3$ the Bing--Moise theorem
takes care of this distinction as well as the existence of the
triangulations, even in the presence of boundary
\cite[Fact~2.68 and Corollary~2.70]{IW}. For $n\ge6$ we will
need the following special feature of the manifolds in question.

\begin{lemma}\label{lem:cubePL}
If $n\ge6$ and $W_C$ is empty or zero-dimensional, then $M_C$
admits a PL structure unique up to PL homeomorphism.
\end{lemma}

\begin{proof}
Write $M=M_C$ and $Q=\partial M$. The inclusion of $\Int C$
in $M$ is a homotopy equivalence, as can be seen by pushing in
along a collar of $Q$. But $\Int C$ can be realized as the
complement in $S^n$ of a closed $n$-cell $E$. Hence $M$ is
acyclic by Alexander duality.

Identifying $\Bd C$ with the standard $(n-1)$-sphere gives a
PL structure on $Q=S^{n-1}\setminus W_C$. With $\mathbb Z/2$
coefficients we have
\[
 H^2(Q)=H^3(Q)=0 .
\]
For $W_C=\varnothing$ this is clear. Otherwise, for $i=2,3$,
Alexander duality identifies $H_i(Q)$ with
$\check H^{n-2-i}(W_C)$. The latter vanishes since $n-2-i>0$
and $\dim W_C=0$. Now use the universal coefficient theorem.

Attach an open collar on the outside of $M$, obtaining the
manifold $N=M\cup_Q(Q\times(-\infty,0])$ without boundary.
Since $N$ retracts by deformation onto $M$, the exact sequence
of the pair gives $H^4(N,Q)=H^3(N,Q)=0$.

To induce the given PL structure on $Q$, give a bicollar of $Q$
in $N$ the product PL structure. Since $Q$ is closed in $N$ and
$H^4(N,Q)=0$, \cite[Theorem~6.8.2(1)]{DV} allows us to extend
it, after shrinking the bicollar if necessary, over $N$.
Restrict to $M$.

Suppose $M$ has two PL structures. As $\dim Q\ge5$ and
$H^3(Q)=0$, \cite[Theorem~6.8.2(2)]{DV} assures that the induced
structures on $Q$ are isotopic. Extend the isotopy over a collar
of $Q$. Having arranged that the structures agree on $Q$, choose
a PL collar for each. By uniqueness of topological collars we
may assume these agree near $Q$. Extend both PL structures over
the outside collar by the same product structure. They agree
near $Q$
in $N$. Since $H^3(N,Q)=0$, the relative part of the same
theorem gives a PL homeomorphism of $N$ with one structure
onto $N$ with the other, isotopic to the identity rel a
neighborhood of $Q$. It takes $M$ onto $M$.
\end{proof}

\begin{proof}[Proof of Theorem~\ref{thm:cubeposet}]
In view of Corollary~\ref{cor:zeroends} and the observation at
the beginning of this section, it remains to verify the second
equivalence. By the
Bing--Moise theorem for $n=3$ and Lemma~\ref{lem:cubePL} for
$n\ge6$, both manifolds admit PL triangulations. Let $T_C$
and $T_D$ be any two such triangulations, and suppose $g:M_C\to M_D$
is a homeomorphism. Pull $T_D$ back by $g$. By uniqueness, $T_C$ and the triangulation so
obtained are PL homeomorphic, giving a PL homeomorphism of $T_C$
onto $T_D$. We may choose the latter to be simplicial with respect
to rational subdivisions \cite[Theorem~2.57 and Lemma~2.60]{IW},
in which case it carries the compact $\mathbb Q$-polyhedra of
$T_C$ onto those of $T_D$ and preserves $\preceq$ in both
directions.

For the converse we give a direct argument. We first recover
ordinary inclusion from $\preceq$. Denoting the strict order associated
with $\preceq$ by $\prec$, we claim that
\[
 P\subseteq Q\quad\Longleftrightarrow\quad
    (\forall R)\bigl(Q\prec R\ \Longrightarrow\ P\preceq R\bigr).
\]
Only the reverse implication needs proof. Given $x\in P\setminus Q$,
we need an $R$ such that $Q\prec R$ and $x\notin R$. If $Q$ is
empty, any small rational polyhedral ball missing $x$ will do.
Otherwise, beginning with a rational subdivision in which $Q$ is
a subcomplex, subdivide barycentrically until the closed star $R$
of $Q$ misses $x$. By local finiteness $R$ is compact and
$Q\subseteq\Int_{|T|}R$. Moreover, $Q\ne R$ since a nonempty
proper closed subset of the connected manifold $|T|$ cannot be
open. This proves the claim.

Next we recover the points of $|T|$. The intersection
of two members of $\mathcal P(T)$ is again a member, as can be
seen by passing to a common rational subdivision
\cite[Proposition~2.55]{IW}. So intersection is determined as the
greatest lower bound with respect to inclusion.

Associated with each $x\in|T|$ is the family $\mathcal F_x$ of
all members of $\mathcal P(T)$ containing $x$. This is a maximal
proper filter under inclusion since any compact $\mathbb Q$-polyhedron
missing $x$ misses a compact $\mathbb Q$-polyhedral neighborhood of
$x$. Conversely, the members of a maximal proper filter have the
finite intersection property and hence, by compactness of any
one of them, have a point $x$ in common. By maximality the filter
is $\mathcal F_x$, where $x$ is unique since polyhedral
neighborhoods separate points.

Finally, $x\in\Int_{|T|}R$ if and only if $\mathcal F_x$ contains
some $P\prec R$. For the forward implication take a sufficiently
small compact $\mathbb Q$-polyhedral neighborhood of $x$ properly
contained in $\Int_{|T|}R$. The interiors of such neighborhoods
form a basis, also at points of the manifold boundary. Thus an
order isomorphism induces a homeomorphism of $M_C$ onto $M_D$.
\end{proof}

Note that both the description of the ends and
Theorem~\ref{thm:pathcriterion} apply in dimensions four and five
as well. In the PL argument we used the relative structure theorem
on $N$ and uniqueness up to isotopy on $\partial M_C$. Every
crumpled $1$-cube is an interval and, by the Sch\"onflies theorem,
every crumpled $2$-cube is a disk.

\subsection{Properness of comparison maps and three-dimensional rigidity}
Let $(C,D,h)\in\W_n$ and let $f$ be an associated map. Since
$f^{-1}(W_D)=h^{-1}(W_D)\subseteq W_C$, $f$ takes $M_C$ into $M_D$.
We first observe that $f|_{M_C}$ is proper if and only if
$h(W_C)=W_D$. In fact, if equality holds, the inverse image in
$C$ of a compact subset of $M_D$ is compact and misses $W_C$.
Otherwise there is a $p\in W_C$ with $h(p)\in M_D$. For any
sequence $\{x_j\}$ in $\Int C$ converging to $p$, the compact
subset $\{h(p)\}\cup\{f(x_j):j\ge1\}$ of $M_D$ has noncompact
inverse image in $M_C$ since $\{x_j\}$ has no subsequence
converging in $M_C$.

In dimension three a theorem of Sinal allows us, under additional
hypotheses, to replace such a restriction by a homeomorphism.
Following Sinal \cite[p.~256]{Sinal}, we say that a manifold
embedding $M_C$ is \emph{trail irreducible} if, given any sequence
of loops null-homotopic in $M_C$ whose diameters tend to zero, the
loops can be contracted in subsets of $M_C$ whose diameters tend
to zero. Here we use the metric inherited from a
closed-cell-complement representation.

\begin{corollary}\label{cor:sinal}
Suppose $n=3$, both wild sets are nonempty and zero-dimensional,
and the manifold embeddings $M_C,M_D$ are irreducible and trail
irreducible. Then $C\cong D$ if and only if there is a comparison
$(C,D,h)\in\W_3$ with $h(W_C)=W_D$ and an associated map inducing
an injection $\pi_1(\Int C)\to\pi_1(\Int D)$. In this case a
homeomorphism of $C$ onto $D$ can be chosen to extend $h$.
\end{corollary}

\begin{proof}
For the forward implication use the homeomorphism itself as the
associated map. For the converse let $f$ be the map in the
hypothesis. The equality $h(W_C)=W_D$ serves two purposes here.
It makes $f|_{M_C}$ proper, as observed above, and it assures
that $f$ restricts to a homeomorphism of $\partial M_C$ onto
$\partial M_D$. In particular, we have isomorphisms of the
fundamental groups of corresponding boundary components.

Since the inclusions of $\Int C$ in $M_C$ and $\Int D$ in
$M_D$ are homotopy equivalences by collaring, $f|_{M_C}$
induces a monomorphism on fundamental groups. Also $f$ is
uniformly continuous by compactness of $C$. Hence by
\cite[Theorem~1, p.~260]{Sinal}, $f|_{M_C}$ is homotopic
rel $\partial M_C$ to a homeomorphism of $M_C$ onto $M_D$.
Extend the latter over $W_C$ by Corollary~\ref{cor:zeroends}.
The extension agrees with $h$ on $\Bd C$ since it does so
on the dense subset $\partial M_C=\Bd C-W_C$.
\end{proof}

\begin{proposition}\label{prop:onepoint}
If a crumpled $3$-cube $C$ has at most one wild point, then
$\pi_1(\Int C)=1$.
\end{proposition}

\begin{proof}
Write $C=S^3-\Int E$, where $E$ is a $3$-cell. If
$W_C=\varnothing$, $\Bd C$ is bicollared and $C$ is a
$3$-cell. Suppose $W_C=\{p\}$. Then $S^3-\{p\}$ is the union
of $C-\{p\}$ and $E-\{p\}$ along the bicollared plane
$\Bd C-\{p\}$. Since $E-\{p\}$ contracts radially to an
interior point of $E$, van Kampen's theorem gives
$\pi_1(C-\{p\})\cong\pi_1(S^3-\{p\})=1$. Now push in along
a collar of $\Bd C-\{p\}$ in $C-\{p\}$.
\end{proof}

This explains why the case of one wild point is missed by
Corollary~\ref{cor:sinal}. According to Sinal's Lemma~D
\cite[p.~258]{Sinal}, a trail irreducible manifold embedding
with nonempty totally disconnected wild set cannot be simply
connected. Thus, in this case, it is trail irreducibility of
$M_C$ that fails.

\section{Grope groups and free factors}\label{sec:grope}

Let $G$ be a countable perfect group. In order to rule out a
reverse comparison as in the introduction, we seek a nontrivial
group $T$ admitting only the trivial homomorphism from $G$. Any
nontrivial free group would do, for a free group has no nontrivial
perfect subgroup. But $T$ is to be a quotient of $\pi_1(\Int C)$,
so $T$ itself must be perfect. We will use a grope and let $G$
determine the number of handles to be attached at each stage.

Recall the description in \cite{CEV}. Start with a disk with
$g$ handles. Its boundary represents a product of $g$
commutators in the $2g$ standard generators. Along each of
these loops attach another disk with handles and continue
in like manner.

Index the disks by the vertices of a rooted tree $S$ of
finite sequences, the empty sequence corresponding to the
initial disk. If the disk at $s$ has $g_s\ge1$ handles, the
immediate successors of $s$ are $s0,s1,\ldots,s(2g_s-1)$.
We call $g_s$ the \emph{attaching genus} at $s$. Writing
$c_s$ for the boundary curve of this disk, we obtain the
following presentation of the \emph{grope group} $T$.
\[
 T=\langle c_s\ (s\in S)\mid
 c_s=\prod_{j=0}^{g_s-1}[c_{s(2j)},c_{s(2j+1)}]\rangle,
 \qquad [a,b]=aba^{-1}b^{-1}.
\]

Let $F_m$ be the group freely generated by the $c_s$'s for which
$|s|=m$. In particular, $F_0$ is infinite cyclic. For each $s$ of
length $m$ let $B_s$ be the free group on the children of $s$.
Note that $F_{m+1}=*_{|s|=m}B_s$ and the word defining each $c_s$
is a nontrivial element of $B_s$. Thus $F_m$ embeds in $F_{m+1}$
under the indicated assignment. It follows that $T=\bigcup_m F_m$
is countable, locally free, torsion free and nontrivial. Moreover,
$F_m\subset [F_{m+1},F_{m+1}]$, and hence $T$ is perfect.

We include a proof of the following proposition of Cencelj,
Eda and Vavpeti\v c \cite[Lemma~2.7]{CEV}.

\begin{proposition}\label{prop:malnormal}
Each level group $F_m$ is malnormal in $T$. That is, if $1\ne x\in F_m$
and $uxu^{-1}\in F_m$ for some $u\in T$, then $u\in F_m$.
\end{proposition}

\begin{proof}
It suffices to show that $F_m$ is malnormal in $F_{m+1}$, since
malnormality is transitive and $T=\bigcup_m F_m$.

Write $F_{m+1}=*_{|s|=m}B_s$ and $F_m=*_{|s|=m}\langle
c_s\rangle$. Now $\langle c_s\rangle$ is malnormal in $B_s$. To
see this, note that $c_s$ cannot be a proper power as each
generator of $B_s$ occurs just once with positive exponent in the
cyclically reduced word for $c_s$. Thus it generates a maximal
cyclic subgroup.

Suppose $1\ne x\in F_m$, $u\notin F_m$ and $uxu^{-1}\in F_m$.
Take $u$ of shortest syllable length in the coset
$uF_m$, conjugating $x$ in $F_m$ accordingly. Write $u=vb$
in reduced form with $b\in B_s$ the last syllable. Then
$b\notin\langle c_s\rangle$, for otherwise $v\in uF_m$.

If $x\in\langle c_s\rangle$, malnormality in $B_s$ gives
$bxb^{-1}\in B_s-\langle c_s\rangle$. In all other cases
write $x=c_s^i y c_s^j$ in reduced form, where $y$ begins
and ends outside $B_s$ and either exponent may be zero.
Then $bxb^{-1}=(bc_s^i)y(c_s^jb^{-1})$ has both end
syllables in $B_s-\langle c_s\rangle$. In either case the reduced
word for $bxb^{-1}$ survives in $v(bxb^{-1})v^{-1}$, contrary to
$uxu^{-1}\in F_m$.
\end{proof}

\subsection{Free factors at one level}
What can be said about the intersection of $F_m$ with a subgroup
$L$ of $F_{m+1}$? If $L=F_{m+1}$, then $F_m\cap L=F_m$ cannot be a
free factor of $L$. In fact, $F_m$ is nontrivial and lies in
$[L,L]$ so its image in the abelianization of $L$ is trivial. A
nontrivial free factor of $L$ must have nontrivial image. We shall
see, however, that if the rank of $L$ is small compared with the
attaching genera at level $m$, $F_m\cap L$ is a free factor of
$L$. To see this apply the following lemma with $H=F_m$ and
$F=F_{m+1}$.

\begin{lemma}\label{lem:onelevel}
Let $F$ be free on the union of finitely many disjoint blocks
$\{a_{i,j},b_{i,j}:1\le j\le g_i\}$, $1\le i\le t$, and set
\[
 w_i=\prod_{j=1}^{g_i}[a_{i,j},b_{i,j}],\qquad
 H=\langle w_1,\ldots,w_t\rangle.
\]
If $L\le F$ has rank less than $2\min_i g_i$, then $H$ is a free
factor of $\langle H,L\rangle$ and $H\cap L$ is a free factor of $L$.
\end{lemma}

\begin{proof}
We first make an observation about an arbitrary subgroup \(J\) of~\(F\)
containing \(H\). If each block contains at least one generator missing
from~\(J\), then \(H\) is a free factor of~\(J\).

To see this, let \((\Gamma, v)\) be the covering of the bouquet of circles
corresponding to \(J\), one circle for each basis element of \(F\). Let
\(\gamma_i\) be the lift of \(w_i\) beginning at \(v\). It is a loop since
\(w_i \in J\).

In reading \(w_i\) stop at the first commutator \([a, b]\) for which \(a\)
or \(b\) is missing from \(J\). We are at \(v\), each preceding letter
having lifted to a loop there. Suppose the two occurrences of \(a\) in
\(aba^{-1}b^{-1}\) give the same unoriented edge. Then the intervening \(b\)
lifts to a loop. If the same happens for \(b\), the intervening \(a^{-1}\)
also lifts to a loop. Thus both \(a\) and \(b\) would lift to loops at
\(v\), a contradiction.

Consequently \(\gamma_i\) traverses some edge \(e_i\) just once. Indeed,
neither letter occurs elsewhere in \(w_i\). Also \(\gamma_j\) misses \(e_i\)
for \(j \neq i\). Delete the interiors of the \(e_i\)'s and choose a maximal
tree in what remains. It is a maximal tree in \(\Gamma\) as well, since the
rest of \(\gamma_i\) joins the endpoints of \(e_i\). In the resulting basis
for \(J\), let \(z_i\) correspond to \(e_i\) oriented as in \(\gamma_i\).
Then \(w_i = p_i z_i q_i\) with none of the \(z_j\)'s occurring in \(p_i\)
or \(q_i\). Thus we can replace all the \(z_i\)'s by the \(w_i\)'s in the
basis, the inverse substitution being \(z_i \mapsto p_i^{-1}z_iq_i^{-1}\).
This proves the observation.

Now let \(J = \langle H, L\rangle\). Since~\(J\) and~\(L\) have the same
image in the abelianization of~\(F\), of rank less than \(2g_i\) for each
\(i\), no block is contained in~\(J\). Thus \(H\) is a free factor of~\(J\).
The subgroup theorem for free products applied to~\(L \leq J\) gives \(H
\cap L\) as a free factor of~\(L\).
\end{proof}

Write \(A' = [A, A]\), \(A^{(0)} = A\) and \(A^{(d + 1)} = [A^{(d)},
A^{(d)}]\). The observation in the preceding proof also applies to~\(F'\),
even though \(F'\) has infinite rank.

\begin{lemma}\label{lem:derivedfactor}
For the same inclusion $H\le F$, $H$ is a free factor of $F'$.
Consequently
\[
 H\cap F^{(d+1)}=H^{(d)}\qquad(d\ge0).
\]
\end{lemma}

\begin{proof}
Take~\(J = F'\). Here no basis element of~\(F\) lies in \(F'\), so we may
take the first edge of~\(\gamma_i\) for~\(e_i\).

Clearly \(H^{(d)} \subset H \cap F^{(d + 1)}\). Conversely, if~\(x\) lies in
the latter group and~\(r:F' \to H\) is a retraction, then \(x = r(x) \in
r((F')^{(d)}) = H^{(d)}\).
\end{proof}

\subsection{Intersections and the derived series}
We can now pass from one level to several.

\begin{lemma}\label{lem:intersection}
Suppose every attaching genus at depth $m$ or greater is at least $b$.
If $L\le T$ is finitely generated and has rank less than $2b$, then
$F_m\cap L$ is a free factor of $L$.
\end{lemma}

\begin{proof}
Choose \(N\ge m\) such that \(L\le F_N\) and let \(L_j=F_j\cap L\) for
\(m\le j\le N\). Clearly \(L_N=L\). If \(N>m\), Lemma~\ref{lem:onelevel}
assures that \(L_{N-1}=F_{N-1}\cap L_N\) is a free factor of \(L_N\). In
particular, \(\operatorname{rank}L_{N-1}\le\operatorname{rank}L_N <2b\).
Repeated applications of the same lemma give \(L_m\) as a free factor of
\(L\).
\end{proof}

\begin{lemma}\label{lem:shift}
For $m\ge m_0$ and $d\ge m-m_0$,
\[
 F_{m_0}\cap F_m^{(d)}=F_{m_0}^{(d-(m-m_0))}.
\]
In particular, the depth in the derived series of any nonidentity
element increases by exactly one at each bonding inclusion.
\end{lemma}

\begin{proof}
There is nothing to prove for $m=m_0$. For $m>m_0$, by
Lemma~\ref{lem:derivedfactor},
$F_j\cap F_{j+1}^{(e+1)}=F_j^{(e)}$ for all $e\ge0$. Apply
this equality $m-m_0$ times, beginning with $j=m-1$ and $e=d-1$,
to obtain the desired equality.

Since $F_j$ is residually solvable, each $1\ne x\in F_j$
belongs to $F_j^{(e)}\setminus F_j^{(e+1)}$ for some $e$.
Applying the above equality to $e$ and $e+1$, we see that
$x\in F_{j+1}^{(e+1)}\setminus F_{j+1}^{(e+2)}$.
\end{proof}

\subsection{Separating countable perfect groups}

\begin{theorem}\label{thm:separation}
For every countable perfect group $G$, there is a nontrivial countable
grope group $T$ such that
\[
 \Hom(G,T)=\{1\}.
\]
\end{theorem}

\begin{proof}
Since $G$ is countable and perfect, we may choose finitely
generated subgroups $G_i$ of $G$ such that
\[
 G_0\le G_1\le\cdots\le G,\qquad
 \bigcup_iG_i=G,\qquad G_i\subset G_{i+1}'.
\]
In fact, list the elements of $G$, allowing repetitions,
and let $G_0$ be generated by the first one. Having chosen
generators for $G_i$, write each as a finite product of
commutators in $G$. Adjoin to these generators all the entries
of the commutators and the next element in the list to obtain
a generating set for $G_{i+1}$.

Denote the number of generators so chosen for $G_i$ by $r_i$.
Thus $1\le r_0\le r_1\le\cdots$. In constructing the grope
use at each vertex of level $m$ a disk with $g_m$ handles,
where
\[
 g_m=1+r_{2m}.
\]
Let $T=\bigcup_m F_m$ be the resulting grope group, which
is nontrivial, countable, locally free and perfect. Suppose
$\phi:G\to T$ is a homomorphism. For $L_i=\phi(G_i)$ we have
\[
 L_i\subset L_{i+1}',\qquad \operatorname{rank}L_i\le r_i.
\]
Fix $x\in G_i$ and choose $m_0$ with $w=\phi(x)\in F_{m_0}$.
For any $m\ge m_0$ with $2m\ge i$ let
\[
 A_j=F_m\cap L_j\qquad(i\le j\le2m).
\]
For each such $j$ we have
$\operatorname{rank}L_j\le r_j\le r_{2m}<2g_m$. Since the
attaching genera are nondecreasing, $A_j$ is a free factor
of $L_j$ by Lemma~\ref{lem:intersection}.

For $i\le j<2m$ we can now retract $L_{j+1}$ onto $A_{j+1}$.
Since this retraction fixes $F_m\cap L_{j+1}'$ and takes
$L_{j+1}'$ onto $A_{j+1}'$, we have
\[
 A_j\subset F_m\cap L_{j+1}'
       =(F_m\cap L_{j+1})'=A_{j+1}'.
\]
Thus, starting with $A_i$ and proceeding as far as $A_{2m}$,
we get
\[
 w\in A_i\subset A_{2m}^{(2m-i)}\subset F_m^{(2m-i)}.
\]
Here is where the choice of $2m$ enters. In going back to
$F_{m_0}$ we lose just $m-m_0$ steps in the derived series.
In fact, as soon as $2m-i\ge m-m_0$, Lemma~\ref{lem:shift}
gives
\[
 w\in F_{m_0}^{(m+m_0-i)}.
\]
Since $m$ is arbitrarily large while $i$ and $m_0$ are
fixed, residual solvability of $F_{m_0}$ gives $w=1$.
Thus $\phi$ is trivial.
\end{proof}

\begin{corollary}\label{cor:no-universal}
For every countable family $\{G_i\}$ of countable perfect groups there
is a nontrivial countable grope group $T$ such that $\Hom(G_i,T)=\{1\}$
for every $i$. In particular, no countable perfect group surjects onto
every countable perfect group.
\end{corollary}

\begin{proof}
Since $*_iG_i$ is a countable perfect group, apply
Theorem~\ref{thm:separation} with this free product. Note that
each $G_i$ is a retract of $*_iG_i$, so any homomorphism $G_i\to
T$ must be trivial. The last assertion is the special case of one
group.
\end{proof}

For the proof of Theorem~\ref{thm:main} apply the following lemma
to $P*T$, thus obtaining a grope group mapping onto both factors.

\begin{lemma}\label{lem:gropecover}
Every countable perfect group is an epimorphic image of a single rooted
grope group.
\end{lemma}

\begin{proof}
Write $P=\langle p_0,p_1,\ldots\rangle$, allowing repetitions. We
first want to use each $p_j$ as a label. Start with a ray
$y_0,y_1,\ldots$ rooted at $y_0$. Give each $y_j$ a second child
$z_j$. The assignment $y_j\mapsto1$, $z_j\mapsto p_j$ respects
$y_j=[y_{j+1},z_j]$ for all $j$.

To complete the tree proceed as in \cite[Introduction]{CEV}.
Suppose a vertex has label $p\in P$. By perfectness, write
$p=\prod_{i=1}^g[a_i,b_i]$ with $a_i,b_i\in P$. For $p=1$ use
$[1,1]$. Give the vertex $2g$ children with labels
$a_1,b_1,\ldots,a_g,b_g$ in this order. Do this successively
beginning at each $z_j$. The labels now define a homomorphism of
the grope group into $P$, onto since the $z_j$'s map to the
$p_j$'s.
\end{proof}

\section{Insertion along a Cantor set}\label{sec:insert}

\subsection{The ball to be replaced}
Here we want to replace a tame $n$-cell $B$ in $D$ by a crumpled
$n$-cube. We need $B\cap\Bd D$ to be a Cantor set tame in $\Bd B$.
$\Bd D$ may be everywhere wild.

\begin{lemma}[A ball meeting the boundary in a Cantor set]\label{lem:contact}
Let $U$ be a nonempty bounded open subset of $\mathbb R^n$, $n\ge2$.
There exists a tamely embedded closed $n$-cell $B$ such that
\[
 B\setminus X\subset U,\qquad B\cap\Bd U=X,
\]
where $X\subset\Bd B$ is a Cantor set tame in $\Bd B$.
\end{lemma}

\begin{proof}
Fix \(a \in U\). We want to describe \(\Bd B\) in the form \(a +
r(\theta)\theta\), \(\theta \in S^{n - 1}\). Let~\(\tau(\theta)\) be the
distance from~\(a\) to the first point of~\(\Bd U\) on the ray in the
direction \(\theta\). Since~\(U\) is bounded and open, \(0 < \delta \leq
\tau \leq R\) for some constants \(\delta\) and~\(R\). We need a continuous
function \(0 < r \leq \tau\) with equality precisely on a tame Cantor
set~\(K\).

For \(0 < s < \tau(\theta)\) the segment \([a,a+s\theta]\) lies in \(U\), as
do all sufficiently nearby segments of the same length issuing from \(a\).
Hence \(\tau\) is lower semicontinuous. Given an open ball \(V\) in
\(S^{n-1}\) and \(\epsilon > 0\), choose \(\theta \in V\) with
\(\tau(\theta) > \sup_V\tau-\epsilon\). This inequality holds throughout
some neighborhood of \(\theta\) in \(V\). Thus \(V\) contains two disjoint
closed round balls of diameter less than \(\epsilon\) on each of which the
oscillation of \(\tau\) is less than \(\epsilon\). Repeating the
construction in the interiors of these balls, with \(\epsilon = 2^{-i}\) at
the \(i\)th stage, gives a tame Cantor set \(K\) on which \(\tau\) is
continuous.

Let \(e:S^{n - 1} \to [\delta, R]\) be a continuous extension of \(\tau|K\).
We need only lower \(e\) suitably off \(K\). Since \(d = (e - \tau)_+\) is
upper semicontinuous and vanishes on~\(K\), we have
\[
 \alpha(t)=\sup_{\operatorname{dist}(\theta,K)\le t}d(\theta)\longrightarrow0
 \quad(t\downarrow0).
\]
For~\(t > 0\) let~\(\omega(t)\) be the average of~\(\alpha\) over \([t,
2t]\). Then \(\alpha(t) \leq \omega(t) \leq \alpha(2t)\). Hence \(\omega\)
is a continuous majorant of~\(\alpha\) upon setting \(\omega(0) = 0\). Let
\[
 r(\theta)=\max\{\delta/2,\ e(\theta)-\omega(\operatorname{dist}(\theta,K))
                              -\operatorname{dist}(\theta,K)\}.
\]
On~\(K\) we have \(r = e = \tau\). If \(t = \operatorname{dist}(\theta, K) >
0\), then \(e(\theta) - \tau(\theta) \leq \omega(t)\). The extra term \(-t\)
assures that \(r(\theta) < \tau(\theta)\), since also \(\delta/2 <
\tau(\theta)\). Set
\[
 B=\{a+t\theta:0\le t\le r(\theta)\},\qquad
 X=\{a+\tau(\theta)\theta:\theta\in K\}.
\]
By construction \(B - X \subset U\) and~\(B \cap \Bd U = X\). To see that
\(B\) and~\(X\) are tame as asserted, consider the homeomorphism
of~\(\mathbb{R}^n\) given by \(t\theta \mapsto a + tr(\theta)\theta\), \(t
\geq 0\). It carries \((B^n, K)\) onto \((B, X)\).
\end{proof}

We want to replace \(B\) by~\(S^n - \Int F\) for an \(n\)-cell \(F\) so that
a homeomorphism \(\Bd B \to \Bd F\) takes \(X\) onto a given Cantor set~\(Z
\subset S^n\). Since~\(X\) is tame in~\(\Bd B\), we need only tameness
of~\(Z\) in~\(\Bd F\). \(Z\) may be wild in~\(S^n\).

\begin{lemma}[Cantor enclosure]\label{lem:enclose}
Let $Z$ be a Cantor set in $S^n$, $n\ge3$. There exists an embedded
$n$-cell $F$ with $Z\subset\Bd F$ such that $Z$ is tame in $\Bd F$
and $\Bd F$ is locally flat off $Z$.
\end{lemma}

\begin{proof}
See \cite[Exercise~2.1.5]{DV}. We indicate how to get \(F\) from a tree as
in \cite[Sections~2--4]{HZ}. Let~\(\mathcal{P}_0 = \{Z\}\) and choose an
open coordinate ball \(U_Z \supset Z\). Suppose \(P \in \mathcal{P}_i\), \(P
\subset U_P\). Cover \(P\) by open coordinate balls in~\(U_P\) of diameter
\(< 2^{-i - 1}\). As \(\dim P = 0\), there is a finite clopen partition
of~\(P\) refining this cover. Use at least two pieces. Doing this for each
\(P\) gives \(\mathcal{P}_{i + 1}\). For each piece \(Q\) choose one such
ball \(U_Q \supset Q\). The \(U_Q\)'s may overlap. Take distinct \(v_P \in
U_P - Z\). Join \(v_P\) to~\(v_Q\) by a smooth arc in~\(U_P - Z\) for each
child \(Q\) of~\(P\). Here \(\dim Z = 0\) assures path connectedness and~\(n
\geq 3\) allows intersections to be avoided except at common endpoints. The
diameter bound gives a locally finite tree in~\(S^n - Z\) with end
compactification obtained by adjoining \(Z\).

Thicken a finite initial subtree to a smooth \(n\)-ball missing \(Z\) and
meeting each outgoing edge in a short initial segment. Push out disjoint
thin fingers along these edges just past the next vertices, staying in the
parent balls and missing \(Z\) and the remaining tree. Round off corners and
repeat.

On~\(\Bd B^n\) take disks defining a standard Cantor set. Make the
corresponding changes in~\(B^n\) in successively smaller neighborhoods of
these disks. Off the Cantor set the maps eventually agree locally. Send each
Cantor point to the end of its branch. The mesh condition gives continuity
there. Distinct ends are separated at a finite stage and the other points
have distinct images in~\(S^n - Z\). Thus we obtain the required embedding
of~\(B^n\) onto \(F\). Off \(Z\), \(\Bd F\) locally agrees with a smooth
sphere.
\end{proof}

\subsection{The quotient of the new interior group}
We are now free to choose $Z$ in $S^n$ so that $\pi_1(S^n-Z)$ maps
onto the prescribed grope group $T$.

\begin{lemma}[The group of a Cantor set complement]\label{lem:double}
Let $T$ be a grope group and $n\ge3$. There exist a Cantor set
$Z\subset S^n$ and an epimorphism
\[
 \pi_1(S^n\setminus Z)\twoheadrightarrow T.
\]
\end{lemma}

\begin{proof}
Let~\(D^+ = D \cup Z\) be the standard compactified grope in \(\mathbb{R}^3
\subseteq \mathbb{R}^n\) for~\(T\), with~\(Z\) its Cantor set of ends. The
description in \cite[Section~38, pp.~265--266]{Dav} allows an arbitrary
positive finite genus at each vertex.

Our object is to double a thickening of \(D\) after adjoining its ends. We
want the two copies of each end to be identified. For this purpose we need a
bounded closed regular neighborhood \(U\) of \(D\) in \(\mathbb R^n-Z\) for
which \(Z\subset\Bd V_n\), where \(V_n=U\cup Z\).

Here is one way of choosing \(U\). For each \(j\ge1\) take a finite
\(1/j\)-net in \(Z\). For each point of the net choose a point outside
\(D^+\) within \(1/j\) of it. Such a choice is possible since \(D\) is a
locally finite \(2\)-complex off \(Z\) and \(Z\) is nowhere dense. The set
of points so chosen is closed in \(\mathbb R^n-Z\) and is disjoint from
\(D\). Hence we may take \(U\) disjoint from it.

By \cite[Section~38, Proposition~3]{Dav}, \(V_n\) is a closed
\(n\)-cell-complement. Each point of \(Z\) now lies within \(2/j\) of a
point outside \(V_n\) for every \(j\), so \(Z\subset\Bd V_n\), as desired.
Since \(U=V_n-Z\) deformation retracts onto \(D\) and the inclusion of
\(\Int V_n=\Int U\) in \(U\) is a homotopy equivalence, we have \(\pi_1(\Int
V_n)\cong T\).

The two graphs defining the frontier of the inflation of $V_n$
meet exactly over $\Bd V_n$. Consequently this frontier is the
double of $V_n$ along its boundary. By \cite[Section~38, Lemma~4]{Dav}
the inflation is homeomorphic to a pinched thickening of $D^+$
in $\mathbb R^{n+1}$. Proposition~3 of the same section shows
that its frontier is an $n$-sphere.

Regard $Z$ as a subset of the common boundary in this sphere.
Upon deleting $Z$ and folding one copy of $V_n\setminus Z$ onto
the other, we obtain a retraction and hence an epimorphism
\[
 \pi_1(S^n\setminus Z)\twoheadrightarrow
 \pi_1(V_n\setminus Z)\cong\pi_1(\Int V_n)\cong T.
\]
\end{proof}

\begin{lemma}[Insertion]\label{lem:insert}
Let $D$ be a crumpled $n$-cube, $n\ge3$, and $T$ a nontrivial grope
group. There exist a closed $n$-cell-complement $C\succeq D$ and an
epimorphism $\pi_1(\Int C)\twoheadrightarrow T$.
\end{lemma}

\begin{proof}
Choose $Z\subset S^n$ as in Lemma~\ref{lem:double} and let $F$ be
the $n$-cell given by Lemma~\ref{lem:enclose}. The cube to be
inserted is the closed cell complement $K=S^n\setminus\Int F$.
Recall that $Z$ is tame in $\Bd K$ and $\Bd K$ is locally flat
off $Z$. Since $Q=\pi_1(S^n\setminus Z)$ maps onto $T$, it will
suffice for the group assertion to obtain an epimorphism of
$\pi_1(\Int C)$ onto $Q$.

Regard $D$ as a closed cell complement with the point at infinity
outside $D$. Applying Lemma~\ref{lem:contact} to the bounded open
set $U=\Int D$, we obtain a tame ball $B\subset D$ with
$B\cap\Bd D=X$ and $B\setminus X\subset\Int D$. Since $X$ and $Z$
are tame in their respective boundary spheres, there is a
homeomorphism of $\Bd B$ onto $\Bd F$ carrying $X$ onto $Z$.
As $B$ is tame, $B'=S^n\setminus\Int B$ is also a standard ball.
Extend the homeomorphism to a homeomorphism $j$ of $B'$ onto
$F$ by the Alexander trick. Set
\[
 A=D\setminus\Int B,\qquad C=j(A)\cup K.
\]
Note that $B'$ contains the $n$-cell $E=S^n\setminus\Int D$
and $A=B'\setminus\Int E$. Hence
\[
 C=S^n\setminus\Int j(E).
\]
Thus $C$ is a closed $n$-cell-complement with $\Bd C=j(\Bd D)$.

We wish to extend $j^{-1}|_{j(A)}$ to a map $f$ of $C$ into
$D$. Since $j(A)\cap K=\Bd K$, it suffices to extend
$j^{-1}|_{\Bd K}:\Bd K\to\Bd B$ over $K$ taking $\Int K$
into $\Int B$. This can be done by \cite[Theorem~3.2]{DG}.
Note that $f^{-1}(\Bd D)\cap K=j(X)=Z\subset j(\Bd D)$.
Consequently $f^{-1}(\Bd D)=\Bd C$ and $f$ is the desired
extension of the homeomorphism $j^{-1}|_{\Bd C}$.

Consider now the effect of replacing $F-Z$ in $S^n-Z$ by
$j(\Int D\setminus\Int B)$. In both instances the other piece
is $K-Z$ and the intersection is $\Bd K-Z$. Identifying the
latter with $\Bd B-X$ by $j^{-1}$, let
\[
 P=\pi_1(\Int D\setminus\Int B),\qquad
 H=\pi_1(\Bd B\setminus X),\qquad R=\pi_1(K\setminus Z).
\]
Choose a basepoint in $\Bd B-X$ and use its image under $j$
on the other side. Since $n\ge3$, $\Bd B-X$ is path connected.
So is $\Int D\setminus\Int B$. In fact, follow a path in
$\Int D$ from a given point of $\Int D\setminus\Int B$ to
$\Int B$ as far as its first point in $B$. This point belongs
to $\Bd B-X$. Also $K-Z$ is path connected since at each
point of $\Bd K-Z$ we have a collar into $K$.

Apply van Kampen's theorem first to $S^n-Z=(K-Z)\cup(F-Z)$,
using the bicollar of $\Bd K-Z$. Since $F-Z$ contracts to
the center of $F$ in ball coordinates, the inclusion induces
an epimorphism $R\to Q$ killing the image of $H$. Now sew
$j(\Int D\setminus\Int B)$ to $K-Z$ along the very same
$\Bd K-Z$. Using the collar of $\Bd B-X$ and applying
van Kampen's theorem again, we get
\[
 \pi_1(\Int C)\cong P*_H R,
\]
where $P*_H R$ denotes the pushout. Map $R$ onto $Q$ as
above and send $P$ to $1$. Both maps are trivial on the
image of $H$, so together they give the desired epimorphism
of $\pi_1(\Int C)$ onto $Q$ and hence onto $T$. Note that
$H$ need not be trivial. For $n=3$ it is the fundamental
group of a $2$-sphere minus a Cantor set.
\end{proof}

\subsection{Proof of the hierarchy theorem}\label{sec:mainproof}

\begin{proof}[Proof of Theorem~\ref{thm:main}]
Let $D_0=D$ and $G_i=\pi_1(\Int D_i)$, $i\ge0$.
These groups are countable and perfect by Lemma~\ref{lem:perfect}.
By Corollary~\ref{cor:no-universal} choose a nontrivial grope
group $T$ with $\Hom(G_i,T)=\{1\}$ for all $i$. It will suffice to find
$C\succeq D$ with $\pi_1(\Int C)$ mapping onto $P*T$.
Indeed, projection onto $P$ gives the prescribed quotient.
Were $D_i\succeq C$ for some $i$, we would have an
epimorphism of $G_i$ onto $\pi_1(\Int C)$ and hence onto
$T$, a contradiction. This applies in particular to $D_0$.

Since $P*T$ is countable and perfect, Lemma~\ref{lem:gropecover} gives a
grope group $L$ mapping onto $P*T$. Now apply Lemma~\ref{lem:insert} to
$D,L$ to get $C\succeq D$ and epimorphisms
\[
 \pi_1(\Int C)\twoheadrightarrow L\twoheadrightarrow P*T.\qedhere
\]
\end{proof}

\begin{proof}[Proof of Corollary~\ref{cor:hierarchy}]
Take $P=1$ in Theorem~\ref{thm:main}. The first assertion
is immediate. For the second, let $D$ be an $n$-cell and
$\{D_i\}$ a proposed countable cofinal family. None of the
$D_i$ is at least as wild as the resulting $C$.
\end{proof}

Note that the given family $\{D_i\}$ enters into the choice of
the attaching genera. Once the cell complement $K$ is selected,
it is the choice of the attaching homeomorphism that determines
the homeomorphism of $\Bd C$ onto $\Bd D$.

\section{Marked commutators in grope groups}\label{sec:length}

Suppose that in constructing a grope we attach at $s$ a
disk with two handles. Then $c_s$ is a product of two
commutators. Can $c_s$ itself be a commutator if we allow
the entries to come from some later stage of the grope?
More generally, can one recover the attaching genus $g_s$
from $T$ and the distinguished element $c_s$? We will show
that $g_s$ is just the commutator length of $c_s$ in $T$.

Recall that for $x\in[A,A]$ the least integer $k\ge0$ for
which $x$ can be written as a product of $k$ commutators in
$A$ is called the \emph{commutator length} of $x$ in $A$,
denoted by $\cl_A(x)$. Its \emph{stable commutator length}
is defined by
\[
 \scl_A(x)=\lim_{k\to\infty}\frac{\cl_A(x^k)}{k}.
\]
By subadditivity of $\cl_A(x^k)$ in $k$, the limit exists
and is equal to $\inf_{k\ge1}\cl_A(x^k)/k$.

We first consider the free group on the children of $s$.
Here it suffices to use the following proposition, which
includes the homological content of
\cite[Lemmas~3.10 and~3.11]{CEV}.

\begin{proposition}\label{prop:wedge}
Let $F$ be free on a basis containing distinct elements
$a_1,b_1,\ldots,a_g,b_g$. If
\[
 \prod_{j=1}^g[a_j,b_j]=\prod_{i=1}^k[u_i,v_i]\qquad(u_i,v_i\in F),
\]
then $k\ge g$. In particular, if $[a,b]=[u,v]$ for distinct basis
elements $a,b$, neither $u$ nor $v$ belongs to $F'$.
\end{proposition}

\begin{proof}
Write $A=F/F'$ and denote the image of $u\in F$ in $A$
by $\bar u$. Recall that $F'/[F,F']\cong\Lambda^2 A$ under
the correspondence $[u,v]\mapsto\bar u\wedge\bar v$. Hence
\[
 \sum_{j=1}^g\bar a_j\wedge\bar b_j
   =\sum_{i=1}^k\bar u_i\wedge\bar v_i.
\]
Fix $j$ and let $\lambda:A\to\mathbb Z$ be projection onto the
$\bar a_j$-coordinate. Under the homomorphism $x\wedge
y\mapsto\lambda(x)y-\lambda(y)x$ the left hand side goes to $\bar
b_j$. It follows that $\bar b_j$ belongs to the subgroup generated
by all the $\bar u_i$'s and $\bar v_i$'s. Projection onto the
$\bar b_j$-coordinate gives $-\bar a_j$ in the same subgroup. Here
$j$ is arbitrary. Hence this group is generated by $2k$ elements
and contains the $2g$ independent elements $\bar a_j,\bar b_j$.
Thus $k\ge g$ and in case $g=k=1$ neither $\bar u$ nor $\bar v$
can vanish.
\end{proof}

\begin{corollary}\label{cor:signed}
Fix a basis of a free group $F$. Let $a,b$ be distinct members of this
basis and let $c,d$ be members of the same basis or their inverses. If
\[
 [a,b]=[x^{-1}cx,y^{-1}dy],
\]
then either $(c,d)=(a^\epsilon,b^\delta)$ with $\epsilon\delta=1$,
or $(c,d)=(b^\epsilon,a^\delta)$ with $\epsilon\delta=-1$.
\end{corollary}

\begin{proof}
Apply Proposition~\ref{prop:wedge}. Note that conjugation has no
effect in the abelianization. Hence $\bar a\wedge\bar b=\bar
c\wedge\bar d$. In particular, $c,d$ must be $a,b$ up to signs and
order. If $c$ is a power of $a$, the coefficient of $\bar
a\wedge\bar b$ on the right hand side is $\epsilon\delta$ and
otherwise it is $-\epsilon\delta$. In either case it must be one.
\end{proof}

Thus $\cl(c_s)=g_s$ in the free group on the children of $s$. Why
can we not repeat this argument at the next level? In terms of the
grandchildren each child of $s$ is a product of commutators and
hence abelianizes to zero. To get a lower bound in $T$ we turn to
stable commutator length.

\begin{lemma}\label{lem:gap}
If $A$ is locally free and $1\ne x\in[A,A]$, then $\scl_A(x)\ge1/2$.
Every nontrivial single commutator in $A$ has stable commutator
length $1/2$.
\end{lemma}

\begin{proof}
Given an expression for $x^k$, $k\ge1$, as a product of $q$
commutators in $A$, let $F$ be the subgroup generated by $x$ and
the entries of these commutators. By local freeness $F$ is free,
and since $x^k\in F'$ and $F/F'$ is torsion free we have $x\in F'$.
By the Duncan--Howie gap theorem \cite[Theorem~4.111]{Cal},
$\scl_F(x)\ge1/2$, so
$q\ge\cl_F(x^k)\ge k\scl_F(x)\ge k/2$.

Although $F$ may depend on the expression for $x^k$, the lower
bound for $q$ does not. Thus $\cl_A(x^k)\ge k/2$ for each $k$
and $\scl_A(x)\ge1/2$. For a single commutator a once-punctured
torus gives the reverse inequality by \cite[Proposition~2.10]{Cal}.
\end{proof}

\begin{theorem}\label{thm:markedlength}
Let $c_s$ be a distinguished generator of a grope group $T$ and let
$g_s$ be its attaching genus. Then
\[
 \cl_T(c_s)=g_s,\qquad \scl_T(c_s)=g_s-\tfrac12.
\]
More generally, for distinct vertices $s_1,\ldots,s_r$ at one level,
\[
 \cl_T(c_{s_1}\cdots c_{s_r})=\sum_{i=1}^r g_{s_i},\qquad
 \scl_T(c_{s_1}\cdots c_{s_r})=\sum_{i=1}^r g_{s_i}-\tfrac12.
\]
\end{theorem}

\begin{proof}
Let $S$ be the tree defining $T$ and $T_s$ the grope group
associated with the subtree rooted at $s$. Eliminate from the
presentation of $T$ the finitely many $c_s$'s with $|s|<m$.
Each remaining relation involves generators of just one $T_s$,
$|s|=m$. Hence
\[
 T\cong\mathop{*}_{|s|=m}T_s.
\]
Note that $\cl_{T_s}(x)=\cl_T(x)$ for $x\in T_s$. In fact,
applying the retraction $T\to T_s$ to any expression for $x$
as a product of commutators in $T$ gives one in $T_s$ of at
most the same length. Apply this observation to $x^k$ to obtain
$\scl_{T_s}(x)=\scl_T(x)$.

Now eliminate $c_s$ from the presentation of $T_s$. Grouping
the free factors in pairs, we have $T_s=\mathop{*}_{j=0}^{g_s-1}U_j$,
where $U_j=T_{s(2j)}*T_{s(2j+1)}$. Write $c_s=d_0\cdots d_{g_s-1}$
with $d_j=[c_{s(2j)},c_{s(2j+1)}]\in U_j$. By the normal form
for free products, $d_j\ne1$. Thus
$\scl_{U_j}(d_j)=1/2$ by Lemma~\ref{lem:gap}.

For $1\le j<g_s$, $d_0\cdots d_{j-1}$ and $d_j$ belong to
distinct free factors $U_0*\cdots*U_{j-1}$ and $U_j$,
respectively. Both have infinite order by the normal form
theorem and the fact that $T_s$ is torsion free. Hence, by
\cite[Theorem~2.93]{Cal}, adjoining $d_j$ on the right adds
$\scl_{U_j}(d_j)+1/2$ to the stable commutator length of
$d_0\cdots d_{j-1}$. Applying this formula $g_s-1$ times gives
\[
 \scl_{T_s}(c_s)=\frac{g_s}{2}+\frac{g_s-1}{2}=g_s-\frac12.
\]
Consequently, $g_s-1/2\le\cl_T(c_s)\le g_s$, where the second
inequality follows from the defining relation for $c_s$. Since
$\cl_T(c_s)$ is an integer, $\cl_T(c_s)=g_s$.

For the second assertion, apply the same formula to
$c_{s_1},\ldots,c_{s_r}$ in the distinct free factors
$T_{s_1},\ldots,T_{s_r}$ of $T$. We obtain
$\scl_T(c_{s_1}\cdots c_{s_r})=\sum_{i=1}^r(g_{s_i}-1/2)
+(r-1)/2=\sum_{i=1}^r g_{s_i}-1/2$. The assertion concerning
commutator length follows as above.
\end{proof}

The choice of the distinguished generators is important here.
In fact, the following observation applies to all countable
perfect locally free groups.

\begin{proposition}\label{prop:exacttwo}
Every countable perfect locally free group admits a countable
generating set all of whose elements have commutator length exactly
two.
\end{proposition}

\begin{proof}
For the trivial group use the empty generating set. Otherwise,
let $c$ be a nontrivial commutator in the given group $A$.
We will replace $c$ by the pair $c^2,c^3$. Doing this for each
such $c$ gives a countable generating set for $A$, for
$c=c^3(c^2)^{-1}$ and $A$ is perfect.

By Lemma~\ref{lem:gap}, $\scl_A(c)=1/2$. Hence $\scl_A(c^2)=1$
and $\scl_A(c^3)=3/2$, so by the same lemma both powers have
commutator length at least two. Clearly $\cl_A(c^2)=2$. It
remains to express $c^3$ as a product of two commutators.

Let $\Sigma$ be a once-punctured torus and let
$h:\pi_1(\Sigma)\to A$ take the boundary loop to $c$.
Consider the three-sheeted covering $p:\widetilde\Sigma
\to\Sigma$ corresponding to the action of the two standard
generators of $\pi_1(\Sigma)$ on $\mathbb Z/3$ given by
$z\mapsto z+1$ and $z\mapsto 2z$, respectively. The first
permutation acts transitively. Hence $\widetilde\Sigma$ is
connected. Moreover, the commutator of the two permutations
is a $3$-cycle. In other words, $\partial\widetilde\Sigma$
consists of a single simple closed curve which wraps three
times around $\partial\Sigma$. Since
$\chi(\widetilde\Sigma)=3\chi(\Sigma)=-3$, the genus of
$\widetilde\Sigma$ is two. Thus the boundary loop represents
a product of two commutators which $h\circ p_*$ takes to
$c^3$, as desired.
\end{proof}

For example, suppose that in constructing a grope we use disks
with three handles at each stage. By Theorem~\ref{thm:markedlength},
each of the distinguished generators of its fundamental group
has commutator length three. Can one find a generating set
each of whose elements has commutator length at most two?
Of course, the nontrivial commutators generate the group and
each has length one. By the above proof, their squares and
cubes also generate the group and each has length exactly two.

\begin{example}\label{ex:nonminimal}
The assertion of \cite[Lemma~3.9]{CEV} concerning a single
commutator does not extend to an unrestricted product of
commutators. In the minimal grope let
\[
 a=[t,r],\quad b=[u,v],\quad F_1=\langle a,b\rangle,
 \quad F_2=\langle t,r,u,v\rangle.
\]
A direct calculation gives
\[
 [a,bt]\,[btb^{-1},bab^{-1}]=[a,b].
\]
In the abelianization of $F_2$, $bt$ has nonzero image whereas
$F_1$ has trivial image. Thus $bt$ belongs neither to $F_1$ nor
to the centralizer $\langle a\rangle$ of $a$ in $F_2$. The second
commutator, $b[t,a]b^{-1}$, is also nontrivial since $[t,a]\ne1$
in $\langle t,r\rangle$. On the other hand, $[a,b]$ has zero
image in the abelianization of $F_1$ and so is conjugate in $F_1$
to neither a basis element nor its inverse.

One can even require that the expression have minimal genus.
In fact, by Theorem~\ref{thm:markedlength},
$ab=[t,r][u,v]$ has commutator length two in $T$. Here all four
entries lie outside $F_1$, and the image $(1,1)$ of $ab$ in the
abelianization of $F_1$ rules out conjugacy there to $a^{\pm1}$
or $b^{\pm1}$.
\end{example}

\section{Local groups at wild boundary points}\label{sec:local}
Suppose $(C,D,h)\in\W_n$. We know that $h^{-1}$ takes
wild points of $D$ to wild points of $C$. To what extent
does $h$ preserve wild points? Here we consider the case
where the whole fundamental group of $\Int C$ can be
represented by loops arbitrarily close to a given point.

\begin{definition}
Let $C$ be a crumpled cube and set $G_C=\pi_1(\Int C)$. A point
$p\in\Bd C$ \emph{carries the interior group} if, for each relatively
open neighborhood $U$ of $p$ in $C$, there is a component $O$ of
$U\cap\Int C$ for which inclusion induces an epimorphism
$\pi_1(O)\to G_C$. Denote the set of all such points by $E_C$.
\end{definition}

Here and below the choice of a path from the basepoint of
$\Int C$ to one in $O$ is immaterial. Changing the path
merely conjugates the image of $\pi_1(O)$ in $G_C$.

\begin{lemma}\label{lem:carrier}
The set $E_C$ is closed. If $G_C\ne1$, then $E_C\subset W_C$.
If $(C,D,h)\in\W_n$, then $h(E_C)\subset E_D$.
\end{lemma}

\begin{proof}
For $p\in\Bd C-E_C$ there is a relatively open neighborhood $U$
of $p$ in $C$ such that no component of $U\cap\Int C$ induces an
epimorphism onto $G_C$. Since the same $U$ works for all points
of $U\cap\Bd C$, $E_C$ is closed. If $G_C\ne1$, a half-ball
neighborhood at any locally collared point serves as such a $U$.

Suppose now that $p\in E_C$ and let $V$ be a relatively open
neighborhood of $h(p)$ in $D$. Pull $V$ back by a map $f_h$
associated with $(C,D,h)$. In some component $O$ of
$f_h^{-1}(V)\cap\Int C$ we can represent all the elements of
$G_C$ by loops. The images of these loops lie in a single
component $O'$ of $V\cap\Int D$ and represent all the elements
of $G_D$, as $(f_h)_*:G_C\to G_D$ is onto. Hence $h(p)\in E_D$.
\end{proof}

\begin{theorem}\label{thm:carrier}
Suppose $(C,D,h)\in\W_n$, $G_D\ne1$, and every point of $W_C$
carries $G_C$. Then
\[
 h(W_C)=W_D=E_D.
\]
Consequently, two crumpled cubes with nonhomeomorphic wild sets
are incomparable if each has a nontrivial interior group carried
by every one of its wild points.
\end{theorem}

\begin{proof}
Note that $h$ takes $E_C$ into $E_D$, whereas $h^{-1}$ takes
$W_D$ into $W_C$. As $G_C$ maps onto $G_D\ne1$, we have
$G_C\ne1$. Thus $E_C=W_C$ by Lemma~\ref{lem:carrier} and our
hypothesis on $W_C$. Combining the inclusions gives
\[
 W_D\subset h(W_C)=h(E_C)\subset E_D\subset W_D.
\]
In particular, $h|_{W_C}$ is a homeomorphism onto $W_D$, which
in the last assertion rules out either comparison.
\end{proof}

The hypothesis $G_D\ne1$ cannot be omitted. Take $D$ to be
an $n$-cell. Then $C\succeq D$ for every $C$, but
$E_D=\Bd D$ and $W_D=\varnothing$, even for $C=D$ and
$h=\mathrm{id}$.

\section{Disk pastings}\label{sec:pasting}
Suppose two crumpled $n$-cubes $C_1$ and $C_2$ are pasted
together along an $(n-1)$-disk. Is the resulting crumpled
cube at least as wild as each of $C_1$ and $C_2$? In mapping
it back to $C_1$ we cannot leave $C_1$ fixed, since the
interior of the pasting disk is now in the interior of the
new cube. In the situation described below we need move only
points of $C_1$ near that disk.

\begin{definition}
A \emph{collared disk pasting} of $C_1$ and $C_2$ is a boundary
connected sum along tame $(n-1)$-disks lying in locally collared
neighborhoods in $\Bd C_1$ and $\Bd C_2$, respectively. To realize
the pasting, take disjoint closed-cell-complement representations
of the cubes and join their boundary spheres by a tube through the
chosen neighborhoods. We denote by
$C_1\natural C_2$ the crumpled cube bounded by the resulting sphere
and containing both summands and the joining handle.
\end{definition}

\begin{proposition}\label{prop:pasting}
If $D=C_1\natural C_2$ is a collared disk pasting, then
$D\succeq C_1$, $D\succeq C_2$, and
\[
 \pi_1(\Int D)\cong\pi_1(\Int C_1)*\pi_1(\Int C_2).
\]
If $\pi_1(\Int C_1)$ is Hopfian and $\pi_1(\Int C_2)\ne1$, then
$D\succ C_1$.
\end{proposition}

\begin{proof}
It suffices by symmetry to show that $D\succeq C_1$.
Take a closed half-ball $Q$ in a collar of a boundary
neighborhood of the attaching disk in $C_1$ so that
$F=Q\cap\Bd C_1$ is an $(n-1)$-disk containing the
attaching disk in its relative interior. Denote the other
disk $\Cl(\Bd Q-F)$ by $R$. Adjoin to $Q$ the handle and
$C_2$ to obtain a crumpled cube $K$. Thus in passing from
$C_1$ to $D$ we have replaced $Q$ by $K$, keeping
$R=K\cap\Cl(C_1-Q)$ fixed.

Map $\Bd K$ homeomorphically onto $\Bd Q$ by the identity on $R$
and an extension of the identity on its rim over the complementary
disks. By \cite[Theorem~3.2]{DG} we can extend this homeomorphism
to a map of $K$ into $Q$ taking $\Int K$ into $\Int Q$. Extend
over the rest of $D$ by the identity. Now $\Bd K\cap\Int D=\Int R$
is fixed. Thus the map $f:D\to C_1$ takes $\Int D$ into $\Int C_1$
and $f$ maps $\Bd D$ homeomorphically onto $\Bd C_1$. Now
interchange $C_1$ and $C_2$.

To compute $\pi_1(\Int D)$, cut $\Int D$ along the open
middle disk of the handle and enlarge each piece slightly
across this disk. By collaring, the two open sets so obtained
have the homotopy types of $\Int C_1$ and $\Int C_2$,
respectively. Their intersection is the product of an
open disk and an open interval. Now apply van Kampen's
theorem.

Let $G_i=\pi_1(\Int C_i)$. If $C_1\succeq D$, follow the
induced epimorphism of $G_1$ onto $G_1*G_2$ by the natural
retraction onto $G_1$. If $G_1$ is Hopfian, the composite
is an isomorphism. Since the first map is onto, the
retraction is one-to-one, implying $G_2=1$.
\end{proof}

How can one obtain strictness when both interior groups
are trivial? In dimension three it sometimes suffices to
count nonpiercing points.

\begin{proposition}\label{prop:nonpiercing}
Let $C$ be a crumpled $3$-cube with a locally collared boundary
disk and exactly $k$ nonpiercing points, where $0<k<\infty$. For
each $r\ge2$, the $r$-fold collared disk pasting of copies of $C$
is strictly wilder than $C$.
\end{proposition}

\begin{proof}
Denote by \(D\) the \(r\)-fold pasting of \(C\). According to
Proposition~\ref{prop:pasting}, \(D \succeq C\). We first show that \(D\)
has exactly \(rk\) nonpiercing points.

By definition \(p \in \Bd C\) is a piercing point if for some embedding of
\(C\) a tame arc pierces \(\Bd C\) at the image of \(p\)
\cite[Definition~2.6]{DG}. It is not clear from the definition that this is
a local property. However, McMillan's criterion, recalled just after
\cite[Definition~2.6]{DG}, says that in dimension three \(p\) is a piercing
point if and only if \(C - \{p\}\) is locally simply connected at \(p\).
Thus the property depends only on a neighborhood of \(p\) in \(C\).

In particular each point of a locally collared attaching disk is a piercing
point. Consequently each of the \(k\) nonpiercing points in each copy of
\(C\) has a neighborhood unaffected by the pasting. All the new boundary
points are locally collared and hence are piercing points. This proves the
claim.

Were \((C, D, h) \in \W_3\), \(h\) would take piercing points to piercing
points \cite[Theorem~3.20]{DG}. Hence \(h^{-1}\) would have to take
the~\(rk\) nonpiercing points of~\(D\) into the set of~\(k\) nonpiercing
points of~\(C\), an impossibility. See also \cite[Theorem~5.15]{DG}.
\end{proof}

For example, pasting together two copies of a crumpled
$3$-cube with a single nonpiercing point gives one with
two nonpiercing points.

In the next construction we want to be able to tell which
members of a sequence of crumpled cubes were used in a
pasting. We do this by looking at the components of the
wild set.

\begin{theorem}\label{thm:boolean}
Fix $n\ge3$. Let $\{K_j\}_{j\ge1}$ be a sequence of crumpled
$n$-cubes, each admitting a locally collared boundary disk. Suppose
their wild sets $W_j$ are nondegenerate and connected, and that
$W_j$ embeds in $W_k$ only when $j=k$. Then there is a family
$\{C_A:A\subset\mathbb N\}$ of crumpled $n$-cubes such that
\[
 C_A\succeq C_B\quad\Longleftrightarrow\quad A\supseteq B.
\]
In particular, $C_A\succ C_B$ exactly when $A$ properly contains $B$.
Moreover,
\[
 \pi_1(\Int C_A)\cong\mathop{*}_{j\in A}\pi_1(\Int K_j).
\]
\end{theorem}

\begin{proof}
Let~\(z\) be a point of the boundary of a round \(n\)-ball \(P\). About this
point choose concentric closed balls \(T_0, T_1, \ldots\) of strictly
decreasing radii tending to zero, each of which cuts a cap off \(P\). We
shall make the~\(j\)th pasting in the open set~\(\Int T_{j - 1} - T_j\), so
that \(T_i\) contains all the pastings for which \(j > i\) and no others.

In this open set take a small closed round ball \(B_j\) about a point
of~\(\Bd P\) and meeting \(\Bd P\) in an \((n - 1)\)-disk. Inside \(\Int
B_j\) take a small copy of~\(K_j\) off \(P\) and connect the locally
collared disk of~\(\Bd K_j\) to a disk on~\(\Bd P\) by a handle otherwise
disjoint from~\(P\) and~\(K_j\). Adjoin to~\(P\) the \(K_j\)'s and their
handles for~\(j \in A\). Call the resulting set \(C_A\). Thus \(C_
\varnothing = P\).

To see that \(C_A\) is a crumpled cube, note that in each such \(B_j\) we
have merely replaced the disk \(B_j \cap \Bd P\) by another disk having the
same boundary. Map the former homeomorphically onto the latter keeping the
boundary fixed, and use the identity elsewhere on~\(\Bd P\).
Since~\(\{B_j\}\) is a null sequence, we have an embedding of~\(\Bd P\)
in~\(S^n\). Clearly \(C_A\) is the closure of the complementary domain
containing \(\Int P\).

If~\(B \subseteq A\), undo the pastings corresponding to \(j \in A - B\) as
in the proof of Proposition~\ref{prop:pasting}. More precisely, for each
such \(j\) choose the half-ball \(Q_j\) in~\(P \cap \Int B_j\) and map the
union of~\(Q_j\), the handle and \(K_j\) back to~\(Q_j\). Use the identity
elsewhere. Again the diameters of the~\(B_j\) tend to zero. Thus we have a
map of~\(C_A\) into \(C_B\) taking \(\Int C_A\) into \(\Int C_B\) and~\(\Bd
C_A\) homeomorphically onto \(\Bd C_B\).

Conversely, suppose \((C_A, C_B, h) \in \W_n\) and let~\(j \in B\). Then
\(h^{-1}(W_j)\) is a nondegenerate continuum in~\(W_{C_A}\). Away from~\(z\)
the wild points of~\(C_A\) are precisely the points of the~\(W_k\)'s, \(k
\in A\). Thus \(h^{-1}(W_j)\) meets some \(W_k\). But \(\Bd B_k\) separates
\(W_k\) from all the remaining wild points, including \(z\) in case \(A\) is
infinite. It follows that \(h^{-1}(W_j) \subset W_k\), whence \(j = k\) by
hypothesis. This gives \(B \subseteq A\).

To compute the fundamental group, exhaust \(\Int C_A\) by the open sets
\(\Int C_A - T_i\), \(i \geq 1\). At the~\(i\)th stage we have the interior
of the finite pasting of the~\(K_j\)'s, \(j \in A\), \(j \leq i\), to the
ball \(\Cl (P - T_i)\). Choose a basepoint in~\(\Int P - T_1\) and paths to
the summands as they occur. Keeping these paths fixed, we see by
Proposition~\ref{prop:pasting} that passage to the next stage adds the free
factor \(\pi_1 (\Int K_{i + 1})\) if \(i + 1 \in A\) and leaves the group
unchanged otherwise. Since each loop and each homotopy of loops lies in some
\(\Int C_A - T_i\), the assertion follows.
\end{proof}

For~\(n \geq 6\) we shall obtain the~\(K_j\)'s by smearing one and the same
crumpled \(n\)-cube as in Daverman \cite{Smear}. Recall that a
\emph{smearing} is a cell-like map of one crumpled cube onto another taking
interior homeomorphically onto interior.

As wild sets we shall use the~\(p\)-adic solenoids \(\Sigma_p =
\varprojlim(S^1, z \mapsto z^p)\), one for each prime \(p\).

\begin{lemma}\label{lem:solenoids}
If $p$ and $q$ are distinct primes, $\Sigma_p$ does not embed in
$\Sigma_q$.
\end{lemma}

\begin{proof}
Let~\(X\) be a nondegenerate proper subcontinuum of~\(\Sigma_q\). Let the
projections be \(\pi_i\). For some \(i\), \(\pi_i(X)\) misses an open arc,
since the sets \(\pi_i^{-1}(U)\), \(U\) an open arc, form a basis. If~\(I\)
is the complementary closed arc, then \(\pi_{i + 1}(X)\) is contained in one
of the~\(q\) arcs over \(I\) by connectedness. On each such arc \(z \mapsto
z^q\) is one-to-one. Thus \(\pi_i(x)\) determines \(\pi_{i + 1}(x)\) for~\(x
\in X\) and by induction all the other coordinates. Hence \(X\) is an arc.

\(\check H^1(\Sigma_p;\mathbb{Z}) \cong \mathbb{Z}[1/p]\), since the bonding
maps induce multiplication by~\(p\). Thus \(\Sigma_p\) is not an arc.
Moreover, \(\mathbb{Z}[1/p]\) is~\(p\)-divisible while \(\mathbb{Z}[1/q]\)
is not, so \(\Sigma_p\not \cong \Sigma_q\).
\end{proof}

\begin{lemma}\label{lem:models}
For $n\ge6$ and every prime $p$, there is a crumpled $n$-cube
$K_p$ whose exact wild set is homeomorphic to $\Sigma_p$.
The cube has a locally collared boundary disk.
\end{lemma}

\begin{proof}
Notice that \(\Sigma_p\) embeds in~\(\mathbb{R}^3\). Indeed, in a nested
sequence of solid tori arrange that each meridional disk over \(z\) lie in
the one over \(z^p\) at the preceding stage and that the diameters of these
disks tend uniformly to zero. Being a nondegenerate continuum, \(\Sigma_p\)
has no isolated points. Apply Theorem~\ref{wt:realize} below to obtain the
\(K_p\)'s with homeomorphic interiors. Since \(\dim\Sigma_p = 1 < n - 1\), a
small coordinate disk off the solenoid in~\(\Bd K_p\) will do.
\end{proof}

\begin{proof}[Proof of Theorem~\ref{thm:powerset}]
Apply Lemmas~\ref{lem:models} and~\ref{lem:solenoids} to see that the cubes
\(K_p\), one for each prime \(p\), satisfy the hypotheses of
Theorem~\ref{thm:boolean}. This proves the first assertion.

Index the summands by the rationals in~\((0, 1)\). Then \(A_t = \mathbb{Q}
\cap (0, t)\), \(0 < t < 1\), gives the required chain, since~\(s < t\)
implies \(A_s\subsetneqq A_t\), hence \(C_{A_t} \succ C_{A_s}\).

To obtain the antichain use the positive integers again and choose just one
integer out of each pair \(2j - 1, 2j\). More precisely, given \(A \subseteq
\mathbb{N}\) let \(A^* = \{2j:j \in A\} \cup \{2j - 1:j \notin A\}\).
For~\(A \neq B\), we may assume \(j \in A - B\). Then \(2j \in A^*-B^*\)
while \(2j - 1 \in B^*-A^*\). Consequently \(C_{A^*}\) and~\(C_{B^*}\) are
incomparable.
\end{proof}

We cannot use these wild sets for~\(n = 3\) since~\(\Sigma_p\) does not
embed in~\(S^2\). Otherwise Alexander duality would give \(\widetilde
H_0(S^2 - \Sigma_p;\mathbb{Z}) \cong \mathbb{Z}[1/p]\), a nonzero
\(p\)-divisible free abelian group, an impossibility.

\begin{corollary}\label{cor:samegroups}
For $n\ge6$ there are countably many pairwise incomparable crumpled
$n$-cubes with homeomorphic interiors. There is also an antichain of
cardinality $2^{\aleph_0}$ whose members all have isomorphic interior
groups.
\end{corollary}

\begin{proof}
Choose the~\(K_p\)'s as in the proof of Lemma~\ref{lem:models}. Since no one
of the solenoids embeds in another, Proposition~\ref{prop:incomparable}
gives incomparability. Moreover, the interiors are homeomorphic by
\cite[Proposition~1.3]{Smear}, since we smeared the same cube.

Let~\(G\) be the common interior group. In the antichain in the proof of
Theorem~\ref{thm:powerset}, each pair \(2j - 1, 2j\) contributes one copy
of~\(G\), whichever index is used. Thus Theorem~\ref{thm:boolean} gives the
same free product of countably many copies of~\(G\) in each case.
\end{proof}

\section{A marked Antoine--Alexander comparison}\label{sec:antoine-alexander}
For distinct primes \(p, q\) the~\(p\)-adic solenoid cannot be embedded in
the~\(q\)-adic solenoid. This was enough to establish incomparability in the
preceding corollary. Here and in the next section all the wild sets are
Cantor sets. In comparing the crumpled \(3\)-cubes we will make use of the
linking of the defining tori in~\(S^3\).

\subsection{The marked four-link model}
Consider the untwisted four-link Antoine construction. In a solid torus
place a standard cyclic chain of four solid tori, each inessential in the
original one. Join the incoming disk to a disk on each of the four solid
tori by a rooted tree. Thicken the edges of the tree to form thin tubes.
Repeat the construction in each of the four solid tori with the same
markings. We require that the mesh of the defining tori tend to zero. The
endpoints of the tree form a Cantor set~\(A\) which, together with the tube
bodies, gives a \(3\)-cell \(F_A\) \cite[Section~2.1]{DV}. Let
\[
 C_A=S^3\setminus\Int F_A.
\]
Denote by~\(F_H\) the Alexander horned cell obtained by the pillbox
construction of \cite[pp.~47--51]{DV} and let \(C_H = S^3 \setminus \Int
F_H\).

To show that $C_A\succeq C_H$, we leave out two of the four
solid tori and the tubes leading to them at the first stage. Do
the same in each of the two remaining solid tori at the second
stage, leaving us with four solid tori. Continuing in this
fashion we shall obtain a $3$-cell in $F_A$ ambiently equivalent
to $F_H$. Here it matters which two tori we retain and how the
tubes run from the root to these tori. The word \emph{untwisted}
applies to the connecting tree as well as to the chain. We make
no assertion for arbitrary knotting or rerouting of the tubes.

For convenience we describe a polygonal model in the parent torus
\[
 T=\bigl([-14,14]^2\setminus(-6,6)^2\bigr)\times[-4,4].
\]
In the plane $z=0$ take a ribbon of width $1$ with flat end caps
and center arc
\[
 (-1,10),(-10,10),(-10,-10),(-1,-10)
\]
running around the west side of $T$. Its boundary will be the
core of the west torus. A half turn $(x,y,z)\mapsto(-x,-y,z)$
gives the corresponding ribbon and core on the east side.
For the north and south cores use the boundaries of the vertical
rectangles $[-2,2]\times\{\pm10\}\times[-2,2]$, respectively.

Let $r=(12,0,0)$ be the root of the connecting tree. The tree
meets the four cores at $E=(10.5,0,0)$, $W=(-10.5,0,0)$,
$N=(0,10,2)$ and $S=(0,-10,-2)$. More specifically, the stems
from $r$ to $E,N,S,W$, in that order, are the polygonal arcs
with vertices
\begin{align*}
 &r,E;\\
 &r,(12,12,1),(0,12,1),N;\\
 &r,(12,-12,-1),(0,-12,-1),S;\\
 &r,(12.5,12.5,0),(-12.5,12.5,0),(-12.5,0,0),W.
\end{align*}
To get to $S$ from $r$ one goes around the southeast corner of $T$, while
to get to $W$ one follows the outer edge along the north
and west sides. Thicken the cores and stems by taking small
regular neighborhoods, using the preferred framings of the
unknotted cores. Use the segment from $(14,0,0)$ to $r$ as
the incoming stub in a noninitial torus, with a small disk on $x=14$ as
its incoming disk. At each child use the same marking in its own coordinates,
matching its incoming disk to the end of the corresponding stem.
Omit the stub at the initial vertex.

At the first stage retain just the west and south tori and the
stems leading to them. Do the same in each of these tori and
continue inductively. Denote by $X$ the Cantor subset of $A$
corresponding to the ends of this binary tree.
Take a smaller concentric disk product in the $D^2\times I$
corresponding to each edge of the binary tree. Fit these products
together by means of smaller balls at the vertices. We call
such a neighborhood of the tree a \emph{coaxial} neighborhood.
We shall choose it so that upon adjoining $X$ we get a $3$-cell
in $F_A$ meeting $\Bd F_A$ precisely in $X$.

In order to obtain a standard flattening of $C_A$ relative to
$X$ we need to know how the smaller cell is embedded in $F_A$.
To identify it with $F_H$ we need to know how it is embedded in
$S^3$. We first show how to obtain one stage of the Alexander
pillbox construction.

\subsection{The two retained branches}

\begin{lemma}[The retained template]\label{aa:template}
Delete the east and north children and their branches from the above
template. An ambient isotopy fixed near $\Bd T$ puts the two
retained tori and their stems in an unknotted solid torus $T'$
parallel to $T$ before the incoming stub is added. There is a
meridional pillbox $P$ in $T'$ with the following properties.
\begin{enumerate}
\item $T'=B\cup P$, where $B$ is a $3$-ball and $B\cap P$ is the
disjoint union of the two end disks of $P$.
\item $B$ is a regular neighborhood of the retained rooted tree
outside $P$.
\item The retained tori lie in $\Int P$. With their terminal
necks they form the standard simply linked pair in $P$, one
neck meeting each end disk.
\item The isotopy preserves the incoming disk and the preferred
framings of the child tori.
\end{enumerate}
Include the thickened stub in $B$ and $T'$ when present.
\end{lemma}

\begin{proof}
Recall that the west ribbon has center arc
\[
 \alpha=(-1,10),(-10,10),(-10,-10),(-1,-10)
\]
in the plane $z=0$. Of the two points where the south core
meets this plane, $(-2,-10,0)$ is interior to the disk bounded by
the west core and $(2,-10,0)$ is exterior to it. We shall shorten
the ribbon from its northern end, leaving the southern end fixed
so as to preserve the Hopf linking. Figure~\ref{aa:fig:shortening}
shows three positions of the ribbon. We use polygonal coordinates
for the first slide and round the corners of the ribbon and of
$\alpha$ before shortening the ribbon.

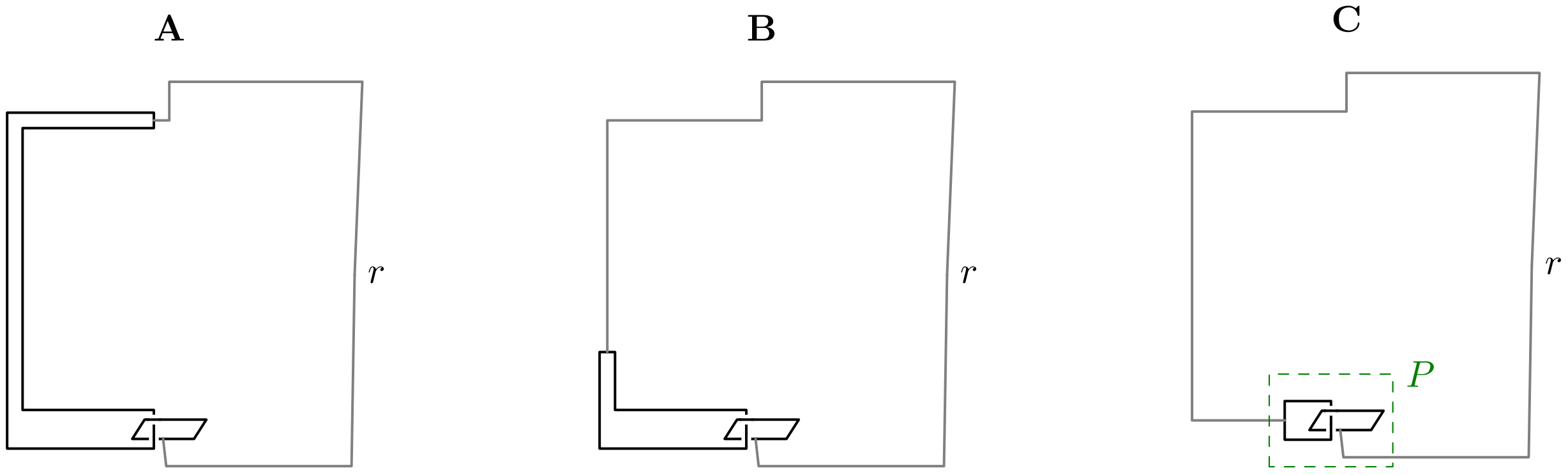
\begin{figure}[ht]
\centering
\begin{tikzpicture}[scale=.16,line cap=round,line join=round]
\draw[black,line width=.75pt] (-1.00000,10.00000) -- (-1.00000,9.50000) -- (-9.50000,9.50000) -- (-9.50000,-8.75000) -- (-1.00000,-8.75000) -- (-1.00000,-11.25000) -- (-10.50000,-11.25000) -- (-10.50000,10.50000) -- (-1.00000,10.50000) -- (-1.00000,10.00000);
\draw[black,line width=.75pt] (-0.40000,-10.62500) -- (-2.40000,-10.62500) -- (-1.60000,-9.37500) -- (2.40000,-9.37500) -- (1.60000,-10.62500) -- (-0.40000,-10.62500);
\draw[gray,line width=.75pt] (12.00000,0.00000) -- (12.50000,12.50000) -- (0.00000,12.50000) -- (0.00000,10.00000) -- (-1.00000,10.00000);
\draw[gray,line width=.75pt] (12.00000,0.00000) -- (11.80000,-12.38750) -- (-0.20000,-12.38750) -- (-0.40000,-10.62500);
\fill[white] (-1.00000,-10.62500) circle[radius=.32];
\draw[black,line width=.75pt] (-1.00000,-10.17500) -- (-1.00000,-11.07500);
\fill[white] (-1.00000,-9.37500) circle[radius=.32];
\draw[black,line width=.75pt] (-1.45000,-9.37500) -- (-0.55000,-9.37500);
\node at (0,16) {\textbf{A}};
\node[right] at (12.00000,0.00000) {$r$};
\end{tikzpicture}\hfill\begin{tikzpicture}[scale=.16,line cap=round,line join=round]
\draw[black,line width=.75pt] (-10.00000,-5.00000) -- (-9.50000,-5.00000) -- (-9.50000,-8.75000) -- (-1.00000,-8.75000) -- (-1.00000,-11.25000) -- (-10.50000,-11.25000) -- (-10.50000,-5.00000) -- (-10.00000,-5.00000);
\draw[black,line width=.75pt] (-0.40000,-10.62500) -- (-2.40000,-10.62500) -- (-1.60000,-9.37500) -- (2.40000,-9.37500) -- (1.60000,-10.62500) -- (-0.40000,-10.62500);
\draw[gray,line width=.75pt] (12.00000,0.00000) -- (12.50000,12.50000) -- (0.00000,12.50000) -- (0.00000,10.00000) -- (-1.00000,10.00000) -- (-10.00000,10.00000) -- (-10.00000,-5.00000);
\draw[gray,line width=.75pt] (12.00000,0.00000) -- (11.80000,-12.38750) -- (-0.20000,-12.38750) -- (-0.40000,-10.62500);
\fill[white] (-1.00000,-10.62500) circle[radius=.32];
\draw[black,line width=.75pt] (-1.00000,-10.17500) -- (-1.00000,-11.07500);
\fill[white] (-1.00000,-9.37500) circle[radius=.32];
\draw[black,line width=.75pt] (-1.45000,-9.37500) -- (-0.55000,-9.37500);
\node at (0,16) {\textbf{B}};
\node[right] at (12.00000,0.00000) {$r$};
\end{tikzpicture}\hfill\begin{tikzpicture}[scale=.16,line cap=round,line join=round]
\draw[black,line width=.75pt] (-4.00000,-10.00000) -- (-4.00000,-8.75000) -- (-1.00000,-8.75000) -- (-1.00000,-11.25000) -- (-4.00000,-11.25000) -- (-4.00000,-10.00000);
\draw[black,line width=.75pt] (-0.40000,-10.62500) -- (-2.40000,-10.62500) -- (-1.60000,-9.37500) -- (2.40000,-9.37500) -- (1.60000,-10.62500) -- (-0.40000,-10.62500);
\draw[gray,line width=.75pt] (12.00000,0.00000) -- (12.50000,12.50000) -- (0.00000,12.50000) -- (0.00000,10.00000) -- (-1.00000,10.00000) -- (-10.00000,10.00000) -- (-10.00000,-10.00000) -- (-4.00000,-10.00000);
\draw[gray,line width=.75pt] (12.00000,0.00000) -- (11.80000,-12.38750) -- (-0.20000,-12.38750) -- (-0.40000,-10.62500);
\fill[white] (-1.00000,-10.62500) circle[radius=.32];
\draw[black,line width=.75pt] (-1.00000,-10.17500) -- (-1.00000,-11.07500);
\fill[white] (-1.00000,-9.37500) circle[radius=.32];
\draw[black,line width=.75pt] (-1.45000,-9.37500) -- (-0.55000,-9.37500);
\node at (0,16) {\textbf{C}};
\node[right] at (12.00000,0.00000) {$r$};
\draw[green!50!black,dashed] (-5,-13) rectangle (3,-7);
\node[green!50!black,right] at (3,-7) {$P$};
\end{tikzpicture}
\caption{The west stem attaches to the free cap in A and follows
the center arc as the ribbon shortens in B. The linked southern
end stays fixed. In C the linked pair lies in $P$ and the gray
stems follow the complementary arc in the parent torus.
The southern crossing region is enlarged vertically for clarity.}
\label{aa:fig:shortening}
\end{figure}

The west stem can be moved to the free cap by a disk slide.
In the plane $z=0$ consider the polygon with successive vertices
\[
\begin{gathered}
 (0,12.5),\ (-12.5,12.5),\ (-12.5,0),\ (-10.5,0),\\
 (-10.5,10.5),\ (-1,10.5),\ (-1,10),\ (0,10).
\end{gathered}
\]
Its interior lies in $\Int T$ and misses the retained graph.
Slide the attachment from $W$ along the outer edge to the
middle of the northern cap and push the stem across this disk.
This leaves the incoming stub and the southern branch fixed.
In part A the stem from $r$ now runs through
\[
 (12.5,12.5,0),(0,12.5,0),(0,10,0),(-1,10,0).
\]

As the cap moves along $\alpha$ we lengthen the stem by just
that portion of $\alpha$ traversed by the cap. That is, when
the middle of the cap is at $\alpha(t)$, the part added to
the stem is $\alpha|_{[0,t]}$ and the west core bounds a ribbon
about $\alpha|_{[t,1]}$ (part B). Stop when the cap reaches
$(-4,-10,0)$. In this way the west stem meets the ribbon
only at the moving cap and the points $(-2,-10,0)$ and $(2,-10,0)$
remain, respectively, inside and outside the ribbon.
In shortening the ribbon along the north and west sides of $T$
we miss the south stem. Extend this isotopy of the graph to an
ambient isotopy of $T$ fixing the incoming disk and carrying along
the small regular neighborhoods with their product framings.

In part C the west core bounds the rectangle
\[
 [-4,-1]\times[-10.5,-9.5]\times\{0\},
\]
which the south core pierces just once, at $(-2,-10,0)$.
Both rectangles lie in the interior of
\[
 P_0=[-5,3]\times[-13,-7]\times[-3,3]\subset\Int T.
\]
We have a Hopf link in~\(P_0\). Let~\(w = (-5, -10, 0)\) and~\(s = (3, -12,
-1)\) be the points where the west and south stems respectively enter
\(P_0\). From \(w\) we already have a straight neck. For~\(s\) use the
polygon
\[
\begin{gathered}
 (3,-12,-1),\ (0,-12,-1),\ (0,-10,-2),\\
 (2,-10,-2),\ (2,-10,0),\ (3,-10,0).
\end{gathered}
\]
Cone it from an interior point of \([0, 3] \times [-12, -10] \times [-2,
0]\), on whose boundary it lies. This gives a disk \(\Delta\)
with~\(\Int\Delta\) missing the two cores and the stems. Using \(\Delta\),
slide the attachment on the south core to~\((2, -10, 0)\) and slide \(s\)
to~\((3, -10, 0)\) on the face \(x = 3\), adjusting the stem in a collar of
that face. Both necks are now straight. Thus the linked pair with the necks
is in standard position relative to the opposite faces. Round \(P_0\) and
taper its ends to the attaching disks to obtain \(P\).

Let~\(B\) be a regular neighborhood of the tree outside \(\Int P\), meeting
\(P\) in the end disks. Prior to the slide across \(\Delta\) the segment
\([w, s]\) together with the stems outside \(P_0\) gives a core of~\(B \cup
P\). Its projection runs once around the planar annulus and is simple. The
incoming stub projects to an arc meeting it only at~\(r\). Straighten the
heights, cut the outer annulus along the stub and use annular coordinates.
In this way we take the core and stub to a core and a radial segment by an
isotopy fixed near \(\Bd T\). In particular before adjoining the stub the
torus is a regular neighborhood of a core parallel to that of~\(T\). The
final slide and adjustment of~\(P_0\) carry this description along.
\end{proof}

\subsection{The intrinsic position of the pruned cell}

\begin{lemma}[Coaxial pruning]\label{aa:collar}
The retained binary neighborhood can be chosen to be a cell
$F_B\subset F_A$ with
\[
 F_B\cap\Bd F_A=X,\qquad F_B\setminus X\subset\Int F_A,
\]
such that the pair $(F_A,F_B)$ is intrinsically homeomorphic to
\[
 \bigl(B^3,\{tu:u\in S^2,\ 0\le t\le\rho(u)\}\bigr),
\]
where $0<\rho\le1$ is continuous and $\rho^{-1}(1)$ corresponds
to $X$. In particular, $S^3\setminus\Int F_B$ is a standard
flattening of $C_A$ relative to $X$.
\end{lemma}

\begin{proof}
For the time being disregard the embedding of $F_A$ in $S^3$.
In $B^3$ cut off four disjoint caps corresponding to the first
four descendant cells of $F_A$. In each cap cut off four smaller
disjoint caps and continue in this manner, with mesh tending
to zero. Denote by $\Omega_s$ the closed disk cut out on $S^2$
by the cap at $s$, $|s|\ge1$. Take the four succeeding disks in $\Int\Omega_s$.
In this way the ends of the tree give a copy
$\bigcap_n\bigcup_{|s|=n}\Omega_s$ of $A$ in $S^2$.

At each vertex of the retained tree the smaller ball joins
the smaller concentric disk products at the incoming, west and
south outlets. The larger neighborhood has in addition the
two branches to the east and north. To match two such pairs
of regular neighborhoods we need only match the disk products
at the marked outlets and extend over the vertex balls. We
therefore want the ball determined by $\rho$ to enter the
west and south caps through smaller disks and to miss the
other two altogether.

Of the first four disks retain just the west and south ones.
Do the same in each retained disk at each succeeding stage.
Let $R_0=S^2$ and let $R_n$ be the union of the $2^n$ disks kept at the
$n$th stage. Denote by $D_n$ the union of the disks omitted
at this stage whose immediate predecessors were kept. Since
$R_n$ and $D_n$ are disjoint closed subsets of $\Int R_{n-1}$,
there is a continuous function $\psi_n:S^2\to[0,1]$ such that
\[
 \psi_n|R_n=1,\qquad
 \psi_n|\bigl(D_n\cup(S^2\setminus\Int R_{n-1})\bigr)=0.
\]
Here $\Int R_0=S^2$. Let
\begin{equation}\label{eq:radialtree}
 \rho(u)=\frac12+\sum_{n=1}^{\infty}2^{-n-1}\psi_n(u),\qquad
 b_n=1-2^{-n-1},\qquad a_n=\frac{b_{n-1}+b_n}{2}.
\end{equation}
By uniform convergence \(\rho\) is continuous. Note that \(b_n\) is the sum
of~\(1/2\) and the first \(n\) coefficients in the series. On~\(R_n\) the
first \(n\) functions are all one, while off \(\Int R_n\) all succeeding
functions vanish. Hence \(\rho \geq b_n\) on~\(R_n\) and~\(\rho \leq b_n\)
off \(\Int R_n\). In particular, \(1/2 \leq \rho \leq 1\) and \(\rho^{-1}(1)
= \bigcap_n R_n = X_0\).

We next describe the caps. For this purpose let
\[
 Q_s=\{ru:u\in\Omega_s,\ a_n\le r\le1\},\qquad |s|=n.
\]
Starting with~\(B^3\), consider the four successors of a retained cap. On
the east and north disks \(\psi_j = 0\) for every \(j \geq n\). Hence \(\rho
= b_{n - 1} < a_n\) there and the smaller ball misses these two caps.

On each of the remaining disks \(\Omega_s\), \(\rho \geq b_n > a_n\)
and~\(\rho = b_n\) on~\(\Bd\Omega_s\). Thus the intervals \([a_n,
\rho(u)]\), \(u \in \Omega_s\), give a \(3\)-cell in~\(Q_s\), by linear
rescaling. Notice that its attaching disk is the bottom of~\(Q_s\) together
with the portion of the sides between heights \(a_n\) and~\(b_n\). Hence it
lies in the interior of the attaching disk of~\(Q_s\).

Here is a way to match the pairs at a vertex. In the angular disk of a
retained vertex of depth \(m\) (use \(S^2\) at the root) remove the
interiors of the retained child disks and call the remainder \(Q\). Between
the two vertex balls, before cutting off the discarded children, the region
over \(Q\) consists of the intervals \([\rho(u), 1]\). Since \(\rho \leq
b_{m + 1} < 1\) there, this is a product \(Q \times I\). Cutting off a
discarded child makes an indentation in the top of this product, since
\(\rho = b_m < a_{m + 1}\) on its disk. Straighten each indentation in a
slightly larger disk times \(I\), fixing the bottom and sides and marking
the discarded outlet on the top.

Concentric vertex balls with radial tubes to the retained outlets
give the same product. Its side annuli are the differences between
the large and small attaching disks. Match these products, keeping
the coordinates already chosen at the incoming outlet, then extend
over the smaller outlet disks and over the inner ball by coning.
At each discarded outlet extend over the whole descendant cell.
Off the ends the maps eventually agree locally. Matching ends with
the same address takes $X_0$ onto $X$ and gives continuity in both
directions by the mesh condition.

Let $b:B^3\to F_A$ denote the resulting homeomorphism of pairs.
To see that we have a standard flattening, use the radial collar
of $\Bd C_A$ in $F_A$. For $u\in S^2$ let
\[
 \lambda(b(u),t)=b((1-t/2)u),\qquad
 \mu(b(u))=2(1-\rho(u)),\qquad 0\le t\le1.
\]
Note that $\mu^{-1}(0)=X$ and
$\lambda(b(u),\mu(b(u)))=b(\rho(u)u)$. Hence
\[
 S^3\setminus\Int F_B
 =C_A\cup\{\lambda(s,t):s\in\Bd C_A,\ 0\le t\le\mu(s)\}.
\]
Strictly speaking there is one more requirement in \cite[Section~5]{DG}.
If~\(s \in \Bd C_A - X\), we want \(\operatorname{diam}\lambda(\{s\} \times
[0, \mu(s)]) < \operatorname{dist}(s, X)\). It is harmless to shorten these
intervals. Indeed, let~\(\mu'\) be a continuous function satisfying this
condition in place of~\(\mu\), with~\(0 < \mu' \leq \mu\) off \(X\)
and~\(\mu'|X = 0\). For example, one may make a constant choice locally off
\(X\) and use a partition of unity. Keep \(C_A\) fixed and send \(\lambda(s,
t)\) to \(\lambda(s, t\mu(s)/\mu'(s))\) for~\(0 \leq t \leq \mu'(s)\), \(s
\notin X\). As \(\mu|X = 0\), this gives a homeomorphism of the standard
flattening onto \(S^3 - \Int F_B\).
\end{proof}

We shall also need the following observation. In the proof of
Lemma~\ref{aa:collar}, \(R_n\) and~\(D_n\) were determined by the two trees.
For any finitely branching tree and a subtree satisfying the same conditions
on mesh and coaxial neighborhoods, use \((d - 1)\)-disks \(\Omega_s \subset
S^{d - 1}\) in dimension \(d\). Let~\(R_n\) be the union of the disks at
level \(n\) of the subtree. For~\(D_n\) use the union of the other disks at
that level with immediate predecessors in the subtree. The function \(\rho\)
is still given by \eqref{eq:radialtree}.

\subsection{Recognition of the Alexander horned cell}

Which of the four branches did we keep? For the preceding argument any two
would do. We now specify the west and south branches at every stage.

\begin{lemma}[Recognition of the pruned cell]\label{aa:recognition}
The cell $F_B$ can be chosen ambiently equivalent to the standard
Alexander horned cell.
\end{lemma}

\begin{proof}
Let~\(s\) be a word in~\(0, 1\), possibly empty. Write \(T_s\) for the
corresponding original Antoine torus and \(T_{s0}\), \(T_{s1}\) for the west
and south tori in~\(T_s\). Apply Lemma~\ref{aa:template} in~\(T_s\). It is
convenient to carry the entire finite construction back by the inverse
isotopy. Thus \(B_s \cup P_s \subset T_s\) and \(T_{s0} \cup T_{s1} \subset
\Int P_s\). In particular we are still using the original defining sequence.

For~\(i = 0, 1\) let~\(N_{si}\) be the neck from the~\(i\)th end disk
of~\(P_s\) to the incoming disk of~\(T_{si}\). Note that the last disk
serves two purposes. It is both one end of~\(N_{si}\) on~\(\partial T_{si}\)
and the foot of the stub in~\(B_{si}\). Take the smaller disk products of
Lemma~\ref{aa:collar}, carrying them with the finite isotopy. In both
instances choose the same smaller concentric subdisk of the marked disk. For
the end disks of~\(P_s\) take the cross sections of the products at which
\(N_{s0}\) and~\(N_{s1}\) meet \(B_s\). Thus the neighborhood of the tree is
the same as in the preceding lemma. Set
\[
 N_{\varnothing}=\varnothing,\qquad
 D_s=N_s\cup B_s,\qquad H_s=D_s\cup P_s .
\]
Here $D_s$ is a ball and $H_s$ is a solid torus. In particular
$H_{\varnothing}$ is unknotted.

We show that there is an ambient isotopy of \(P_s\) rel \(\partial P_s\)
taking \(H_{s0}\) onto \(N_{s0} \cup T_{s0}\) and \(H_{s1}\) onto \(N_{s1}
\cup T_{s1}\). Let \(J_i\) denote the core of \(T_{si}\), \(i = 0, 1\). By
Lemma~\ref{aa:template}, keeping the incoming disk fixed, we can move the
core and incoming stub of \(B_{si} \cup P_{si}\) onto \(J_i\) and a radial
segment in \(T_{si}\). Continue the radial segment through \(N_{si}\) to the
corresponding end disk of \(P_s\) to obtain an arc \(a_i\). Put \(G_i = J_i
\cup a_i\). Observe that \(H_{si}\) and \(N_{si} \cup T_{si}\) are regular
neighborhoods of \(G_i\) in \(P_s\) and agree near the end disk since they
have \(N_{si}\) in common. Apply uniqueness of regular neighborhoods rel
\(\partial P_s\) to the disjoint union \(G_0 \cup G_1\). This gives the
desired isotopy. In particular, \(H_{s0}\) and \(H_{s1}\) with their
attachments form the standard linked pair in \(P_s\). Consequently we get
the pillbox construction of the Alexander cell by retaining \(D_s\) and
replacing \(P_s\) by \(H_{s0} \cup H_{s1}\) for each \(s\). Since \(H_{si}
\subset P_s \subset T_s\), the mesh tends to zero. The resulting cell is
\(\bigcup_s D_s \cup X = F_B\).

It remains to match this construction with a fixed standard one, using
primes for the latter. At the root match \(P_{\varnothing}\) with
\(P'_{\varnothing}\) and the corresponding end disks, then extend over
\(D_{\varnothing}\). A twist about a meridian disk of~\(H_{\varnothing}\)
in~\(D_{\varnothing}\) changes the longitude by any integral multiple of the
meridian. Thus we can match the preferred longitudes and extend over \(S^3 -
\Int H_{\varnothing}\).

Suppose \(h:\partial P_s \to \partial P'_s\) matches the end disks. First
match the linked pairs with their necks. Choose a homeomorphism \(g:P_s \to
P'_s\) of these pairs such that \(g|\partial P_s\) has the same orientation
and correspondence of end disks as \(h\). To see that we have both choices,
use the unit circles in the~\(xy\)- and~\(xz\)-planes with centers \((-1/2,
0, 0)\) and~\((1/2, 0, 0)\), respectively, and the necks running outward
along the~\(x\)-axis. Then \((x, y, z) \mapsto (-x, z, y)\) interchanges the
disks and \((x, y, z) \mapsto (x, y, -z)\) reverses orientation.

Let \(u = h \circ (g|\partial P_s)^{-1}\). Then \(u\) preserves orientation
and takes each end disk onto itself. It is isotopic to the identity through
such maps. Indeed, after matching the disks a twist in the intervening
annulus may remain, and this is undone by rotating one disk. Perform this
isotopy in a collar of~\(\partial P'_s\) where the attachments are products.
This gives the desired extension of~\(h\).

Consider the meridional annulus cut off by~\(P_{si}\) on \(\partial
H_{si}\), \(i = 0, 1\). We have to match its boundary circles as an
unordered pair with those of the corresponding annulus on~\(\partial
H'_{si}\) by an isotopy away from the incoming disk.

Shrink the marked disk to a puncture \(p\) and identify the target torus
with \(\mathbb{R}^2/\mathbb{Z}^2\) so that the target circles are vertical.
On the closed torus the pairs are isotopic since they have the same slope.
Let \(f_t\) be such an isotopy, \(f_0 = \mathrm{id}\). Replace \(f_t\) by
\(g_t(x) = f_t(x) - f_t(p) + p\). Then \(g_t(p) = p\), and at~\(t = 1\) we
have two vertical circles missing \(p\). Now reparametrize the horizontal
circle, keeping fixed the coordinate of~\(p\), to move them into place.
Since the trace of the circles is compact and misses \(p\), isotopy
extension gives an isotopy supported off the marked disk. Extend it across a
bicollar. Now extend the boundary maps over the two meridian disks and cone
over the resulting balls. The one incident to the incoming disk
is~\(D_{si}\). Thus we have matched \(P_{si}\) with~\(P'_{si}\) for the next
step.

Let~\(h_j:S^3 \to S^3\) denote the homeomorphism obtained at stage \(j\).
Write \(\delta_j, \delta'_j\) for the respective meshes of the source and
target pillboxes. For \(k > j\), \(h_j\) and~\(h_k\) agree off the matched
pillboxes, and for~\(x \in P_s\), \(|s| = j\), we have \(h_j(x), h_k(x) \in
P'_s\). Hence \(d(h_j(x), h_k(x)) \leq \delta'_j\). In the same way
\(d(h_j^{-1}(y), h_k^{-1}(y)) \leq \delta_j\). Since both meshes tend to
zero, the uniform limits are inverse homeomorphisms matching the retained
balls and their corresponding ends.
\end{proof}

\subsection{The wildness comparison and strictness}

\begin{theorem}\label{aa:main}
For the standard four-link Antoine cube specified above,
\[
 C_A\succeq C_H\qquad\hbox{and}\qquad C_H\not\succeq C_A.
\]
Thus $C_A$ is strictly wilder than $C_H$.
\end{theorem}

\begin{proof}
Write \(C_B = S^3 - \Int F_B\). By Lemma~\ref{aa:collar} this is a standard
flattening of~\(C_A\) rel \(X\). By \cite[Section~5]{DG} the homeomorphism
\(h_B:\Bd C_A \to \Bd C_B\) extends to~\(f_B:C_A \to C_B\) with
\[
 f_B^{-1}(\Bd C_B)=\Bd C_A.
\]
Follow \(f_B\) by the homeomorphism of~\(C_B\) onto \(C_H\) given by
Lemma~\ref{aa:recognition}. This gives \(C_A \succeq C_H\).

Suppose \((C_H, C_A, h) \in \W_3\). \(W_{C_H} = K\) is a tame Cantor set
in~\(S^3\) and~\(W_{C_A} = A\) \cite[pp.~51--52]{DV}. By
\cite[Corollary~3.13]{DG}, \(A \subset h(K)\). Thus \(Y = h^{-1}(A)\) is a
Cantor subset of~\(K\), hence tame and~\(1\)-LCC in~\(S^3\). Since \(\dim Y
= 0 < 1\), Theorem~3.16 of~\cite{DG} implies that \(A = h(Y)\) is~\(1\)-LCC
in \(S^3\). Yet arbitrarily small meridians of the defining tori at each
point of~\(A\) are essential in~\(S^3 - A\) by the proof of
Proposition~\ref{ag:limits} for~\(m = 4\), a contradiction.
\end{proof}

\section{Uniform Antoine chain lengths}\label{sec:antoine-lengths}
Suppose that the wild sets of two closed $3$-cell complements are
Antoine necklaces and that the first cube is at least as wild as
the second. Then the inverse of the boundary homeomorphism embeds
the second necklace in the first. What happens to two adjacent
links of the second necklace under this embedding? We use the
degree of the extended map to show that their images are linked in
$S^3$. For necklaces of uniform chain length this forces the two
lengths to agree.

\subsection{A degree obstruction to splitting}
A nonempty compact set $Y$ in $S^3$ is \emph{nonsplittable} if
every tame $2$-sphere missing $Y$ has all of $Y$ on one side.
Two disjoint compact sets in $S^3$ are \emph{linked} if no tame
$2$-sphere has one set entirely on one side and the other entirely
on the opposite side. For compact sets the restriction to tame
spheres makes no difference, by the sphere approximation theorem
\cite[Appendix, Section 6.2]{OrtegaSG}.

\begin{lemma}[Inverse images of nonsplittable sets]\label{an:degree}
Let $F:S^3\to S^3$ be a map of nonzero degree and $Y$ a nonempty
zero-dimensional compact set in $S^3$. Suppose that each $y\in Y$
has exactly one preimage under $F$. If $Y$ is nonsplittable, so
is $F^{-1}(Y)$.
\end{lemma}

\begin{proof}
Since $Y$ is zero-dimensional, $N=S^3-Y$ is a connected orientable
open $3$-manifold. If $S$ is a tame $2$-sphere in $N$, then $Y$
lies on one side of $S$ and the closure of the other side is a
$3$-cell in $N$ by the Schoenflies theorem. By the sphere theorem
we have
\begin{equation}\label{an:pi2}
 \pi_2(N)=0.
\end{equation}
One can also apply the asphericity criterion of
\cite[Theorem~1]{Papakyriakopoulos} directly.

Suppose a tame $2$-sphere $S$ in $S^3-F^{-1}(Y)$ separates two
points $x_0,x_1$ of $F^{-1}(Y)$. Let $y_i=F(x_i)$ and let $B$ be
the closed $3$-cell bounded by $S$ containing $x_0$. Since
$F^{-1}(y_i)=\{x_i\}$, we have $y_0\ne y_1$, $y_1\notin F(B)$
and $F^{-1}(y_0)\subset\Int B$.

Identify $S^3-\{y_1\}$ with $\mathbb R^3$ by an orientation-preserving
homeomorphism and orient $S$ as the boundary of $B$. Then the
winding number of $F|_S$ about $y_0$ is $\deg(F|_B,y_0)$, which
by excision is $\deg F\ne0$. In other words,
\[
 [F|_S]\ne0\quad\hbox{in}\quad
 H_2(S^3-\{y_0,y_1\};\mathbb Z)\cong\mathbb Z.
\]
On the other hand, $F|_S$ takes $S$ into $N$, where it is
nullhomotopic by~\eqref{an:pi2} and hence nullhomologous in
$S^3-\{y_0,y_1\}$, a contradiction.
\end{proof}

\subsection{The standard Antoine linking property}
For $q\ge4$ let $A_q$ denote the standard untwisted Antoine Cantor
set obtained by placing a cyclic chain of exactly $q$ solid tori in
\emph{each} solid torus of the preceding stage, with the mesh of the
defining tori tending to zero. For a defining torus $T_v$ we call
$A_v=A_q\cap T_v$ a \emph{cylinder} and denote its children in
cyclic order by $A_{v,0},\ldots,A_{v,q-1}$. The linking graph of
the $q$ solid tori in $T_v$ is the cycle $C_q$.

Suppose \(A_{v, 0}\) and~\(A_{v, 1}\) are separated by a tame \(2\)-sphere.
By Antoine's argument there would be a \(2\)-sphere separating the two
simply linked solid tori which contain them. What happens if we delete a
nonempty relatively open subset of~\(A_{v, 0}\)? According to Lemma~10 of
the Appendix of Ortega and S\'anchez-Gabites, we can enclose the remainder
in the interior of a tame \(3\)-cell in the first solid torus. The boundary
of this cell separates the remainder from \(A_{v, 1}\) and from all the
other tori of the chain.

We shall use \cite[Appendix, Lemma 11]{OrtegaSG} in~\(T_v\) in the following
form.
\begin{equation}\label{an:rigid}
\begin{gathered}
 E\subset A_{v,i},\quad E'\subset A_{v,j},\quad i\ne j,
 \quad E,E'\text{ Cantor sets}:\\
 E,E'\text{ are linked}\quad\Longleftrightarrow\quad
 E=A_{v,i},\ E'=A_{v,j},\ i,j\text{ adjacent in }C_q.
\end{gathered}
\end{equation}
This holds for all the standard chains of length $q\ge4$, in
particular for the $4$- and $6$-chains.

\begin{lemma}\label{an:nonsplit}
Each cylinder $A_v$ is nonsplittable, as is the union of any two
adjacent children of $A_v$.
\end{lemma}

\begin{proof}
Suppose a tame \(2\)-sphere \(S\) splits \(A_v\) into \(X\) and~\(Y\). As
\(\operatorname{dist}(X,Y) > 0\) and the mesh tends to zero, we may choose a
cylinder \(A_w \subseteq A_v\) of greatest depth meeting both \(X\)
and~\(Y\). Each child of~\(A_w\) lies in~\(X\) or~\(Y\). Thus two
consecutive children lie on opposite sides of~\(S\), contradicting
\eqref{an:rigid}. Now a tame sphere splitting the union of two adjacent
children must separate them, which is impossible.
\end{proof}

In Lemma~12 of their Appendix, Ortega and S\'anchez-Gabites deal with an
ambient homeomorphism carrying a necklace onto itself. In the case of an
embedding \(\eta:A_n \hookrightarrow A_m\), the image may be contained in a
single cylinder of a later stage.

\begin{lemma}[Chain length from preservation of linking]\label{an:length}
Let $\eta:A_n\hookrightarrow A_m$ be a topological embedding, where
the two defining sequences have constant chain lengths $n$ and $m$,
respectively, and $m,n\ge4$. Suppose that for every pair of adjacent
child cylinders in $A_n$ their images under $\eta$ are linked in
$S^3$. Then $m=n$.
\end{lemma}

\begin{proof}
Since the mesh tends to zero, there is a smallest cylinder \(A_v\)
of~\(A_m\) containing \(\eta(A_n)\). It may be \(A_m\) itself. By minimality
\(\eta(A_n)\) meets at least two children of~\(A_v\).

Now choose a cylinder \(B\) of~\(A_n\) of greatest depth for which
\(\eta(B)\) still meets at least two children of~\(A_v\). Such a choice is
possible since the children of~\(A_v\) are a positive distance apart and, by
uniform continuity of~\(\eta\), the diameters of the images of the cylinders
tend uniformly to zero. Number the children \(B_0, \ldots, B_{n - 1}\)
of~\(B\) in cyclic order. By the choice of~\(B\) we can write
\[
 E_i=\eta(B_i)\subset A_{v,\sigma(i)}.
\]
Can two consecutive values of~\(\sigma\) agree? If they did,
since~\(\sigma\) is nonconstant, a cyclic renumbering would give \(\sigma(0)
\neq \sigma(1) = \sigma(2)\). Since~\(E_0\) and~\(E_1\) are linked,
\eqref{an:rigid} gives \(E_1 = A_{v, \sigma(1)}\). Hence \(E_2 \subset
E_1\), contrary to the injectivity of~\(\eta\).

Now apply \eqref{an:rigid} to all the consecutive pairs, including \(E_{n -
1}, E_0\). The \(E_i\)'s are children of \(A_v\) and consecutive ones are
adjacent. Being pairwise disjoint, they form a cycle of length \(n\)
in~\(C_m\). Hence \(n = m\).
\end{proof}

\subsection{Incomparability of the closed cell complements}
Let~\(K_q\) be the wild \(3\)-cell obtained from~\(A_q\) by adjoining the
usual null tree of tubes. We now use \(C_q\) to denote the closed \(3\)-cell
complement \(S^3 - \Int K_q\), whose wild set is~\(A_q\).

\begin{theorem}\label{an:antoine}
If $m,n\ge4$ are distinct, the standard Antoine closed cell
complements $C_m,C_n$ of uniform chain lengths $m,n$ satisfy
\[
 C_m\not\succeq C_n\qquad\text{and}\qquad C_n\not\succeq C_m.
\]
In particular, the uniform $4$-chain and $6$-chain examples are
incomparable.
\end{theorem}

\begin{proof}
We show that \(C_m \succeq C_n\) implies \(m = n\). Let \((C_m, C_n, h) \in
\W_3\). According to \cite[Corollary~3.13]{DG}, \(h(A_m)\) contains \(A_n\),
giving an embedding
\[
 \eta=h^{-1}|_{A_n}:A_n\hookrightarrow A_m
\]
of one necklace in the other. To see what happens to the linking
under $h^{-1}$, let $f$ be a map associated with $(C_m,C_n,h)$.
As in the proof of Proposition~\ref{prop:deleted}, use the Alexander
trick to extend $h$ to a homeomorphism of $K_m$ onto $K_n$.
Together with $f$ this gives a map $F:S^3\to S^3$ of absolute
degree one. Note that over each $y\in\Bd C_n$ the full inverse
image under $F$ consists of the single point $h^{-1}(y)$.

Let $Y\subset\Bd C_n$ be the union of any two adjacent child
cylinders $B_i$ and $B_{i+1}$ of $A_n$. Then $Y$ is nonsplittable
in $S^3$ by Lemma~\ref{an:nonsplit}. Now Lemma~\ref{an:degree}
assures that
\[
 F^{-1}(Y)=\eta(B_i)\cup\eta(B_{i+1})
\]
is nonsplittable. A sphere separating the two images would
split this set. Hence $\eta(B_i)$ and $\eta(B_{i+1})$ are linked,
and Lemma~\ref{an:length} gives $m=n$. Interchanging $m$ and $n$
takes care of the other comparison.
\end{proof}

Note that the above proof applies to any two closed $3$-cell
complements whose wild sets in $S^3$ are $A_m$ and $A_n$,
respectively. For $m\ne n$ the manifolds $M_{C_m}$ and $M_{C_n}$
obtained by deleting the wild sets are nonhomeomorphic. In fact,
by Corollary~\ref{cor:zeroends} a homeomorphism of $M_{C_m}$
onto $M_{C_n}$ would extend over the two Cantor sets, giving
both $C_m\succeq C_n$ and $C_n\succeq C_m$. It follows from
Theorem~\ref{thm:cubeposet} that the corresponding countable
partially ordered sets are nonisomorphic.

\subsection{Three groups in the Antoine problem}
In what follows we assume that $m\ge4$ is even. In constructing
the untwisted Antoine necklace $A_m$, start with an unknotted
solid torus $P_0$ and place in each successive parent torus a
standard cyclic chain of $m$ solid tori. Let $P_r$ denote the
union of the $m^r$ closed solid tori at stage $r$. Let $F_m$ be a
tube-tree cell over $A_m$ such that $A_m$ is intrinsically tame
in $\Bd F_m$ and $\Bd F_m$ is locally flat off $A_m$. Denote
by $C_m$ the closed $3$-cell complement $S^3-\Int F_m$.

In studying the fundamental group of $\Int C_m$ we distinguish
the following three groups.
\[
 L_{m,r}=\pi_1(S^3-\Int P_r),\qquad
 G_m=\pi_1(S^3-A_m),\qquad I_m=\pi_1(\Int C_m).
\]
Each $L_{m,r}$ is the group of a finite link. We shall describe
$G_m$ first as the direct limit of these groups and then as a
quotient of $I_m$.

\begin{proposition}\label{ag:limits}
The group $G_m$ is the union of a strictly increasing sequence of
finite-stage groups $L_{m,r}$. It is perfect and is not finitely
generated.
\end{proposition}

\begin{proof}
Each loop in $S^3-A_m$, as well as each homotopy of loops
there, misses $P_r$ for some $r$ by compactness. Hence
$G_m=\varinjlim_r L_{m,r}$.

The boundary of the initial torus is compressible from the outside. We shall
show directly that a meridian of any parent torus \(T\) has infinite order
in the complement in~\(S^3\) of the child cores.

Number the children cyclically from~\(1\) to~\(m\). In the standard even
chain the odd cores form an unlink. The even cores bound disjoint disks
in~\(\Int T\). Each disk is pierced once by each of its two odd neighbors
and misses all the other odd cores. Join the two piercings on each even
disk. These arcs together with subarcs of the odd cores give a simple closed
curve \(J\) running once around \(T\).
For instance, in \((\mathbb{R}/m\mathbb{Z}) \times D^2\) take the boundaries
of rectangles with longitudinal intervals \([i - a, i + a]\), \(1/2 < a <
1\), using short transverse intervals centered at the origin alternately
along the two coordinate axes. The joining arcs in the even disks run along
the longitudinal axis. In the four-link model of
Section~\ref{sec:antoine-alexander} use the north and south rectangles as
the even disks. Join their piercings at \((\pm 1, 10, 0)\) in the north
and~\((\pm 1, -10, 0)\) in the south, and follow a long side of each of the
east and west ribbons.

For each even disk \(E\) let~\(E^*\) denote the interior of~\(E\) with the
two piercings removed. The inclusion of~\(E^*\) into the complement of its
two odd neighbors induces a monomorphism on~\(\pi_1\)
(cf.~\cite[Claim~2.1.6]{DV}). For the latter group is free of rank two, and
the two loops about the punctures have independent linking vectors. Hence
they generate a free subgroup of rank two. By Hopficity of finitely
generated free groups these loops form a basis for this subgroup.

Now suppose \(\mu^d\), a power of the meridian of~\(T\), bounds a mapped
disk missing all the cores. Make the map transverse to the even disks rel
boundary. Consider an outermost one of the disjoint circles in the inverse
image. The corresponding loop in~\(E^*\) bounds a mapped disk missing the
two odd neighbors. Hence it bounds one in~\(E^*\). Use this filling on the
subdisk cut off by the circle and push it slightly to the side from which
the outside collar approaches, adjusting the collar as well. This removes
the circle and all those inside it without meeting a core or another even
disk. Repeating, we obtain a filling missing \(J\). But the linking number
of~\(\mu^d\) with~\(J\) is~\(\pm d\), so \(d = 0\).

Thus \(L_{m, 0} \to L_{m, 1}\) is injective, since~\(L_{m, 0}\) is generated
by the initial meridian. For~\(r \geq 1\) let~\(T\) be a component
of~\(P_r\). A loop in~\(\partial T\) which contracts in~\(T - \Int P_{r +
1}\) contracts in~\(T\). Hence its class on~\(\partial T\) is a power of the
meridian and is therefore trivial. On the outside, the meridian and
preferred longitude have independent linking vectors with the core of~\(T\)
and that of an adjacent sibling. Consequently the boundary group injects on
both sides. Adjoin the pieces \(T - \Int P_{r + 1}\) one at a time. By van
Kampen and the normal form theorem for amalgamated products we see that
\(L_{m, r} \to L_{m, r + 1}\) is injective.

On the other hand, the induced homomorphism on first homology is trivial. In
fact, by Alexander duality the meridians of the~\(m^r\) tori generate
\(H_1(S^3 - \Int P_r) \cong \mathbb{Z}^{m^r}\), and each of these meridians
has linking number zero with each of the new cores, since every child has
winding number zero in its parent. As \(H_1(S^3 - \Int P_{r + 1}) \neq 0\),
the inclusion cannot induce an epimorphism on fundamental groups.
Consequently \(L_{m, r}\) is a proper subgroup of~\(L_{m, r + 1}\) for each
\(r\). Any finite set of elements of~\(G_m\) lies in one of these subgroups
and hence fails to generate \(G_m\).

We also see that \(L_{m, r} \subseteq [L_{m, r + 1}, L_{m, r + 1}]\) since
the homomorphism on first homology is trivial. Thus \(G_m\) is perfect.
Alternatively, by Alexander duality and the zero-dimensionality of~\(A_m\)
we have \(H_1(S^3 - A_m) = \check H^1(A_m) = 0\).
\end{proof}

To pass from $I_m$ to $G_m$ it remains to see which loops
are killed upon adjoining $F_m-A_m$ to $C_m-A_m$.

\begin{proposition}\label{ag:quotient}
There is a natural epimorphism $I_m\twoheadrightarrow G_m$. More
precisely, upon identifying $\pi_1(C_m-A_m)$ with $I_m$, we have
\[
 G_m\cong I_m/
 \left\langle\!\left\langle
 \operatorname{im}\bigl(\pi_1(\Bd F_m-A_m)\to I_m\bigr)
 \right\rangle\!\right\rangle.
\]
Consequently $I_m$ is not finitely generated. It too is perfect.
\end{proposition}

\begin{proof}
Write \(S^3 - A_m = (C_m - A_m) \cup (F_m - A_m)\). The intersection \(S =
\Bd F_m - A_m\) is connected since~\(\dim A_m = 0\) and is bicollared by
local flatness. Pushing \(S\) in along the collar on the~\(C_m\) side gives
the homotopy equivalence of~\(C_m - A_m\) with~\(\Int C_m\), so \(\pi_1(C_m
- A_m) \cong I_m\).

Each loop in~\(S\) contracts in~\(F_m - A_m\). In fact the whole of~\(F_m -
A_m\) contracts to an interior point along the radii of~\(F_m\). Thus, upon
thickening the two sets slightly in the bicollar, Seifert--van Kampen gives
\(G_m\) as the quotient of~\(I_m\) by the normal closure of the image
of~\(\pi_1(S)\), as asserted.

Finite generation of~\(I_m\) would imply that of~\(G_m\), contrary to
Proposition~\ref{ag:limits}. As \(F_m\) is a \(3\)-cell, Alexander duality
gives \(H_1(\Int C_m) = \check H^1(F_m) = 0\).
\end{proof}

From a diagram of the link at stage \(r\) we can write down a presentation
of~\(L_{m, r}\). To obtain \(G_m\) in this way we must also know how the
peripheral groups are identified at successive stages. On the other hand,
Proposition~\ref{ag:quotient} describes \(G_m\) in terms of~\(I_m\) and the
inclusion of~\(\Bd F_m - A_m\) in~\(C_m - A_m\).

\subsection{A necessary condition on the ambient groups}
Suppose \((C_m, C_n, h) \in \W_3\). We already have an epimorphism
of~\(I_m\) onto \(I_n\). Is there also an epimorphism of~\(G_m\) onto
\(G_n\)? Here we assume that the wild sets are \(A_m\) and~\(A_n\),
respectively. When we extend an associated map over the complementary cells,
we must delete \(h^{-1}(A_n)\) from the domain. It is not necessary to
assume that this is all of~\(A_m\).

\begin{proposition}\label{ag:ambient-epi}
Suppose $(C_m,C_n,h)\in\W_3$ and the wild sets of these closed
cell complements are precisely $A_m,A_n$, respectively. Then there
is an epimorphism $G_m\twoheadrightarrow G_n$.
\end{proposition}

\begin{proof}
Let $X=h^{-1}(A_n)$. By wild-set containment $X\subseteq A_m$.
Since $\dim X=0$, Proposition~\ref{prop:deleted} gives a map of
$S^3\setminus X$ into $S^3\setminus A_n$ inducing an epimorphism
on fundamental groups. Thus it suffices to show that the
inclusion $S^3\setminus A_m\hookrightarrow S^3\setminus X$
induces an epimorphism on fundamental groups.

Let $\alpha$ be a loop in $S^3\setminus X$ based at
$y_0\in S^3\setminus A_m$. Write $\alpha=\alpha_1\cdots\alpha_s$
where each $\alpha_i$ lies in a coordinate ball $U_i$ missing
$X$. For $0<i<s$ join the common endpoint of $\alpha_i$ and
$\alpha_{i+1}$ to a point $y_i$ off $A_m$ by a short path
$\gamma_i$ in $U_i\cap U_{i+1}$. Let $y_s=y_0$ and let
$\gamma_0$ and $\gamma_s$ be the constant paths at $y_0$.

Since $\dim A_m=0$, $A_m$ does not separate $U_i$. Join
$y_{i-1}$ to $y_i$ by a path $\beta_i$ in $U_i\setminus A_m$.
In the simply connected set $U_i$, $\alpha_i$ is homotopic rel
endpoints to $\gamma_{i-1}\beta_i\gamma_i^{-1}$. Cancelling
successive $\gamma_i^{-1}\gamma_i$, we see that $\alpha$ is
homotopic rel basepoint in $S^3\setminus X$ to
$\beta_1\cdots\beta_s$, a loop in $S^3\setminus A_m$, as desired.
\end{proof}

\section{Krushkal and spun Bing cubes}\label{sec:krushkal-bing}
Recall that Krushkal's original sticky Cantor set $K$ in $S^n$,
$n\ge4$, is the union of two spun Bing Cantor sets $A$ and $B$
\cite[Section~2]{Krushkal}. Let $C$ and $D$ be closed
$n$-cell-complements with wild sets $K$ and $A$, respectively.
We first show that $D$ cannot be at least as wild as $C$.

Suppose $(D,C,h)\in\W_n$. Then $X=h^{-1}(K)$ is a closed
subset of $A$ and we obtain a proper map $S^n-X\to S^n-K$ of
absolute degree one. Here we cannot assume $X=A$. We shall show
that $S^n-K$ has a connected covering with nontrivial second homology,
whereas for \emph{every} closed subset $X$ of $A$ the second
homology of each covering of $S^n-X$ is trivial. All homology and
cohomology groups in this section have integer coefficients.

\begin{lemma}\label{kb:degree}
Let $f:M^n\to N^n$ be a proper map of absolute degree one between
connected oriented manifolds without boundary. If every connected
covering of $M$ has $H_2=0$, then so does every connected covering of $N$.
\end{lemma}

\begin{proof}
Let $p:N'\to N$ be a connected covering. By reversing an
orientation if necessary, we may assume $\deg f=1$. Pull back
$p$ by $f$ to obtain
\[
 M'=\{(x,y)\in M\times N':f(x)=p(y)\},\qquad f'(x,y)=y.
\]
Let $q:M'\to M$ be the projection on the first factor. The
restriction of $q$ to each component of $M'$ is a covering map
of $M$. Hence $H_2(M')=0$ by hypothesis. It suffices to show
that $f'_*$ is onto in dimension two.

Note that $f'$ is proper. In fact, for any compact set $L\subset N'$,
$f'^{-1}(L)$ is a closed subset of the compact set
$f^{-1}(p(L))\times L$. Give $M'$ and $N'$ the orientations
induced by $q$ and $p$, respectively.

Let $U$ be an evenly covered coordinate ball in $N$ and $U'$ a
component of $p^{-1}(U)$. Then $q$ takes $f'^{-1}(U')$
homeomorphically onto $f^{-1}(U)$. Since $pf'=fq$, computing
the degrees on the relative orientation classes over a compact
ball in $U$ and its lift in $U'$ gives $\deg f'=\deg f=1$,
i.e., $f'_*[M']=[N']$ for the locally finite fundamental classes.

By Poincar\'e duality \cite[Theorem~3.35]{Hatcher}, given
$z\in H_2(N')$ there exists $\alpha\in H_c^{n-2}(N')$ such that
$\alpha\frown[N']=z$. Since $f'$ is proper, $f'^*\alpha$ has
compact support meeting only finitely many components of $M'$.
By the projection formula we have
\[
 f'_*\big(f'^*\alpha\frown[M']\big)
   =\alpha\frown f'_*[M']=z.
\]
Thus $f'_*:H_2(M')\to H_2(N')$ is onto, as desired.
\end{proof}

\begin{lemma}\label{kb:bing}
Let $A\subset S^n$, $n\ge4$, be the Cantor set obtained by iterating
the standard untwisted spun Bing pattern, starting with an unknotted
$S^{n-2}\times D^2$ and requiring null mesh. For each closed subset
$X$ of $A$, every connected covering of $S^n-X$ has $H_2=0$.
The root meridian has infinite order in $\pi_1(S^n-A)$.
\end{lemma}

\begin{proof}
We make two observations about the pattern in \cite[Section~2, Figure~1]{Krushkal}. Let~\(K_0, K_1\) be the two spun spheres in a parent
tube \(T\). If~\(\mu_i\) is a meridian of~\(K_i\), the meridian of~\(T\)
represents \([\mu_0, \mu_1]\) up to orientation and choice of paths. Indeed,
the meridians in the original three-dimensional section serve as meridians
after spinning. For the description in \cite[Remark~2.6]{HKM}, begin with an
unlink \(K_0 \cup K_1 \subset S^n\). Then \(T = S^n - \Int\nu c\) for a
circle \(c\) representing \([\mu_0, \mu_1]\), and a parallel of~\(c\) is a
meridian of~\(T\). Untwisted insertion in an unknotted tube puts back \(\nu
c\). Thus we recover the unlink. Induction in disjoint \(n\)-balls gives an
unlink at each stage, irrespective of the null mesh requirement.

It follows that the exterior of any \(r \geq 1\) tubes of a given stage has
the homotopy type of
\begin{equation}\label{kb:eq:unlink}
 \bigvee_{i=1}^r S^1\ \vee\ \bigvee_{j=1}^{r-1}S^{n-1}.
\end{equation}
Indeed, put one tube in each of~\(r\) disjoint balls \(B_i\). The remaining
space \(S^n - \bigcup_i\Int B_i\) is homotopy equivalent to \(\bigvee^{r -
1}S^{n - 1}\). In~\(B_i\) the tube exterior is~\(S^1 \times D^{n - 1}\)
minus an open \(n\)-ball. Gluing this on adds a collar and a \(1\)-handle,
giving one meridional circle. Push in along a boundary collar for the open
exterior.

For a closed subset \(X\) of~\(A\) let~\(P_m\) be the union of those closed
tubes at stage \(m\) which meet \(X\). Since the mesh tends to zero,
the~\(P_m\)'s decrease to~\(X\) and
\[
 S^n-X=\bigcup_m (S^n-P_m).
\]
Let~\(p:Y \to S^n - X\) be a covering and let~\(z\) be a singular
\(2\)-cycle in~\(Y\). By compactness, \(z\) lies over \(S^n - P_m\) for some
\(m\). If~\(X \neq \varnothing\), the latter has the homotopy type of the
above wedge for the retained tubes. Otherwise it is~\(S^n\). Since~\(n - 1
\geq 3\), by lifting the homotopy equivalence we see that \(p^{-1}(S^n -
P_m)\) has the homotopy type of a complex without \(2\)-cells. Thus \(z\)
bounds there.

Now take~\(X = A\). Enclose the parent tubes of stage \(m\) in disjoint
balls, one to a ball. Choose paths in the common exterior to the boundaries
of these balls. By van Kampen we have a free product with one factor for
each ball. At stage \(m\) this factor is infinite cyclic, generated by the
parent meridian. At stage \(m + 1\) it is a free group of rank two generated
by the child meridians. Here the parent meridian represents, up to
orientation and conjugacy, their commutator \cite[Remark~2.6]{HKM} (see also
\cite[Figure~3]{Krushkal}).

Write a reduced word as a product of nonzero powers of meridians, combining
adjacent like meridians. Each power gives a nontrivial element of its
factor, and adjacent factors are distinct. Thus inclusion induces a
monomorphism at each stage. The root meridian has infinite order in the
direct limit \(\pi_1(S^n - A)\).
\end{proof}

\begin{lemma}\label{kb:torus}
Let $K=A\cup B$ be Krushkal's original sticky Cantor set in $S^n$,
$n\ge4$. There is a connected covering $N'\to S^n-K$ with
$H_2(N')\ne0$.
\end{lemma}

\begin{proof}
Let $N=S^n-K$. At a point where the two initial
$(n-2)$-spheres intersect transversely, take a $4$-disk
$D^2\times D^2$ normal to their $(n-4)$-dimensional
intersection, one factor normal to each sphere. Choose a
circle about the origin in each factor so that their
product, a Clifford torus $T^2$, misses both initial tubes.

We claim that inclusion of $T^2$ into $N$ induces a monomorphism
on fundamental groups. Denote the generators of $\pi_1(T^2)$
by $a$ and $b$, where $a$ and $b$ are meridians of the initial
spheres for $A$ and $B$, respectively. In particular, $a$ and
$b$ commute in $\pi_1(N)$.

Since $a$ is the root meridian for $A$, it has infinite order in
$\pi_1(S^n-A)$ by Lemma~\ref{kb:bing}. What happens to $b$ under
the same inclusion? Write $T^2=J_1\times J_2$ where $J_i$ is the
circle chosen in the $i$th factor. For $x\in J_1$ represent $b$ by
$\{x\}\times J_2$. This curve bounds the disk $\{x\}\times D_2$
where $\Bd D_2=J_2$. Since the first coordinate is fixed, the disk
misses the initial tube for $A$. Interchanging $A$ and $B$ we get
the corresponding assertions in $\pi_1(S^n-B)$. Applying the two
inclusion homomorphisms we obtain
\[
 a^p b^q=1\text{ in }\pi_1(N)\quad\Longrightarrow\quad p=q=0.
\]

Let $N'$ be the connected covering of $N$ corresponding to
$H=\langle a,b\rangle\cong\mathbb Z^2$. Thus the inclusion of
$T^2$ lifts to a map $j:T^2\to N'$ inducing an isomorphism on
fundamental groups.

To see that $j_*[T^2]\ne0$ it suffices to find a map $q:N'\to T^2$
so that $qj\simeq\operatorname{id}_{T^2}$. Now $N'$ has the
homotopy type of a CW complex and $T^2$ is a $K(\mathbb Z^2,1)$.
Hence there is such a map $q$ inducing the inverse of $j_*$ on
fundamental groups. Then $qj$ induces the identity on $\pi_1(T^2)$
and hence is homotopic to the identity. It follows that
$q_*j_*[T^2]=[T^2]\ne0$ and hence $H_2(N')\ne0$.
\end{proof}

\begin{theorem}\label{kb:reverse}
Let $D,C\subset S^n$, $n\ge4$, be closed cell complements whose wild
sets are, respectively, the standard spun Bing Cantor set $A$ and
Krushkal's original Cantor set $K$, up to ambient homeomorphism.
Then $D\not\succeq C$.
\end{theorem}

\begin{proof}
If $(D,C,h)\in\W_n$, then $X=h^{-1}(K)\subseteq A$ by
\cite[Corollary~3.13]{DG}. Since $X$ is zero-dimensional,
Proposition~\ref{prop:deleted} gives a proper map of $S^n-X$
to $S^n-K$ of absolute degree one. But Lemmas~\ref{kb:bing}
and~\ref{kb:degree} would then give $H_2(N')=0$ for every
connected covering $N'$ of $S^n-K$, contradicting
Lemma~\ref{kb:torus}.
\end{proof}

\subsection{The forward comparison with compatible standard trees}
To get $C\succeq D$ we will use the pruning argument of the
Antoine--Alexander example. This time we have to construct
the larger tree so that pruning it leaves the prescribed
tree for $A$. In doing so we must allow for $A\cap B$.

By a \emph{tube-tree cell} over a Cantor set $Y\subset S^n$
we mean the closure of a thickening of a locally finite rooted
tree in $S^n-Y$ with end set $Y$. Take balls about the
vertices and disk products along the edges, requiring the
mesh of the descendant bodies to tend to zero.
Compatible parametrizations of the finite tree balls
extend over the ends by matching addresses.
This gives an $n$-cell with $Y$ tame in its
boundary and the boundary locally flat off $Y$.

\begin{lemma}\label{kb:pair}
For $A\subset K=A\cup B$ as above, one can choose compatible tube-tree
cells $F_A,F_K$ over $A,K$ such that
\[
 F_A\cap\Bd F_K=A,\qquad F_A-A\subset\Int F_K.
\]
The tree retained for $A$ follows the standard binary spun Bing
defining sequence. Moreover, there are a homeomorphism
$b:B^n\to F_K$ and a continuous function $\rho:S^{n-1}\to[1/2,1]$
such that
\begin{equation}\label{kb:eq:radial}
 b^{-1}(F_A)=\{ru:0\le r\le\rho(u)\},\qquad
 \rho^{-1}(1)=b^{-1}(A).
\end{equation}
\end{lemma}

\begin{proof}
Index the tubes \(T_s\) for~\(A\) by finite binary words and write \(A_s = A
\cap T_s\). Choose distinct vertices \(v_s \in \Int T_s - K\). In~\(\Int T_s
- K\) join \(v_s\) to~\(v_{s0}\) and~\(v_{s1}\) by arcs. This is possible
since~\(\dim K = 0\), and since~\(n \geq 4\) general position assures that
the arcs meet only at common vertices.

Let $V_{\varnothing}=K$. Inductively choose clopen neighborhoods
$V_{si}$ of $A_{si}$ in $K$ lying in $V_s\cap\Int T_{si}$,
$i=0,1$. Then
\[
 V_s\cap A=A_s,\qquad V_{si}\subset V_s\quad(i=0,1).
\]
Assign $x\in K-A$ to $v_s$ for the longest word $s$ with $x\in
V_s$. Such an $s$ exists since each branch determines a point of
$A$. In this way the nonempty sets $E_s=V_s-(V_{s0}\cup V_{s1})$
partition $K-A$.

Whenever $E_s$ is nonempty it is a Cantor set, being
clopen in $K$. At $v_s$ attach a tree having $E_s$ as
its end set, just as in the proof of the Cantor enclosure
lemma. Carry out the construction in $\Int T_s$ (in $S^n$
at the root), keeping the new arcs off $K$ and disjoint from
the other trees except at the prescribed attachment points.
As in Lemma~\ref{lem:enclose}, choose finite clopen partitions of~\(E_s\).
Enclose each piece of the first partition in an open ball of diameter less
than \(2^{-|s| - 1}\). At each succeeding stage halve this bound and take
the balls for the children inside the parent ball. Again, the balls may
overlap.

Consider a subtree of the enlarged tree starting at level \(m > 0\). If its
initial vertex belongs to the original tree, the entire subtree lies in a
tube at stage \(m\). Otherwise, it lies in a ball of diameter less than
\(2^{-m}\) meeting \(K\). Since the tubes have null mesh, the enlarged tree
is locally finite off \(K\) and its end set is~\(K\).

To get \(F_K\), thicken this tree with mesh tending to zero and adjoin
\(K\). For~\(F_A\) use smaller balls at the original vertices and smaller
concentric disk products along the original edges, missing the outlets
leading to the added branches. Adjoin \(A\). Thus \(F_A - A \subset \Int
F_K\) and \(F_A \cap \Bd F_K = A\).

To locate \(F_A\) in~\(F_K\) we use the observation following
Lemma~\ref{aa:collar}. Let \(\Omega \subset S^{n - 1}\) be the disk under a
cap at level \(m\). The bottom of the cap is at radius \(a_m\). For an
outlet of the original tree, \eqref{eq:radialtree} gives \(\rho \geq b_m >
a_m\) on~\(\Omega\) and~\(\rho = b_m\) on \(\Bd\Omega\). Thus the smaller
ball enters the cap through a smaller attaching disk. At the first outlet of
an added branch \(\rho = b_{m - 1} < a_m\) throughout \(\Omega\). This cap
is missed altogether.

As before, match the disk products and vertex balls and extend over the
ends. This gives \(b\) as in \eqref{kb:eq:radial}.
\end{proof}

\begin{theorem}\label{kb:compatible}
For compatible standard tube trees as in Lemma~\ref{kb:pair}, the
Krushkal closed cell complement $C=S^n-\Int F_K$ is strictly wilder
than the spun Bing closed cell complement $D=S^n-\Int F_A$ for
every $n\ge4$.
\end{theorem}

\begin{proof}
We first show that \(C \succeq D\). How does \(D\) differ from~\(C\)? By
\eqref{kb:eq:radial} we have \(D = C \cup b(\{ru:u \in S^{n - 1}, \ \rho(u)
\leq r \leq 1\})\). Thus at each point \(b(u)\) of~\(\Bd C\) we have added
the image under \(b\) of the radial interval \([\rho(u)u, u]\). This
interval is degenerate precisely when~\(b(u) \in A\). Since \(\rho \geq
1/2\), we need only the outer half of each radius. These outer halves give
the desired collar of~\(\Bd C\) in~\(F_K\). For \(u \in S^{n - 1}\) and~\(0
\leq t \leq 1\) let
\[
 \lambda(b(u),t)=b((1-t/2)u),\qquad
 \mu(b(u))=2(1-\rho(u)).
\]
Then \(\lambda\) is a collar of~\(\Bd C\) in~\(F_K\) and \(\mu\) vanishes
precisely on~\(A\). Since \(\lambda(b(u), \mu(b(u))) = b(\rho(u)u)\), we
have
\[
 D=C\cup\{\lambda(s,t):s\in\Bd C,\ 0\le t\le\mu(s)\}.
\]
For a standard flattening \(D'\) of~\(C\) relative to~\(A\) as in
\cite[Section~5]{DG}, we need only shorten the intervals. For each \(s
\notin A\), choose \(0 < \mu'(s) \leq \mu(s)\) so small that the diameter of
\(\lambda(\{s\} \times [0, \mu'(s)])\) is less than the distance from~\(s\)
to~\(A\). A single sufficiently small positive constant will do in a
neighborhood of~\(s\). Hence a partition of unity gives a continuous choice
on~\(\Bd C - A\). Set~\(\mu' = 0\) on~\(A\).

Now follow the associated map \(C \to D'\) by the homeomorphism \(D' \to D\)
which fixes \(C\) and stretches each shortened interval linearly onto the
original interval. Since~\(\mu\vert_A = 0\), continuity holds at~\(A\).
Hence \(C \succeq D\).

It remains to show that $W_D=A$ and $W_C=K$. Since $A$ is
tame in $\Bd D$, local flatness of $\Bd D$ at a point of $A$
would imply local tameness of $A$ in $S^n$ and hence the
$1$-LCC property there. The same applies to $K$ in $\Bd C$.
Both boundaries are locally flat off the indicated sets.

Let $x\in A$ and choose a tube $T_s$ containing $x$ in a
given neighborhood $U$ of $x$. A meridian $J$ of $T_{s0}$
in $\Int T_s$ remains essential in $S^n-A$ by the proof
of Lemma~\ref{kb:bing}. Although $J$ may meet $B$, we can
move it off $B$ by a homotopy in $U-A$, just as in the last
proof of the preceding section. The argument applies in
small balls in $U-A$ since $B$ separates none of these
balls and each is simply connected. The resulting loop
in $U-K$ cannot contract even in $S^n-A$.

Thus neither $A$ nor $K$ is $1$-LCC at $x$. This includes
the case $x\in A\cap B$. Interchanging $A$ and $B$ gives the
assertion for $K$ at the remaining points. It follows
that $W_D=A$ and $W_C=K$, so $D\not\succeq C$ by
Theorem~\ref{kb:reverse}.
\end{proof}

For any $D$ and $C$ as in Theorem~\ref{kb:reverse}, $M_D$ and
$M_C$ are topologically distinct. Otherwise, by
Corollary~\ref{cor:zeroends} a homeomorphism of $M_D$ onto
$M_C$ would extend to one of $D$ onto $C$, giving
$D\succeq C$. Only in showing $C\succeq D$ in
Theorem~\ref{kb:compatible} did we use the compatibility of
the two trees.

\section{Wild-set types and exact realizations}\label{sec:wild-types}

In the preceding three sections the wild sets were Cantor
sets and we had to take into account their embeddings in $S^n$.
Suppose instead that $W_C$ is an arc and $W_D$ is a pseudo-arc.
Since neither contains a copy of the other, $C$ and $D$ are
incomparable by Proposition~\ref{prop:incomparable}. Can one
find such $C$ and $D$ with homeomorphic interiors? We will see
that this can be done for $n\ge6$.

\subsection{Three pairs of compacta}

\begin{theorem}\label{wt:pairs}
Let $I=[0,1]$, let $P$ be a nondegenerate pseudo-arc, let $W$
be the standard Warsaw circle and let $G$ be a nonplanar finite
graph, e.g., $K_5$ or $K_{3,3}$. In each of the following pairs
neither space embeds in the other.
\[
 (I,P),\qquad (S^1,W),\qquad (S^2,G).
\]
Consequently, two crumpled $n$-cubes whose wild sets are
homeomorphic to the respective members of any one of these pairs
are incomparable.
\end{theorem}

\begin{proof}
The first pair follows from hereditary indecomposability of the
pseudo-arc \cite{Bing1951}. In fact, $P$ contains no arc and every
nondegenerate subcontinuum of $I$ is an arc.

For $W$ start with the closed topologist's sine curve. Join the
right endpoint of the graph to an endpoint of the limiting vertical
interval by an arc meeting the closed sine curve only in these
two points. Since $W$ is uniquely
arcwise connected it contains no simple closed curve, and since
$W$ is not locally connected it is homeomorphic to neither an arc
nor a circle \cite[Section~1.1]{ShiYe}. These are the only
possibilities for a nondegenerate subcontinuum of $S^1$.

For the last pair, one direction follows from nonplanarity of $G$
and the other from dimension. Now apply
Proposition~\ref{prop:incomparable}.
\end{proof}

\subsection{The dimension of the boundary}
There is an obvious restriction on the dimension in which the
last pair of Theorem~\ref{wt:pairs} can be realized.

\begin{proposition}\label{wt:dimension}
If $S^2$ and a nonplanar finite graph $G$ occur as the wild sets of
two crumpled $n$-cubes, then $n\ge4$.
\end{proposition}

\begin{proof}
Since $S^2$ embeds in $S^{n-1}$, we have $n\ge3$.
The boundary of a crumpled $3$-cube is a $2$-sphere and hence
cannot contain a copy of $G$. A copy of $S^2$ in this boundary,
on the other hand, must be the entire boundary, since it is open
by invariance of domain and closed by compactness. Thus in
dimension three $W_C\cong S^2$ simply means that $\Bd C$ is wild
at each of its points.
\end{proof}

The four continua in the first two pairs are planar. For $n\ge4$,
$S^{n-1}$ can also contain copies of both $S^2$ and $G$, since
every finite graph embeds in $\mathbb R^3$. Of course, embedding
a compactum in $\Bd C$ is only the first step in making it the
wild set of $C$.

\subsection{Realization in dimensions at least six}
In order to make use of Daverman's smearing construction
\cite{Smear} we need a finite-to-one map of a Cantor set onto
the proposed wild set, together with a suitable embedding of
the mapping cylinder of this map.

\begin{lemma}\label{wt:cantor}
Every nonempty compact subset $Z$ of $\mathbb R^3$ without
isolated points is the image of a Cantor set under a finite-to-one
continuous map.
\end{lemma}

\begin{proof}
We may assume $Z\subset[0,1]^3$. Let $b$ be the restriction
of the Cantor function to the middle thirds Cantor set $K$.
Then $b^3$ maps $K^3$ onto $[0,1]^3$ and is at most
eight-to-one.

Choose a closed subset $F$ of $K^3$ minimal with respect to
$b^3(F)=Z$. This is possible since the intersection of any
decreasing chain of such closed sets meets each of the compact
fibers over $Z$. We claim that $F$ is a Cantor set. It suffices
to show that $F$ has no isolated point. If $p$ were one, then
by minimality $b^3(F-\{p\})=Z-\{b^3(p)\}$. Since $F-\{p\}$
is compact, $b^3(p)$ would be an isolated point of $Z$, a
contradiction. Now restrict $b^3$ to $F$.
\end{proof}

\begin{theorem}\label{wt:realize}
Let $n\ge6$. Given a nonempty compact subset $Z$ of $\mathbb R^3$
without isolated points, there exists a closed $n$-cell-complement
$D_Z$ whose wild set is homeomorphic to $Z$. Moreover, the $D_Z$
can be chosen to have mutually homeomorphic interiors. In particular,
the first two pairs in Theorem~\ref{wt:pairs} and the pair
$(S^2,G)$ for every nonplanar finite graph $G$ without isolated
vertices can be realized by incomparable closed $n$-cell-complements
with homeomorphic interiors. For instance, take $G=K_5$ or $K_{3,3}$.
\end{theorem}

\begin{proof}
As in \cite[Example~5.1]{Smear}, take a crumpled $n$-cube
$C_0$ with a countable homotopy taming set and with wild set
a Cantor set $K$ tamely embedded in $\Bd C_0$. We also
require that $C_0$ have the \emph{Injectivity Property}. That is, each point of $K$ has arbitrarily small
connected neighborhoods $U$ in $C_0$ such that inclusion
induces a monomorphism of $\pi_1(U\cap\Int C_0)$ into
$\pi_1(\Int C_0)$. Keep $C_0$ fixed.

Given $Z$, let $\mu$ be a finite-to-one map of $K$ onto $Z$
(Lemma~\ref{wt:cantor}). To apply \cite[Corollary~5.2]{Smear}
we wish to embed the mapping cylinder of $\mu$ in $\Bd C_0$,
keeping $K$ fixed, so that its image is $1$-LCC in $\Bd C_0$
at each point corresponding to $K\times[0,1)$.

Since $K$ is tame in $\Bd C_0$ and $n-1\ge5$, we may assume
that $K$ lies in the first factor of
$\mathbb R^5=\mathbb R\times\mathbb R\times\mathbb R^3$
in a coordinate neighborhood in $\Bd C_0$. Define $\Phi:\operatorname{Map}(\mu)\to
\mathbb R^5$ by
\[
 \Phi(w,t)=((1-t)w,t,\mu(w))\quad(0\le t<1),
 \qquad \Phi(z)=(0,1,z)\quad(z\in Z).
\]
This is an embedding since the first two coordinates determine
$w$ and $t$ for $t<1$, and at $t=1$ precisely the fibers of $\mu$
are identified. However, $\Phi(w,0)=(w,0,\mu(w))$. To remedy this,
let $\bar\mu:\mathbb R\to\mathbb R^3$ be a continuous extension
of $\mu$ given by Tietze's theorem. Following $\Phi$ by the
homeomorphism
\[
 (x,t,z)\longmapsto(x,t,z-\bar\mu(x))
\]
gives an embedding $e$ which agrees with the inclusion on $K$.

It remains to check that the image of the mapping cylinder is
$1$-LCC in $\Bd C_0$ at the points of $e(K\times[0,1))$. For
this purpose it is more convenient to use $\Phi$. In the open
half-space $t<1$ make the following change of coordinates.
\[
 (x,t,z)\longmapsto
 \left(\frac{x}{1-t},\ t,
 z-\bar\mu\left(\frac{x}{1-t}\right)\right).
\]
In these coordinates the portion of the cylinder with $t<1$ is
just $K\times[0,1)\times\{0\}$, a subset of a linear $2$-plane
of codimension at least three in $\mathbb R^{n-1}$. By general
position a small loop in the complement of this set can be pushed
slightly off the plane and then spanned by a small disk missing
the plane. This applies equally well at $t=0$.

Since $\dim K=0\le n-4$ and $\dim Z\le3\le n-3$, we may now
apply \cite[Corollary~5.2]{Smear} to obtain a smearing
$f_Z:C_0\to D_Z$ taking $K$ onto a copy of $Z$. It is at this
point that we use the Injectivity Property. By
\cite[Proposition~4.4]{Smear} the wild set of $D_Z$ is precisely
$f_Z(K)$. On the other hand, $f_Z$ takes $\Int C_0$ homeomorphically
onto $\Int D_Z$ \cite[Proposition~1.3]{Smear}, so that all the
interiors are homeomorphic. Reembed each $D_Z$ as a closed
$n$-cell-complement \cite{DG,Smear}.
\end{proof}

Returning to the arc and the pseudo-arc, we have in addition
that $M_C$ and $M_D$ each have just one end, by connectedness
of the two wild sets and Theorem~\ref{thm:endquotient}.

\subsection{Generalized manifolds with no manifold points}
In the last pair of Theorem~\ref{wt:pairs} the two compacta have different
dimensions. Here is a similar observation for two compacta of the same
dimension. By a generalized \(r\)-manifold we mean a finite-dimensional ENR
integral homology \(r\)-manifold without boundary.

\begin{proposition}\label{wt:generalized}
Let $X$ be a nonempty compact generalized $r$-manifold without
manifold points. Then neither $X$ nor $S^r$ embeds in the other.
If $X$ and $S^r$ occur as the respective wild sets of two
crumpled $N$-cubes, these cubes are incomparable and $N\ge r+2$.
\end{proposition}

\begin{proof}
Suppose one of the two spaces embeds in the other. By invariance of domain
for generalized manifolds \cite[Section~6, p.~30]{Ancel1986}, the image must
be open. Hence either \(X\) contains an open set homeomorphic to~\(S^r\)
or~\(X\) itself is homeomorphic to an open subset of~\(S^r\). In either case
we have manifold points of~\(X\), contrary to hypothesis.

Now apply Proposition~\ref{prop:incomparable} to obtain incomparability.
Since~\(S^r\) embeds in the boundary \(S^{N - 1}\), we have \(r \leq N -
1\). In case of equality, \(X\) would also embed in~\(S^r\), which we have
just ruled out.
\end{proof}

\section{Local enveloping genus}\label{sec:leg}
By Proposition~\ref{prop:onepoint}, the interior of a crumpled
$3$-cube with just one wild point is simply connected. Here we
distinguish a family of such cubes by computing the local
enveloping genus at the wild point. We first show that this genus
cannot increase under a wildness comparison.

\subsection{Genus and comparison maps}

\begin{definition}[Local enveloping genus]\label{leg:def:LEG-corrected}
Represent a crumpled $3$-cube $C$ as a closed cell complement. Let
$E=S^3\setminus\operatorname{Int}C$ and choose a homeomorphism
$\phi:B^3\to E$. For $p\in\operatorname{Bd}C$ denote by $a_p$ the
radial arc in $E$ ending at $p$, i.e.,
\[
 a_p=\phi\bigl([0,\phi^{-1}(p)]\bigr).
\]
We use the following locally flat, transverse version of
Daverman's definition \cite[p.~40]{DavermanNonpiercing1970}.
The \emph{local enveloping genus} of $C$ at $p$ is
\[
 \operatorname{LEG}_C(p)=\operatorname{LEG}(E,p)
   =\min\{k\in\mathbb N_0:\text{the condition below holds}\},
\]
where the minimum of the empty set is understood to be $+\infty$.

For each neighborhood $U$ of $p$ in $S^3$ there is a connected, closed,
orientable, locally flat surface $S\subset U\setminus\{p\}$ of genus at
most $k$ such that $S$ meets $a_p$ transversely in exactly one point
and the complementary domain $N$ of $S$ containing $p$ lies in $U$.

We call such an $S$ an \emph{enveloping surface} for $p$ in $U$.
It suffices to consider neighborhoods missing the other endpoint of
$a_p$, in which case the point of intersection belongs to the interior
of the arc. Theorem~\ref{leg:thm:LEG-monotonicity-corrected} will show
that the definition is independent of the representation of $C$ and
the choice of $\phi$.
\end{definition}

\begin{remark}
Suppose that $\Bd C$ is collared in $C$ near $p$. Straighten
$a_p$ in a half-ball chart about $p$ in $E$ and use the collar
to extend the chart across $\Bd C$. Taking small spheres about
$p$ in the resulting chart, we see that $\LEG_C(p)=0$.
\end{remark}

We can extend an associated map over the complementary cell so as to take
one given radial arc homeomorphically onto the other. An enveloping surface
need not remain embedded. We puncture it at the intersection with the arc
and apply Gabai's higher-genus Dehn lemma \cite[Corollary~6.23, p.~487]{GabaiFoliations1983}.

Let \(M\) be a compact oriented \(3\)-manifold and \(P\) a compact connected
oriented surface having one boundary component. If \(g:P \to M\) restricts
to an embedding on \(\partial P\) and \(g^{-1}(g(\partial P)) = \partial
P\), then \(g(\partial P)\) bounds a compact embedded oriented surface in
\(M\) of genus at most \(\operatorname{genus}P\). In both applications the
curve is tame in \(\partial M\). Triangulate \(M\) compatibly with the
curve, take the spanning surface locally flat and push its interior off
\(\partial M\) with a collar.

\begin{theorem}[Monotonicity of local enveloping genus]
\label{leg:thm:LEG-monotonicity-corrected}
If $(C,D,h)\in\W_3$, then for each $p\in\operatorname{Bd}C$,
\[
 \operatorname{LEG}_D(h(p))\leq\operatorname{LEG}_C(p).
\]
In particular, the inequality holds at each isolated wild point $p$
of $C$, even when $h(p)$ is a regular boundary point of $D$.
\end{theorem}

\begin{proof}
Represent \(C,D\) as closed cell complements with complementary cells \(E_C
= S^3-\Int C\) and~\(E_D = S^3-\Int D\). Let \(q = h(p)\). Take arbitrary
parametrizations \(\phi_C:B^3 \to E_C\) and \(\phi_D:B^3 \to E_D\) with
radial arcs \(a_p,b_q\). Extend \(\phi_D^{-1}h\phi_C|S^2\) radially to
obtain a homeomorphism \(H:E_C \to E_D\) with \(H|\Bd C = h\) and~\(H(a_p) =
b_q\). Let \(F = f_h \cup H:S^3 \to S^3\) for an associated map \(f_h\).
Since \(f_h^{-1}(\Bd D) = \Bd C\), we have
\[
 F^{-1}(\operatorname{Int}E_D)=\operatorname{Int}E_C,
 \qquad F^{-1}(b_q)=a_p,
\]
and \(F\) is a homeomorphism over \(\operatorname{Int}E_D\).

We may assume that \(k = \operatorname{LEG}_C(p)\) is finite. Given a
neighborhood \(U\) of \(q\), let \(B\) be an open round \(3\)-ball such that
\(q \in B \subset \overline B \subset U\) and \(\overline B\) misses the
other endpoint of \(b_q\). Then there is an enveloping surface \(S\) for
\(p\) in \(F^{-1}(B)\) of genus at most \(k\), and the point \(x\) where
\(S\) meets \(a_p\) belongs to \(\operatorname{Int}E_C\). By transversality
there is a small locally flat closed \(3\)-ball \(R \subset
\operatorname{Int}E_C \cap F^{-1}(B)\) about \(x\) so that \(S \cap R\) is a
properly embedded disk \(\delta\) and \(a_p \cap R\) is a single arc
crossing \(\delta\) at \(x\). Set
\[
 P=S\setminus\operatorname{Int}\delta,
 \quad R'=H(R),\quad \delta'=H(\delta),
 \quad \gamma=H(\partial\delta).
\]
Then \(P\) has one boundary component and the same genus as \(S\). As
\(R'\subset\operatorname{Int}E_D\), we have \(F^{-1}(R')=R\), which together
with \(F^{-1}(b_q)=a_p\) implies that
\[
 F(P)\cap R'=\gamma,\qquad F(P)\cap b_q=\varnothing,
 \qquad (F|P)^{-1}(\gamma)=\partial P.
\]
Also, \(F\) embeds a collar of \(\partial P\) in \(P\). Consider \(F|P\) as
a map into
\[
 Q=(B\setminus\operatorname{Int}R')\setminus b_q,
\]
an orientable \(3\)-manifold with \(F(P)\cap\partial Q=\gamma\). Choose a
compact \(3\)-manifold neighborhood \(M\) of \(F(P)\) in \(Q\) with
\(\partial M\) agreeing with \(\partial Q\) on an annulus about \(\gamma\).
Apply Gabai's theorem to \(F|P:P\to M\). Keeping the component containing
\(\gamma\), we get a connected oriented embedded surface \(T\) in \(M\) with
\[
 \partial T=\gamma,\qquad
 \operatorname{genus}T\leq\operatorname{genus}P\leq k.
\]
Using a collar of $\partial M$, we may assume that $T$ is
properly embedded near \(\gamma\). Now \(T\) misses \(\Int R'\), so we can
cap it off with~\(\delta'\) and round off the corner along \(\gamma\). This
gives a closed orientable locally flat surface \(S' \subset B\) of genus at
most \(k\) meeting \(b_q\) transversely just once, at~\(H(x)\)
in~\(\delta'\). In particular \(S'\) separates the endpoints of~\(b_q\).
Since~\(S^3 - B\) is connected, the complementary domain containing \(q\)
lies in~\(B \subset U\). Hence \(\operatorname{LEG}_D(q) \leq k\).
\end{proof}

\begin{corollary}
The value $\operatorname{LEG}_C(p)$ is independent of the closed
cell complement representation of $C$ and the parametrization of
the complementary cell. It is invariant under homeomorphisms of
crumpled cubes.
\end{corollary}

\begin{proof}
Apply the theorem to the identity map of~\(C\), interchanging the two
representations and parametrizations for the reverse inequality. For the
second assertion apply it first to the given homeomorphism and then to its
inverse.
\end{proof}

\subsection{Serial Fox--Artin arcs}
Taylor \cite[Chapter~IV, Theorem~7]{Taylor1969} constructed arcs of
prescribed finite local enveloping genus. Here we compute the genus for a
specific family obtained by joining copies of a single Fox--Artin arc in
series and collapsing the resulting arc.

Let~\(p_j = (0, 0, j)\) and let~\(\Pi_j\) be the plane \(z = j\) in
\(\mathbb{R}^3\). In \(\mathbb{R}^2 \times [0, 1]\) build a copy \(A_1\) of
the cellular Fox--Artin arc of \cite[Example~1.2]{FoxArtin} (see also
\cite[Section~2.8.1]{DV}) with tame end \(p_0\) and wild end \(p_1\). Have
\(A_1\) run up the~\(z\)-axis a short distance from~\(p_0\) and meet \(\Pi_0
\cup \Pi_1\) only at its endpoints.

Translate \(A_1\) one unit in the positive \(z\)-direction to get a second
Fox--Artin arc \(A_2\). In this way the wild end of \(A_1\) is joined to the
tame end of~\(A_2\). Continuing, let \(A_i = A_1 + (0, 0, i - 1)\), \(i \geq
1\), and set
\[
 K_k=\bigcup_{i=1}^k A_i.
\]

In the usual three-strand construction there is a sequence of tame defining
balls shrinking to~\(p_1\), the boundary of each of which meets \(A_1\) in
three points. What remains of~\(A_1\) upon deleting the interior of such a
ball? There are two arcs. One joins \(p_0\) to the boundary of the ball. The
other has both endpoints on that boundary and lies in the preceding ball. We
call the latter the returning arc.

We want the boundary of each ball to meet \(A_2\) only once, on the straight
initial segment of~\(A_2\). To this end, reverse the axis in the~\(m = 1\)
pattern of \cite[Chapter IV, Figures 1--4]{Taylor1969} and rescale it to fit
the unit slab. Straighten the tame initial segment in a small collar of the
bottom of the slab. At the wild end use only a tail of the defining balls,
chosen small enough to meet the next copy within its straight segment.
Repeat at each junction \(p_j\).

Let
\[
 E_0=\{z\le0\}\cup\{\infty\}\subset S^3,
 \qquad R=\{(0,0,z):-L\le z\le0\},
\]
where~\(L > 0\) is large. Shrink \(K_k\) to a point and denote by \(q:S^3
\to S^3/K_k\) the quotient map. By Lemma~\ref{fa:cellular} below, \(K_k\) is
cellular, so we may identify \(S^3/K_k\) with~\(S^3\). Let
\[
 p=q(K_k),\qquad E=q(E_0),\qquad
 C_k=S^3-\Int E.
\]
Since~\(E_0\) meets \(K_k\) only at~\(p_0\), \(q\) takes \(E_0\)
homeomorphically onto \(E\). Parametrize the~\(3\)-cell \(E_0\) with~\(R\)
as a radius. In the induced parametrization of~\(E\) the radial arc at~\(p\)
of Definition~\ref{leg:def:LEG-corrected} is~\(a = q(R)\).

\begin{theorem}\label{fa:main}
For each finite $k\ge1$, the arc $K_k$ is cellular and $C_k$ is a
closed complement of a $3$-cell. The only wild boundary point of
$C_k$ is $p$, and
\[
 \LEG_{C_k}(p)=k.
\]
The mapped punctured-surface version of local enveloping genus
defined in Section~\ref{fa:prime} also has value $k$.
\end{theorem}

\subsection{Cellularity and the single-arc obstruction}

\begin{lemma}\label{fa:cellular}
An arc locally tame except possibly at one endpoint is cellular.
Consequently, the serial union $K_k$ is cellular.
\end{lemma}

\begin{proof}
Let $\alpha$ denote the arc, parametrized so that $\alpha(1)$
is the only possible wild point. Given a neighborhood $W$ of
$\alpha$ we need only engulf $\alpha$ by a $3$-cell in $W$.
Take a small round ball $B$ about $\alpha(1)$ in $W$. Some
terminal subarc $\alpha([s,1])$, $0<s<1$, lies in $\Int B$.
Choose $s<t<1$. Using a small tubular neighborhood of the tame
arc $\alpha([0,t])$ in $W$, slide $\alpha(0)$ up to $\alpha(s)$,
leaving $\alpha([t,1])$ fixed. The resulting homeomorphism $h$
of $S^3$, fixed off $W$, takes $\alpha$ onto $\alpha([s,1])$.
Hence $h^{-1}(B)$ is the desired $3$-cell
\cite[Exercise~2.4.3]{DV}.

In applying the above argument to $K_k$ we start at the top.
Collapse $A_k$ to a point to obtain a $3$-sphere. For $k>1$
the image of $A_{k-1}$ is an arc which is locally tame except
possibly at the image of $p_{k-1}$, the only point of $A_{k-1}$
at which the quotient map fails to be a local homeomorphism.
Thus we may collapse the image of $A_{k-1}$ in turn. Continuing
in this manner we obtain a map of $S^3$ onto $S^3$ with $K_k$
as its only nondegenerate point inverse, restricting to a
homeomorphism of $S^3-K_k$ onto $S^3-\{p\}\cong\mathbb R^3$.
Now apply \cite[Exercise~2.4.2]{DV}.
\end{proof}

To obtain the lower bound for $\LEG_{C_k}(p)$ we shall use the
local enveloping genus at the wild end of each $A_i$ to restrict
the disks one can span near $A_i$ with boundary about its tame end.

\begin{lemma}\label{fa:fa-one}
The standard cellular Fox--Artin arc $A_i$ has local enveloping
genus one at its wild endpoint $p_i$.
\end{lemma}

\begin{proof}
Consider a small defining ball about $p_i$ whose boundary meets
$A_i$ in three points. Attaching a thin $1$-handle along the
returning arc so as to miss the initial arc gives a solid torus
whose boundary meets $A_i$ just once, where the initial arc enters
the ball. Since the construction can be carried out in the preceding
defining ball, we have arbitrarily small enveloping tori about $p_i$.

On the other hand, let $S$ be an enveloping sphere for $p_i$
and $N$ the complementary domain containing $p_i$. As $S-A_i$
is a once-punctured $2$-sphere, van Kampen's theorem expresses
$\pi_1(S^3-A_i)$ as the free product of $\pi_1(N-A_i)$ and the
corresponding group on the other side of $S$. The free product
is trivial by cellularity of $A_i$, so $N-A_i$ is simply
connected. If such $N$'s could be taken arbitrarily small,
$A_i$ would be $1$-LCC at $p_i$, contrary to
\cite[Example~1.2]{FoxArtin}. See also the essential loop in
\cite[Exercise~2.8.1]{DV}.
\end{proof}

The preceding lemma concerns $p_i$. We want to use it to rule
out a disk bounded by a meridian at the other end of $A_i$.
The idea is to cap such a disk below $\Pi_{i-1}$ and then
shrink $A_i$ to a point.

\begin{lemma}[No spanning meridian disk]\label{fa:nodisk}
For each $i$ there are an open neighborhood $V_i$ of $A_i$ and
a small round disk $D_{i-1}\subset\Pi_{i-1}$ about $p_{i-1}$ such
that no essential simple closed curve in $D_{i-1}-\{p_{i-1}\}$
bounds an embedded disk in
\[
 (V_i\cap\{z\ge i-1\})-A_i
\]
with interior in $\{z>i-1\}$. The disk $D_{i-1}$ can be taken
arbitrarily small.
\end{lemma}

\begin{proof}
Adjoin to $A_i$ a short segment $R_i$ of the $z$-axis having
$p_{i-1}$ for its upper endpoint. Following
\cite[Examples~1.2 and 3.2]{FoxArtin}, thicken $R_i\cup A_i$
except at $p_i$, letting the cross sections of the tube shrink
to $p_i$. Cap the lower end of the tube. The resulting $3$-cell
$B$ has $R_i\cup A_i$ for a diameter. Identify $B$ with
$D^2\times[-1,1]$ so that $R_i$ and $A_i$ correspond to
$\{0\}\times[-1,0]$ and $\{0\}\times[0,1]$, respectively.
Consider the map
\[
 Q(u,t)=(u,f_{\|u\|}(t)),\qquad
 f_r(t)=rt+(1-r)\min\{2t+1,1\}.
\]
For $r>0$, $f_r$ is an increasing homeomorphism of $[-1,1]$ onto
itself. On the other hand, $f_0$ takes $[0,1]$ to $1$ and maps
$[-1,0]$ linearly onto $[-1,1]$. Since $Q$ is the identity on $\Bd
B$, extend it by the identity to $q_i:S^3\to S^3$. Note that $q_i$
maps $S^3-A_i$ homeomorphically onto $S^3-\{p_i\}$. What happens
to $R_i$? Clearly $q_i(R_i)=R_i\cup A_i$.

By Lemma~\ref{fa:fa-one} choose an open round ball $O_i$ about
$p_i$ in which there is no enveloping sphere for $A_i$ at $p_i$.
Take $O_i$ small enough to miss $R_i$. Then $q_i(R_i)$ and $A_i$
agree in $O_i$. Now $V_i=q_i^{-1}(O_i)$ is a neighborhood of $A_i$
and hence contains a small round disk $D_{i-1}$ about $p_{i-1}$ in
$\Pi_{i-1}$ and a short collar below it.

Suppose an essential simple closed curve $J$ in
$D_{i-1}-\{p_{i-1}\}$ bounds a disk $\Delta$ as in the
statement of the lemma. We may assume that $\Delta$ is locally
flat and properly embedded. Indeed, take a compact $3$-manifold
neighborhood of $\Delta$ in $(V_i\cap\{z\ge i-1\})-A_i$ whose
boundary agrees with $\Pi_{i-1}$ near $J$. Since $J$ is tame
in $\Pi_{i-1}$, we need only apply Dehn's lemma in this
neighborhood (the genus-zero case of
\cite[Corollary~6.23]{GabaiFoliations1983}).

The disk $\Delta'$ bounded by $J$ in $D_{i-1}$ contains
$p_{i-1}$ in its interior. Push $\Int\Delta'$ a little below
$\Pi_{i-1}$ in the collar so that $R_i$ pierces $\Delta'$
just once. This gives a locally flat $2$-sphere
$S=\Delta\cup\Delta'$ in $V_i-A_i$. Thus $q_i(S)$ is a
locally flat $2$-sphere in $O_i$ pierced just once by
$q_i(R_i)$ and hence by $A_i$. It separates $p_i$ from
$p_{i-1}\in S^3-O_i$. Since $S^3-O_i$ is connected, the
complementary domain containing $p_i$ lies in $O_i$,
contrary to our choice of $O_i$.
\end{proof}

\subsection{The upper bound and the quotient cell}
Since $E$ is a $3$-cell, $C_k$ is a closed cell complement.
Moreover, $\Bd C_k=q(\Pi_0\cup\{\infty\})$ is locally flat
modulo $p$ as $q$ is a homeomorphism off $K_k$.

Given a neighborhood $O$ of $p$, take mutually disjoint
$3$-balls $B_0,\ldots,B_k$ about $p_0,\ldots,p_k$, respectively,
in $q^{-1}(O)$.
For $B_0$ use a round ball centered at $p_0$ meeting $A_1$ in a
straight initial segment. For $j>0$ use a small defining ball
for $A_j$, recalling that $\Bd B_j$ meets $A_j$ in three points
and, for $j<k$, meets the straight initial segment of $A_{j+1}$
just once and misses the rest of $A_{j+1}$.

Consider what is left of $A_i$ upon deleting the interiors of
these balls. One tame compact arc runs from $B_{i-1}$ to $B_i$.
The other has both ends on $\Bd B_i$. Attach thin $1$-handles
along these arcs for $1\le i\le k$ to obtain a regular
neighborhood $H$ of the balls and arcs in $q^{-1}(O)$ with
$K_k\subset\Int H$. The $k$ handles of the first kind join
the $k+1$ balls in order. Regarding the balls as vertices,
we get a connected graph with one additional loop at each vertex
except $B_0$. Hence $H$ is a handlebody of genus
\[
 2k-(k+1)+1=k.
\]
We may take the handles entirely above $\Pi_0$ so that $\Bd H$
meets $R$ just once, on the lower hemisphere of $\Bd B_0$.
As $q$ is a homeomorphism near $\Bd H$ and $p\in q(\Int H)\subset O$,
$q(\Bd H)$ is an enveloping surface for $p$ in $O$. We have proved
\begin{equation}\label{fa:upper}
 \LEG_{C_k}(p)\le k.
\end{equation}

\subsection{Reducing an ambient surface to a punctured surface}
For the reverse inequality it suffices to find a neighborhood
of $p$ in which each enveloping surface has genus at least $k$.
We would like to cut a surface along $\Pi_1,\ldots,\Pi_{k-1}$
and compute the Euler characteristics of the pieces. For this
purpose we need a surface in the upper half space with a single
boundary curve about $p_0$ in $\Pi_0$. The inverse image of an
enveloping surface under $q$ may meet $\Pi_0$ in several simple
closed curves.

Let $V_i,D_{i-1}$ be as in Lemma~\ref{fa:nodisk}.
For $0<j<k$ take a short open vertical cylinder about $p_j$
in $V_j\cap V_{j+1}$ meeting $\Pi_j$ in a round disk in
$\Int D_j$. At $p_0$ take such a cylinder in $V_1$, with its
section in $\Pi_0$ contained in $\Int D_0$ and its height
less than $\min\{1,L\}$. About each remaining point of
$A_i$ take a small open ball in $V_i$ missing the planes
$\Pi_0,\ldots,\Pi_{k-1}$. Their union with the cylinders
gives a bounded open neighborhood $U$ of $K_k$ with
$U\cap\{i-1\le z\le i\}\subset V_i$ for $1\le i<k$ and
$U\cap\{z\ge k-1\}\subset V_k$. Since $q^{-1}q(U)=U$,
$q(U)$ is a neighborhood of $p$.

\begin{lemma}\label{fa:relative}
If there is a genus-$g$ enveloping surface for $p$ in $q(U)$, then
there is a compact connected orientable embedded surface $P$ of
genus at most $g$ with one boundary component such that
\[
 P\subset (U\cap\{z\ge0\})-K_k,
 \quad \Int P\subset\{z>0\},
 \quad \Bd P=\gamma_0,
\]
where $\gamma_0$ is a small circle in $\Pi_0$ going once around
$p_0$. The same conclusion holds if a compact connected orientable
surface of genus at most $g$ with one boundary component maps into
$(U\cap\{z\ge0\})-K_k$, with boundary mapped homeomorphically
onto $\gamma_0$ and interior mapped into $\{z>0\}$.
\end{lemma}

\begin{proof}
We first construct a map as in the second assertion. Let $S$
be the inverse image under $q$ of the given enveloping surface.
Then $S\subset U-K_k$ meets $R$ transversely in a single point
$x$ below $\Pi_0$. Keeping $R$ fixed, straighten $S$ near $x$
below $\Pi_0$ and remove the interior of a small horizontal
round disk centered at $x$. Denote the punctured surface
by $P_0$.

Project the part of $P_0$ below $\Pi_0$ vertically onto
$\Pi_0$, leaving the rest fixed. This takes $\Bd P_0$
homeomorphically onto a circle $\gamma_0$ about $p_0$.
The part of $U$ below $\Pi_0$ lies in the cylinder at $p_0$,
so its vertical projection lies in $U\cap\Pi_0$. Since the
height of this cylinder is less than $L$, every point of
$U$ below $\Pi_0$ projecting to $p_0$ lies on $R$. But $P_0$
misses $R$, and $\Pi_0\cap K_k=\{p_0\}$. Thus the image lies
in $U-K_k$. To move the
interior off $\Pi_0$ add $\epsilon\operatorname{dist}(y,\Bd P_0)$
to the last coordinate of the image of $y\in P_0$. By
compactness a sufficiently small $\epsilon>0$ will do.

It remains to obtain an embedding. Let $f$ be either the above map
or the map in the second assertion. Choose a compact oriented
$3$-manifold neighborhood $M$ of $\operatorname{Im} f$ in
$(U\cap\{z\ge0\})-K_k$, with $\Bd M$ agreeing with $\Pi_0$ near
$\gamma_0$. Notice that $f$ maps the boundary homeomorphically
onto $\gamma_0$ and the interior off $\Pi_0$. By Gabai's
higher-genus Dehn lemma \cite[Corollary~6.23]{GabaiFoliations1983}
we obtain an embedded orientable surface with boundary $\gamma_0$
and of genus at most $g$. Keep the component $P$ containing
$\gamma_0$ and push $\Int P$ into $\Int M$ by collaring rel
$\gamma_0$.
\end{proof}

\subsection{The lower bound}
We may suppose that the surface $P$ of Lemma~\ref{fa:relative} is
transverse to each of the planes $\Pi_1,\ldots,\Pi_{k-1}$. If a
simple closed curve of intersection bounds a disk in
$(U\cap\Pi_j)-\{p_j\}$, do surgery on $P$ along an innermost such
disk. Observe that this disk misses $K_k$ and its interior misses
$P$. Retain the component having boundary $\gamma_0$. The genus
has not increased and the number of curves of intersection has
decreased. Thus we may assume that each curve of $P\cap\Pi_j$ goes
once around $p_j$.

Now split $P$ along the simple closed curves of intersection.
Since $P$ is connected and $\Bd P\ne\varnothing$, no component is
closed. Fix $1\le i<k$ and consider a component $F$ in the slab
$i-1\le z\le i$. We claim that $\Bd F$ has an even number of
components.

To see this, complete $A_i$ to a simple closed curve $J$ by adding
an arc going above $\Pi_i$, down through the slab outside $U$, and
back to $p_{i-1}$ from below $\Pi_{i-1}$. Compute the mod $2$
linking number of $J$ and $\Bd F$ in two ways. On the one hand it
is zero since $J$ misses $F$. On the other hand, each curve of
$\Bd F$ bounds in its plane a disk about $p_{i-1}$ or $p_i$. In
computing the linking number we may replace a short subarc of $J$
about $p_i$ by a polygonal arc crossing $\Pi_i$ transversely just
once at $p_i$, since this can be done in a small ball missing $F$.
Each disk is now pierced once by $J$. The claim follows.

Consequently the number of components of $F\cap\Pi_{i-1}$ agrees
mod $2$ with that of $F\cap\Pi_i$. Sum over all such $F$. Since
$P\cap\Pi_0=\gamma_0$, it follows by induction that $P\cap\Pi_j$
has an odd number of curves for each $0\le j<k$.

For $1\le i<k$ choose a component $F$ in the $i$th slab having an
odd number of boundary components in $\Pi_{i-1}$ and hence in
$\Pi_i$. $F$ cannot be an annulus. Otherwise attach to $F$ the
disk in $U\cap\Pi_i$ bounded by its upper boundary curve. Move the
interior of this disk slightly above $\Pi_i$ in the cylinder about
$p_i$. It is immaterial whether the disk meets $A_{i+1}$. It
misses $A_i$ and its interior misses $F$. Since the cylinder lies
in $V_i$, we have an embedded disk in $(V_i\cap\{z\ge i-1\})-A_i$
with interior above $\Pi_{i-1}$ and boundary essential in
$D_{i-1}-\{p_{i-1}\}$, contrary to Lemma~\ref{fa:nodisk}.

Let $b$ be the number of boundary curves of this $F$. Since
$b$ is even and at least two and $F$ is not an annulus, we have
\[
 -\chi(F)=2\operatorname{genus}(F)+b-2\ge2.
\]

Finally, in $z\ge k-1$ any disk component would lie in $V_k-A_k$
with boundary essential in $D_{k-1}-\{p_{k-1}\}$, again contrary
to Lemma~\ref{fa:nodisk}. The total number of boundary curves here is odd. Thus some component $F$ has
an odd number of boundary curves and so $-\chi(F)\ge1$.
When $k=1$, we have $F=P$.

Since there are no disk components, we have $-\chi(F)\ge0$
for every $F$. Cutting along simple closed curves leaves
the Euler characteristic unchanged. Hence
\[
 2\operatorname{genus}(P)-1=-\chi(P)
   =\sum_F-\chi(F)
   \ge 2(k-1)+1=2k-1.
\]
Since none of the compressions increased the genus, we see that the
original $P$ has genus at least $k$. By
Lemma~\ref{fa:relative} every enveloping surface for $p$
in $q(U)$ also has genus at least $k$. Together with
\eqref{fa:upper} this gives $\LEG_{C_k}(p)=k$, as asserted in
Theorem~\ref{fa:main}. Since the local enveloping genus at
a locally flat point is zero, $p$ is wild. We have already seen
that $\Bd C_k$ is locally flat off $p$.

\subsection{Mapped surfaces and the homeomorphism type}\label{fa:prime}
For the last assertion of Theorem~\ref{fa:main} we use the
meridians in $\Pi_0$. For $r>0$ let
\[
 \gamma_r=\{(x,y,0):x^2+y^2=r^2\}.
\]
For the serial models write $\LEG'(p)\le g$, $g\in\mathbb N_0$,
if for each neighborhood $O$ of $p$ there exist an $r>0$ and a
map of a compact connected orientable surface of genus at most $g$
with one boundary component into $(O\cap C_k)-\{p\}$ taking
the boundary homeomorphically onto $q(\gamma_r)$ and the interior
into $\Int C_k$. We require that the disk bounded by $q(\gamma_r)$
about $p$ in $\Bd C_k$ also lie in $O$.

Given $O$, take $H\subset q^{-1}(O)$ as above and let $r$
be the radius of $B_0$. Restrict $q$ to $\Bd H$ minus the
open lower hemisphere of $\Bd B_0$. This gives the required
surface of genus $k$ and the disk is $q(B_0\cap\Pi_0)$.

Suppose now $\LEG'(p)\le g$. Choose $O=q(U)$. Our requirement on
the disk about $p$ assures that $\gamma_r$ bounds a disk in
$U\cap\Pi_0$. Following the given map by the inverse of
$q|_{U-K_k}$ we are back in the situation of the second
assertion of Lemma~\ref{fa:relative}. Hence $g\ge k$. Thus
\[
 \LEG'(p)=\LEG_{C_k}(p)=k.
\]

\begin{corollary}\label{cor:serialclassification}
For the standard serial models constructed above and $k,\ell\ge1$,
\[
 C_k\cong C_\ell\quad\Longleftrightarrow\quad
 M_{C_k}\cong M_{C_\ell}\quad\Longleftrightarrow\quad k=\ell.
\]
All their interior fundamental groups are trivial.
\end{corollary}

\begin{proof}
The wild sets being singletons, the first equivalence follows from
Corollary~\ref{cor:zeroends}. Any homeomorphism between the two
cubes takes the wild point of one onto that of the other. Hence
$k=\ell$ by invariance of local enveloping genus and
Theorem~\ref{fa:main}. The converse is clear. Apply
Proposition~\ref{prop:onepoint} for the last assertion.
\end{proof}

\clearpage
\section{Further questions}\label{sec:questions}

In Theorem~\ref{thm:separation} the attaching genus depended
on the stage. Let $U_g$ be the grope group with attaching
genus $g$ throughout. By Cencelj, Eda and Vavpeti\v c~\cite{CEV}
every homomorphism $U_1\to U_h$ is trivial for $h>1$.

\begin{question}
If $1<g<h$, must every homomorphism $U_g\to U_h$ be trivial?
\end{question}

For example, take $g=2$ and $h=3$. Under any homomorphism
of $U_2$ into $U_3$ the image of a distinguished generator
has commutator length at most two, whereas each distinguished
generator of $U_3$ has commutator length three by
Theorem~\ref{thm:markedlength}. The same argument rules out
sending a distinguished generator to a distinguished generator
whenever $g<h$. However, even $U_h$ has a generating set
consisting entirely of elements of commutator length two
(Proposition~\ref{prop:exacttwo}).

In the proof of Theorem~\ref{thm:powerset} the restriction $n\ge6$
was used only to obtain the individual crumpled cubes to which
the pasting construction was applied.

\begin{question}
For $3\le n\le5$, is there a sequence of models satisfying the hypotheses of Theorem~\ref{thm:boolean}?
\end{question}

One difficulty here is that in constructing a sphere locally flat
off a prescribed compactum we may well have produced a sphere
locally flat at some points of the compactum as well. In this
connection it would be useful to know when the local group
hypothesis of Theorem~\ref{thm:carrier} can be satisfied. Under
the hypotheses of that theorem a comparison takes one wild set
onto the other.

In Section~\ref{sec:antoine-alexander} we retained two of the four
branches at each stage of an Antoine construction. The two were
chosen so as to give a linked pair in a meridional pillbox, and
the resulting cell was an Alexander horned cell. What happens if
we have only two branches to begin with?

\begin{question}
Let a Bing crumpled $3$-cube be the closed exterior of a wild
$3$-cell obtained by joining an iterated Bing-double Cantor set
with a standard tree of tubes. Is it strictly wilder than the
Alexander horned crumpled cube?
\end{question}

In higher dimensions, even if a comparison in one direction can
be obtained by spinning, there remains the problem of ruling out
all comparisons in the other direction.

\begin{question}
For specified higher-dimensional Antoine and Alexander models,
does an analogue of Theorem~\ref{aa:main} hold?
\end{question}

\section*{Acknowledgments}

Bob Daverman introduced me to wild topology and, in particular,
to the study of crumpled cubes. Among the many things I learned
from Bob was the notion of local enveloping genus (LEG), which
we use in Section~\ref{sec:leg}.

Bob and I began this project together in 2014 and worked on it
off and on for at least six years. He contributed many of the
ideas in this paper. He insisted, however, that I finish the
project on my own. I am deeply grateful to Bob for the profound
influence he had on my development as a mathematician.

\medskip
\noindent\emph{Use of AI.} I used OpenAI Codex to help edit this
paper and to check the correctness of the arguments. Any errors
that remain are my own.

\end{document}